\documentclass[10pt,letterpaper]{article}
\usepackage[letterpaper,textwidth=402bp,textheight=660bp,top=60bp,footskip=29bp]{geometry}
\usepackage{iftex}
\usepackage{amsmath,amssymb,graphicx,booktabs,xcolor}
\ifPDFTeX
  \usepackage[T1]{fontenc}
  \usepackage{times}
  \newcommand{\vectorpath}[1]{\pdfliteral{#1}}
\else
  \usepackage[no-math]{fontspec}
  \ifXeTeX
    \newcommand{\vectorpath}[1]{}
  \else
    \newcommand{\vectorpath}[1]{\pdfextension literal {#1}}
  \fi
\fi
\definecolor{linkink}{RGB}{21,63,116}
\usepackage[colorlinks,allcolors=linkink,bookmarksnumbered,unicode]{hyperref}
\title{Four Smaller Cubes Are Necessary and Sufficient\\to Cover a Unit Cube}
\author{Wentao Long}
\date{}
\hypersetup{
  pdftitle={Four Smaller Cubes Are Necessary and Sufficient to Cover a Unit Cube},
  pdfauthor={Wentao Long},
  pdfsubject={A computer-assisted proof of the three-dimensional case of the cube covering problem},
  pdfkeywords={cube covering, discrete geometry, Bernstein polynomials, computer-assisted proof}
}

\makeatletter
\renewcommand{\section}{\@startsection{section}{1}{0pt}{-7pt}{5pt}{\normalfont\large\bfseries}}
\renewcommand{\subsection}{\@startsection{subsection}{2}{0pt}{-6pt}{3pt}{\normalfont\normalsize\bfseries}}
\newcommand{\ps@preprint}{\def\@oddhead{}\def\@evenhead{}\def\@oddfoot{\footnotesize Preprint.\hfil}\let\@evenfoot\@oddfoot}
\renewcommand{\maketitle}{%
  \thispagestyle{preprint}\par
  \vspace*{7pt}\hrule height 3.5pt\vspace{11pt}
  {\centering\fontsize{17.28}{20}\selectfont\bfseries\@title\par}
  \vspace{10pt}\hrule height 1pt\vspace{14pt}
  {\centering\bfseries\@author\par}\vspace{12pt}}
\makeatother
\renewenvironment{abstract}{\par\begingroup\leftskip=35bp\rightskip=35bp
  {\centering\large\bfseries Abstract\par}\vspace{3pt}}{\par\endgroup\vspace{5pt}}
\newcommand{\paperpage}[1]{\clearpage\hypertarget{leaf#1}{}}
\newcommand{\paperlink}[1]{\hyperlink{leaf#1}{#1}}
\newcommand{\anchorhere}[1]{\phantomsection\label{#1}}
\newcommand{\itemline}{\par\hangindent=1.6em\hangafter=1\hspace*{.33em}}
\newcommand{\snippet}[1]{\par{\centering\small\ttfamily #1\par}}
\newcommand{\proofend}{\unskip\nobreak\hfill\ensuremath{\square}}
\newcommand{\pointheader}[2]{\par\vspace{3pt}\noindent #1\hfill #2\par
  \vspace{-1pt}\hrule height .45pt\vspace{3pt}}
\newcommand{\pointrow}[3]{\noindent\makebox[22bp][l]{#1}#2\hfill #3\par}
\newsavebox{\measurement}
\newcommand{\typedtable}[4]{%
  \par\begingroup #1\renewcommand{\arraystretch}{#2}\setlength{\tabcolsep}{3.5pt}%
  \sbox{\measurement}{\begin{tabular}{@{}#3@{}}\toprule #4\bottomrule\end{tabular}}%
  \noindent\ifdim\wd\measurement>\linewidth
    \resizebox{\linewidth}{!}{\usebox{\measurement}}%
  \else
    \begin{tabular*}{\linewidth}{@{\extracolsep{\fill}}#3@{}}\toprule #4\bottomrule\end{tabular*}%
  \fi\par\endgroup}
\NewDocumentEnvironment{grid}{m+b}{\typedtable{\normalsize}{1.10}{#1}{#2}}{}
\NewDocumentEnvironment{dense}{m+b}{\typedtable{\small}{1.22}{#1}{#2}}{}
\NewDocumentEnvironment{templates}{m+b}{\typedtable{\small}{1.225}{#1}{#2}}{}
\newenvironment{diagram}[1]{\par\begingroup\small\centering\setlength{\unitlength}{1bp}%
  \begin{picture}(396,#1)}{\end{picture}\par\endgroup}
\DeclareMathSizes{9}{10}{7}{5}

\begin{document}
\maketitle
\begin{abstract}
We prove that three cubes of side length strictly less than one cannot cover the unit
cube in three dimensions, even if each cube may rotate independently. This settles the
three-dimensional case of the cube covering conjecture. We also give an explicit
rational construction for the known upper bound of four cubes. Three smaller cubes can
cover all twelve edges. To rule out a cover of the solid, we use a parity argument to
force a common point on each face whose boundary has all three types of transition
between cubes. Geometric inequalities reduce the problem to thirteen cases. All
thirteen attain width one in the coordinate frame. To exclude a strict improvement, we
factor the width inequalities near coordinate frames and certify nonpositive weighted
sums of Bernstein coefficients. We supply integer certificates and programs to verify
them and repeat the search.
\end{abstract}
\section{Introduction}\label{sec:1}

An axis-parallel cube of side less than one contains at most one vertex of $[0,1]^3$. Eight such cubes
are necessary, and the eight half-size subcubes suffice. Rotation changes the problem substantially.
A single smaller cube can contain a whole unit square face. Three smaller cubes can even cover all
twelve closed edges. We give explicit coordinates for this last assertion and show what prevents three
cubes from covering the solid.

For $d\ge1$, let $q(d)$ be the least number of sets $a+R[0,\ell]^d$ whose union contains $[0,1]^d$, with
$a\in\mathbb{R}^d$, $R\in\mathrm{O}(d)$, and $0<\ell<1$. Each cube has its own parameters. It may overlap the others and
extend outside the target. Reflecting a local coordinate and adjusting the translation allows us to take
$\det R=1$.

\anchorhere{thm:1}\textbf{Theorem 1.} \textit{The covering number of the unit cube is} $q(3)=4$\textit{.}

\textbf{History.}\quad Kuperberg and Fejes Tóth posed the problem at Oberwolfach in 1997 and recorded
$q(d)\le d+1$ \cite{ref1}. Kuperberg later asked whether $d$ cubes could suffice \cite{ref2}. Our notation follows
Question 7 in Bezdek, Deza and Ye \cite{ref3}, where the cubes may change orientation. Equivalently, one
can ask how many unit cubes cover \textit{some} larger cube \cite{ref4}. Enlarge the covering cubes about their
centers to their common maximum side and rescale by its reciprocal. Scaling back gives the converse.
The conjectured answer is $d+1$ \cite{ref5}. We prove the case $d=3$.

\textbf{Proof strategy.}\quad We construct a cover, then turn the converse problem into an exact finite list of
systems of strict inequalities. Each cut on an edge and each common point on a face occurs in
several lists. A bound proved for one cube therefore restricts the other two, even though they have
independent orientations. Near equality we compare two vanishing distances through their ratio.
This retains a constraint that separate interval bounds would lose. The prism inequality in Section~\hyperref[sec:7]{7}
illustrates the method. The case proofs, arithmetic rules and finite verification in the appendices
complete the lower bound.

\paperpage{2}

\section{A rational cover by four cubes}\label{sec:2}

Call a cube of side strictly less than one a \textit{small cube}. Write $C=[0,1]^3$. We first cover most of $C$ by
two cubes whose orientations differ by a small angle. Two more cubes cover the residual slab and
column in Figure~\hyperref[figure:1]{1}.

\begin{diagram}{121}%
\put(0,0){\vectorpath{q 0.93 0.95 0.97 rg 25.59 26.39 m 110.63 11.08 l 145.21 38.86 l 60.17 54.17 l 25.59 26.39 l f Q}}%
\put(0,0){\vectorpath{q 0.56 0.6 0.65 RG 0.4 w 1 j 1 J [ 2.98883 2.98883 ] 0 d 25.59 26.39 m 60.17 54.17 l 145.21 38.86 l 60.17 54.17 m 60.17 113.7 l S Q}}%
\put(0,0){\vectorpath{q 0.88 0.7 0.63 rg 25.59 26.39 m 36.22 24.47 l 36.22 78.05 l 25.59 79.96 l 25.59 26.39 l f Q}}%
\put(0,0){\vectorpath{q 0.8 0.49 0.38 rg 36.22 24.47 m 40.54 27.95 l 40.54 81.52 l 36.22 78.05 l 36.22 24.47 l f Q}}%
\put(0,0){\vectorpath{q 0.91 0.95 0.95 rg 25.59 85.92 m 110.63 70.61 l 145.21 98.39 l 60.17 113.7 l 25.59 85.92 l f Q}}%
\put(0,0){\vectorpath{q 0.68 0.81 0.8 rg 25.59 85.92 m 110.63 70.61 l 110.63 64.66 l 25.59 79.96 l 25.59 85.92 l f Q}}%
\put(0,0){\vectorpath{q 0.46 0.68 0.67 rg 110.63 70.61 m 145.21 98.39 l 145.21 92.44 l 110.63 64.66 l 110.63 70.61 l f Q}}%
\put(0,0){\vectorpath{q 0.02 0.42 0.4 RG 0.4 w 1 j 1 J [] 0 d 25.59 79.96 m 110.63 64.66 l 145.21 92.44 l S Q}}%
\put(0,0){\vectorpath{q 0.13 0.19 0.24 RG 0.6 w 1 j 1 J [] 0 d 25.59 26.39 m 110.63 11.08 l 145.21 38.86 l 145.21 98.39 l 60.17 113.7 l 25.59 85.92 l 25.59 26.39 l 25.59 85.92 m 110.63 70.61 l 145.21 98.39 l 110.63 70.61 m 110.63 11.08 l S Q}}%
\put(85.29,8.26){\makebox[0pt][l]{$x$}}%
\put(130.75,22.26){\makebox[0pt][l]{$1-z$}}%
\put(148.73,67.68){\makebox[0pt][l]{$y$}}%
\put(0,0){\vectorpath{q 0.02 0.42 0.4 RG 0.4 w 1 j 1 J [] 0 d 109.75 89.13 m 151.17 104.46 l S Q}}%
\put(152.36,102.51){\makebox[0pt][l]{$y>L$}}%
\put(0,0){\vectorpath{q 0.71 0.27 0.12 RG 0.4 w 1 j 1 J [] 0 d 30.91 51.03 m 46 48.31 l S Q}}%
\put(0,0){\vectorpath{q 1 1 1 rg 46.2 43.38 45.58 9.87 re f Q}}%
\put(47.69,46.42){\makebox[0pt][l]{$x,1-z\le\varepsilon$}}%
\put(0,0){\vectorpath{q 0.87 0.93 0.92 rg 218.35 26.39 m 303.39 11.08 l 337.97 38.86 l 252.93 54.17 l 218.35 26.39 l f Q}}%
\put(0,0){\vectorpath{q 0.88 0.69 0.62 rg 218.35 27.28 m 228.98 25.37 l 228.98 68.53 l 218.35 70.44 l 218.35 27.28 l f Q}}%
\put(0,0){\vectorpath{q 0.8 0.49 0.38 rg 228.98 25.37 m 233.3 28.84 l 233.3 72 l 228.98 68.53 l 228.98 25.37 l f Q}}%
\put(0,0){\vectorpath{q 0.94 0.85 0.82 rg 218.35 70.44 m 228.98 68.53 l 233.3 72 l 222.67 73.91 l 218.35 70.44 l f Q}}%
\put(0,0){\vectorpath{q 0.02 0.42 0.4 RG 0.6 w 1 j 1 J [] 0 d 218.35 26.39 m 303.39 11.08 l 337.97 38.86 l 252.93 54.17 l 218.35 26.39 l S Q}}%
\put(0,0){\vectorpath{q 0.71 0.27 0.12 RG 1 w 1 j 1 J [] 0 d 218.35 26.39 m 218.35 70.44 l S Q}}%
\put(0,0){\vectorpath{q 0.13 0.19 0.24 RG 0.4 w 1 j 1 J [] 0 d 303.39 11.08 m 319.08 8.26 l S Q}}%
\put(0,0){\vectorpath{q 0.13 0.19 0.24 RG 0.39 w 0 j 1 J [] 0 d 0.13 0.19 0.24 rg 321.54 7.81 m 318.26 9.77 l 319.18 8.24 l 317.79 7.12 l 321.54 7.81 l B Q}}%
\put(325.61,6){\makebox[0pt][l]{$u$}}%
\put(0,0){\vectorpath{q 0.13 0.19 0.24 RG 0.4 w 1 j 1 J [] 0 d 252.93 54.17 m 264.38 63.36 l S Q}}%
\put(0,0){\vectorpath{q 0.13 0.19 0.24 RG 0.31 w 0 j 1 J [] 0 d 0.13 0.19 0.24 rg 266.32 64.92 m 262.7 63.74 l 264.45 63.42 l 264.38 61.64 l 266.32 64.92 l B Q}}%
\put(270.28,63.56){\makebox[0pt][l]{$v$}}%
\put(0,0){\vectorpath{q 0.13 0.19 0.24 RG 0.4 w 1 j 1 J [] 0 d 218.35 70.44 m 218.35 92.97 l S Q}}%
\put(0,0){\vectorpath{q 0.13 0.19 0.24 RG 0.4 w 0 j 1 J [] 0 d 0.13 0.19 0.24 rg 218.35 95.47 m 217 91.9 l 218.35 93.07 l 219.69 91.9 l 218.35 95.47 l B Q}}%
\put(215.91,99.55){\makebox[0pt][l]{$h$}}%
\put(202.12,68.45){\makebox[0pt][l]{$1/2$}}%
\put(0,0){\vectorpath{q 0.02 0.42 0.4 RG 0.4 w 1 j 1 J [] 0 d 303.25 33.55 m 345.63 54.15 l S Q}}%
\put(346.82,51.38){\makebox[0pt][l]{$h=0$}}%
\put(237.05,73.82){\makebox[0pt][l]{$u,v\le\varepsilon$}}%
\end{diagram}

\anchorhere{figure:1}\textbf{Figure 1:} Left, the first two cubes can miss points only in the shaded regions. Right, in local
coordinates the last two cubes each cover a thickened square and half of the column. Thicknesses are
exaggerated.

Set $t=1/1000$, $\varepsilon=1/300$, and write

\[
c_r=\frac{1-r^2}{1+r^2},\qquad
s_r=\frac{2r}{1+r^2},\qquad
P_r(x,y,z)=(c_r x+s_r z,-s_r x+c_r z,y).
\]

Use $A,B$ as subscripts for $t,t/4$, respectively, and let $L=c_B=15999999/16000001$. Each row of
the following display specifies a cube by $b\le p\le b+d\mathbf{1}$, componentwise.

\[
\begin{array}{@{}rlll@{}}
 &p&b&d\\
1&P_t(x,y,z)&(0,-s_A,0)&L\\
2&P_{t/4}(1-x,y,1-z)&(0,-s_B,0)&L\\
3&M(x,1-z,y)^\top&(-80,-5,-750)&1466\\
4&M(x,1-z,1-y)^\top&(-80,-5,-750)&1466
\end{array}
\quad M=\begin{pmatrix}
1356&-75&560\\0&1456&195\\-565&-180&1344
\end{pmatrix}.
\]

Since $c^2_r+s^2_r=1$, the maps $P_r$ are orthogonal. Taking row products gives $MM^{\top}=1469^{2}I$. Thus
the first pair has side $L$ and the second pair has side $1466/1469$. Both are strictly less than one.

\textbf{Locating the uncovered set.}\quad When $y\le L$, membership in cube 1 amounts to $z\le\min(f,g)$ and
membership in cube 2 to $1-z\le\min(j,k)$, where

\[
f=\frac{L-c_Ax}{s_A},\qquad g=\frac{L-s_A(1-x)}{c_A},\qquad
j=\frac{c_Bx}{s_B},\qquad k=1-\frac{s_Bx}{c_B}.
\]

For example the upper bound $-s_{A}x+c_{A}z\le L-s_A$ gives $z\le g$. The lower bounds hold throughout
$C$. For cube 2 the same substitution uses $1-x,1-z$ and $L=c_B$.

All four functions are affine. We have $f(0)>1$, $j(1)>1$, $f(1)=15t/[16(1+t^2/16)]>s_B/c_B$,
$g(0)>1-\varepsilon$, and $s_B/c_B<\varepsilon$. Checking the endpoints gives $f+j,f+k,g+k>1$ throughout.
If a point misses both cubes, one bound from each pair must sum to less than one. Only $z>g$ and
$1-z>j$ remain possible. Thus $1-z<\varepsilon$ and $x<(1-z)s_B/c_B<\varepsilon$.

\textbf{Closing the two gaps.}\quad In coordinates $(u,v,h)$ the three rows of $M$ range over $[-75,1356]$,
$[0,1456]$ and $[-745,672]$ on the union of the unit square $h=0$ and the segment $u=v=0$,
$0\le h\le1/2$. This follows by evaluating their vertices. The spare distance to each bound is at least $5$.
Thickening the square to $h\le\varepsilon$ costs at most $1344\varepsilon<5$ per row. Thickening the segment to $u,v\le\varepsilon$
costs at most $1456\varepsilon<5$. Cube 4 covers $y>L$ since $1-L<\varepsilon$. Cubes 3 and 4 cover the column
since $\min(y,1-y)\le1/2$. This proves $q(3)\le4$.

\paperpage{3}

\section{From a covering to finite sets of points}\label{sec:3}

If all three types of pairwise transition occur on the boundary of a face, the three covering cubes must
share a point on that face. We first show why this condition matters.

\subsection{Three cubes suffice on the edges}\label{sec:3.1}

In the notation of Section~\hyperref[sec:2]{2} take $(c,s)=(c_{1/20000},s_{1/20000})$ and $(d,t)=(c_{1/100},s_{1/100})$. Use the
two matrices

\[
N=\begin{pmatrix}120&0&35\\-21&100&72\\-28&-75&96\end{pmatrix},
\qquad V=\begin{pmatrix}c&s&0\\-sd&cd&t\\st&-ct&d\end{pmatrix}.
\]

The first cube uses $N(x,y,z)^{\top}$ with lower bounds $(0,-21,-103)$ and span $125\cdot99/100$ in each
row. The second uses $V(x,y,1-z)^{\top}$ with lower bounds $(0,-sd,-ct)$ and span $c$. Reflect the
second by $(x,y,z)\mapsto(1-x,1-y,z)$ to get the third. These are small cubes since $NN^{\top}=125^{2}I$
and $VV^{\top}=I$.

The first cube contains $z\le1/32$ in $C$. Above the stated lower bounds its three maxima there are
$120+35/32$, $121+72/32$ and $103+96/32$. The second contains the top triangle $x+y\le1$, $z=1$
and the strip $y=0$, $0\le1-z\le31/32$. Their vertices satisfy the lower bounds. For the upper
bounds it suffices to check

\[
d(c+s)\le c,\quad sd+31t/32\le c,\quad t(c+s)+31d/32\le c,
\]

which follow by substitution. The two triangles cover the top. The two strips meet the bottom layer
on all four vertical edges. Yet at $(1,1/200,1/2)$ the first row of $N$ gives $137.5$, the first row of $V$
gives $c+s/200$, and the reflected second row gives $199cd/200+t/2>c$. All three miss this point.
In fact no small cube can complete the last two to a cover of $C$ (Appendix~\hyperref[sec:B.6]{B.6}).

\subsection{Transitions and triple points}\label{sec:3.2}

Suppose now that three small cubes $A,B,D$ cover $C$. Assign each vertex one containing cube, its
\textit{owner}. If both ends of an edge have the same owner, convexity gives it the entire edge. Otherwise
the end owners meet that edge in closed intervals. If they intersect, choose a transition point in their
intersection. If there is a gap, the third cube covers its closure. Insert this cube between the end
owners and mark the two transitions. Thus a chain $ABD$ with cuts $b\le c$ assigns $[0,b],[b,c],[c,1]$ to
the three owners in order. Degenerate intervals are allowed.

\anchorhere{thm:2}\textbf{Lemma 2} (Face condition)\textbf{.} \textit{If the boundary of a face has transitions of all three types} $AB,BD,DA$\textit{, there is a point of that face in all three cubes.}

\textit{Proof.} Choose one transition of each type. If these points are collinear, the middle point belongs to
the label shared by the two outer points by convexity, hence to all three. Coincidences are immediate.
Otherwise label the points of types $AB,BD,DA$ by $A,B,D$, respectively. Subdivide each side of
their triangle into $n$ equal parts and triangulate by parallels. Label each new boundary vertex by the
cube common to the ends of its side and each interior vertex by any covering cube. Exactly one
boundary edge has labels $A,B$. Counting such edges in small triangles counts interior edges twice.
A triangle with two colors contributes zero or two such edges. Thus the odd total forces a tricolored
triangle, as in Sperner's lemma \cite{ref6}. As $n\rightarrow\infty$, compactness and closedness give the desired triple
point.\proofend

Record the owned vertices, each transition in its two cubes and one such face point in all three. These
\textit{point tables} characterize covering for a fixed placement (Proposition~\hyperref[thm:A.1]{A.1}). For small cubes a common
point must even occur in the open target (Proposition~\hyperref[thm:B.4]{B.4}). The case analysis uses only the prescribed
points on the closed faces. It does not impose a positive distance from their edges.

\paperpage{4}

\section{Thirteen contact patterns}\label{sec:4}

Along a fixed direction the four edges come in two opposite pairs. We call parallel edges at distance
$\sqrt{2}$ opposite. Several constraints on the point tables depend only on which cubes receive points on
which edges.

\anchorhere{thm:3}\textbf{Lemma 3} (Geometric restrictions)\textbf{.} \textit{Let} $K$ \textit{be a small cube.}

\itemline \textit{1. It contains no antipodal vertices of} $C$ \textit{and no three vertices of the same parity, where parity is the coordinate sum modulo two. If it contains four vertices they form a face.}

\itemline \textit{2. If it contains a face diagonal it misses the boundary of the opposite face.}

\itemline \textit{3. If it contains closed segments on opposite edges, their lengths sum to less than one. If their coordinate intervals are} $[a,b]$ \textit{and} $[c,d]$ \textit{with} $b\ge c$ \textit{and} $d\ge a$\textit{, then}

\[
(1+b-c)(1+d-a)<2.\tag{1}\label{eq:1}
\]

\itemline \textit{4. If it contains a closed segment on} each \textit{of four parallel edges, their total length is strictly less than one, even when some segments are points.}

\textit{Proof of part 3.} Subtract the points on one segment from those on the other. Up to symmetries we
obtain $(1,1,t)$ for $-v\le t\le u$, where $u=b-c$, $v=d-a$. If either is negative, $u+v<1$ follows
at once. Otherwise let $X,Y$ be the images of the two endpoint differences in the orthonormal frame
of $K$. Their squared norms are $2+u^2,2+v^2$. Since each coordinate has absolute value less than
one, all $|X_i|>u$ and $|Y_i|>v$. Any disagreement of signs would give $X\cdot Y<2-uv$, contradicting
orthogonality. Also

\[
\sum_i(1-|X_i|)=\sum_i\frac{1-X_i^2}{1+|X_i|}<1-u.
\]

The analogous bound holds for $Y$. Thus $2-uv=X\cdot Y\ge 3-\sum_i(1-|X_i|)-\sum_i(1-|Y_i|)>1+u+v$,
proving both claims. Parts 1, 2 and 4 are proved in Appendix~\hyperref[sec:B]{B}.\proofend

Parts 1 and 3 already rule out a cover of the edges by two small cubes. They would have to own
opposite faces, yet their lengths on two opposite joining edges would sum to less than two. The third
cube makes the face condition essential to the remaining analysis.

\textbf{Enumeration.}\quad In binary vertex order $000,\ldots,111$ write the eight owners, followed by a hexadecimal mask recording the edges with an insertion. Order edges first by free coordinate $x,y,z$, then by
the other two bits in binary order, starting at bit zero. For instance, \texttt{AAAABBDD/006} inserts the third
cube on $x01$ and $x10$. Here and below $x01$ abbreviates $(x,0,1)$. The reductions are as follows.

\anchorhere{table:1}\textbf{Table 1:} Patterns after each necessary condition. The last column identifies coordinate permutations,
reflections and renamings of the cubes.

\begin{grid}{lrr}
Constraints applied & Labeled patterns & Orbits \\
\midrule
Vertex restrictions and legal insertions & 87,840 & 377 \\
Opposite boundary of a face diagonal & 6,624 & 46 \\
An entire edge and a point on its opposite & 5,760 & 40 \\
Total length in each of the three directions & 2,808 & 16 \\
Three direct contradictions & 2,304 & 13 \\
\end{grid}

Each direction requires total length four. Use part 4 for a cube present on all four edges. Otherwise
allow one per occupied opposite pair, strictly less if both edges occur. Discard a pattern if the resulting
sum is too small, including equality with any strict bound. Appendix~\hyperref[sec:D]{D} derives the list by hand,
checks the counts and proves the last three contradictions. The thirteen surviving tables appear in
Appendix~\hyperref[sec:F]{F}.

\paperpage{5}

\section{A width test that retains first-order information}\label{sec:5}

For a finite, nonempty list $F=(P_a)$ in $\mathbb{R}^3$, define

\[
w(F)=\min_{U\in\mathrm O(3)}\max_{i=1,2,3}
\left(\max_a(UP_a)_i-\min_a(UP_a)_i\right).
\]

Compactness gives the minimum. We have $w(F)<1$ precisely when $F$ fits in a small cube. Indeed,
use the three minima as lower bounds and any side length strictly between the maximum width and
one. Equivalently one orthogonal matrix must satisfy

\[
1-\bigl[U(P_a-P_b)\bigr]_i>0\qquad(a\ne b,\ i=1,2,3)\tag{2}\label{eq:2}
\]

for all \textit{ordered} pairs. At a fixed position the three cubes may choose different frames. An exclusion
for just one of the three lists suffices.

\textbf{The equality obstruction.}\quad For any admissible positions the coordinate frame gives all widths at
most one. In each of the thirteen patterns at least one list contains both ends of an edge. Hence
the coordinate frame attains a common maximum width of exactly one. The lower bound amounts
to excluding any strict improvement, including by rotations arbitrarily close to a coordinate frame.
Appendix~\hyperref[sec:B.7]{B.7} gives the precise optimization statement and recovers all three translations from any
positive margin.

\subsection{Representing frames up to cube symmetry}\label{sec:5.1}

Permuting rows or negating a row preserves the system (\hyperref[eq:2]{2}). We can take $U\in\mathrm{SO}(3)$ and represent it
by a unit quaternion $q=(w,x)$ acting on pure vectors by $v\mapsto qv\bar{q}$ \cite{ref7}. Choose a representative of
maximal $|w|$ under left multiplication by rotations of the cube. A coordinate half-turn can move any
component into the scalar slot, so we may take $w>0$. Put $q_i=x_i/w$. Comparing the scalar part
with those obtained by quarter-turns $(1,\pm e_i)/\sqrt{2}$ and by $(1,\pm1,\pm1,\pm1)/2$ gives

\[
|q_i|\le\sqrt{2}-1<27/64,\qquad\sum_i|q_i|\le 1.\tag{3}\label{eq:3}
\]

The sharp inequalities describe the standard cubic fundamental zone in Rodrigues coordinates \cite{ref8}.
Sort the three magnitudes as $T,TR,TRS$ in decreasing order. The six permutations and eight signs
give 48 copies of $[0,27/64]\times[0,1]^2$. We may discard a subbox if $T(1+R+RS)>1$ at its lower
corner.

\subsection{Normalizing a tight inequality}\label{sec:5.2}

Take $Q=(1,q_1,q_2,q_3)$. For a cyclic order $i,j,k$ let $X,Y,Z$ denote the corresponding components
of $P_a-P_b$. Multiplying (\hyperref[eq:2]{2}) by $\Vert Q\Vert^2$ gives the necessary inequality

\[
F=d(1-X)+\alpha Y+\beta Z+2(q^2_j+q^2_k)>0,\tag{4}\label{eq:4}
\]

\[
d=1+q^2_i-q^2_j-q^2_k,\quad \alpha=2(q_k-q_{i}q_j),\quad \beta=-2(q_j+q_{i}q_k).
\]

For interval coordinates, maximize the expression over the coordinate bounds. Since $d>0$, choose
the lower end for $X$. The signs of $\alpha,\beta$ are fixed on each of $S<T$ and $S>T$ in each chart. Only
the smallest magnitude can be overtaken by the product of the other two, and the comparison is $TRS$
versus $T^{2}R$.

If the chosen $X$ is identically one, divide by $m=\max(|q_j|,|q_k|)$. The ratios $q_j/m,q_k/m$ are signed
monomials in $1,R,S,RS$. After division we still have a polynomial of degree at most two in each
of $T,R,S$. This retains a first-order restriction even as $m\rightarrow0$. A strictly feasible orientation can
be perturbed to avoid zero components, ties and $S=T$ simultaneously in every equivalent frame.
Appendix~\hyperref[sec:E]{E} justifies this use of open conditions, including the treatment of position boundaries.

\paperpage{6}

\section{Certifying a continuous family of configurations}\label{sec:6}

A \textit{control table} assigns a closed interval to each coordinate of each point of one list. A family of such
tables with endpoints $L_{jak},H_{jak}$ specifies

\[
\sum_j\lambda_j L_{jak}\le (P_a)_k\le\sum_j\lambda_j H_{jak},
\qquad\lambda_j\ge0,\qquad\sum_j\lambda_j=1.\tag{5}\label{eq:5}
\]

The same coefficients are used throughout the list. We can allow arbitrary convex weights or take the
weights of an interpolation formula. For example, a bound $g\le xy/4$ on $[0,1]^2$ uses the four upper
endpoints $0,0,0,1/4$ with weights $(1-x)(1-y),x(1-y),(1-x)y,xy$. A \textit{template} is an explicitly
parameterized family of necessary points for which we prove infeasibility in every orientation.

\textbf{The certificate.}\quad Rescale each angular subinterval to $[0,1]$. Express the normalized upper bounds
from (\hyperref[eq:4]{4}) in the tensor product of the degree-two Bernstein bases in the three angular variables. Include
the strict side condition $S-T>0$ or $T-S>0$ when the choice of endpoints requires it. Here

\[
B_a^n(t)=\binom{n}{a}t^a(1-t)^{n-a},\qquad
\sum_{a=0}^n B_a^n(t)=1.
\]

The nonnegativity of the basis gives the usual polynomial range enclosure \cite{ref9}. Linear programming
can exploit the joint constraints on these basis values \cite{ref10}. We need only the following implication.

\anchorhere{thm:4}\textbf{Proposition 4.} \textit{Let} $M$ \textit{have as rows the coefficients of the required positive polynomials, in columns indexed by the angular basis and the position controls. If there is a vector} $z\ge0$\textit{,} $z\ne0$\textit{, with}
$z^{\top}M\le0$ \textit{entrywise, the family is impossible on the specified angular region.}

\textit{Proof.} At a feasible point the products of the angular basis values and the common position weights
give a vector $\mu\ge0$ with $M\mu>0$. This would imply $0<z^{\top}M\mu\le0$.\proofend

We can also multiply a row by local variables or their complements and raise the degrees of the
common basis. These factors are positive in the interior, which suffices by continuity of the original
strict system. The verifier checks the final weighted sums with integers. Neither the solver used to
find weights nor its numerical tolerance enters this implication.

\textbf{From one chart to a proof.}\quad For each position family the verifier checks a partition of each of the
48 charts into closed boxes. Every box that can meet (\hyperref[eq:3]{3}) must have a witness for each required side.
The rows receiving positive weight may vary between boxes. This allows different point pairs to
obstruct different orientations, even for the same six fixed points. Appendix~\hyperref[sec:E.3]{E.3} gives the formula
used to compute each coefficient.

\textbf{A two-row example.}\quad Consider the six points $100,101,b00,c01,d10,(1,1/2,1)$ with $b,c,d\ge0$
and $b+c+d=1$. Take $(q_1,q_2,q_3)=(-T,-TR,-TRS)$. The third rows for the two differences
$101-d10$ and $101-b00$ divided by $2T$ require positivity of

\[
A=T(1+R^2)-(1-d)R(1+TS)-(1-TR^{2}S),
\]

\[
B=T(1+R^2)-(1-b)R(1+TS).
\]

The first recorded certificate for these points has weight ratio $37:17$. Put $H=54T-37+R(54T- 17+20TS)$. Substitution yields

\[
H-37A-17B=(20b+37c)R(1+TS)+(54+37S)TR(1-R)\ge0.
\]

The function $H$ is affine in $R$. At $R=0$ it is negative, and at $R=1$ it is at most $128T-54\le0$.
Thus $37A+17B\le0$ on this entire chart. The other charts can use different weights. This particular
calculation can also be read coefficient by coefficient since $R(1-R)=B^2_1(R)/2$.

\paperpage{7}

\section{Two cubes on a truncated prism}\label{sec:7}

In \texttt{AAAABBDD/000} we can eliminate the frame of $A$. Cube $A$ contains the face $x=0$. Cubes $B,D$
own the edges at $(x,y)=(1,0),(1,1)$ respectively. For $i=0,1$ let $\alpha_i,\gamma_i$ denote the cuts on $x0i,x1i$,
and $T_i=(1,t_i,i)$ the cut on $1yi$. By Lemma~\hyperref[thm:2]{2} there is a common point $Q_i=(x_i,y_i,i)$ of all three
cubes. Set

\[
H_i=\max(\alpha_i,\gamma_i,x_i).
\]

The four-segment bound gives $\sum_i(\alpha_i+\gamma_i)<1$. The independent full-face bound in Lemma~\hyperref[thm:B.2]{B.2}
gives $H_0+H_1<1$ because all three points in each maximum belong to $A$. Both $B$ and $D$ contain
$[Q_i,T_i]$. Intersect this segment with $x=H_i$ to obtain $R_i=(H_i,b_i,i)$. The two cubes must contain,
respectively,

\[
F_J=\bigcup_{i=0,1}\{(1,e_J,i),(H_i,e_J,i),T_i,R_i\},
\qquad e_B=0,\qquad e_D=1.\tag{6}\label{eq:6}
\]

We no longer require $R_i\in A$. In particular, an obstruction to fitting these two lists in small cubes
rules out this pattern.

\begin{diagram}{122}%
\put(0,0){\vectorpath{q 0.91 0.95 0.95 rg 109.49 16.46 m 109.49 108.3 l 158.3 108.3 l 158.3 16.46 l 109.49 16.46 l f Q}}%
\put(0,0){\vectorpath{q 0.27 0.34 0.42 RG 0.4 w 1 j 1 J [] 0 d 42.08 16.46 m 42.08 108.3 l 158.3 108.3 l 158.3 16.46 l 42.08 16.46 l S Q}}%
\put(0,0){\vectorpath{q 0.08 0.25 0.45 RG 1.2 w 1 j 1 J [] 0 d 109.49 108.3 m 42.08 108.3 l 42.08 16.46 l 82.75 16.46 l S Q}}%
\put(0,0){\vectorpath{q 0.02 0.42 0.4 RG 1.2 w 1 j 1 J [] 0 d 82.75 16.46 m 158.3 16.46 l 158.3 53.19 l S Q}}%
\put(0,0){\vectorpath{q 0.71 0.27 0.12 RG 1.2 w 1 j 1 J [] 0 d 109.49 108.3 m 158.3 108.3 l 158.3 53.19 l S Q}}%
\put(0,0){\vectorpath{q 0 0 0 RG 0.6 w 1 j 1 J [] 0 d 71.13 86.26 m 158.3 53.19 l S Q}}%
\put(0,0){\vectorpath{q 0.02 0.42 0.4 RG 0.4 w 1 j 1 J [ 2.98883 1.99255 ] 0 d 109.49 16.46 m 109.49 108.3 l S Q}}%
\put(0,0){\vectorpath{q 0 0 0 rg 84.15 16.46 m 84.15 17.23 83.52 17.85 82.75 17.85 c 81.98 17.85 81.36 17.23 81.36 16.46 c 81.36 15.69 81.98 15.06 82.75 15.06 c 83.52 15.06 84.15 15.69 84.15 16.46 c f Q}}%
\put(0,0){\vectorpath{q 0 0 0 rg 110.88 108.3 m 110.88 109.07 110.26 109.69 109.49 109.69 c 108.71 109.69 108.09 109.07 108.09 108.3 c 108.09 107.53 108.71 106.91 109.49 106.91 c 110.26 106.91 110.88 107.53 110.88 108.3 c f Q}}%
\put(0,0){\vectorpath{q 0 0 0 rg 159.69 53.19 m 159.69 53.96 159.07 54.59 158.3 54.59 c 157.53 54.59 156.9 53.96 156.9 53.19 c 156.9 52.42 157.53 51.8 158.3 51.8 c 159.07 51.8 159.69 52.42 159.69 53.19 c f Q}}%
\put(0,0){\vectorpath{q 0 0 0 rg 72.53 86.26 m 72.53 87.03 71.9 87.65 71.13 87.65 c 70.36 87.65 69.74 87.03 69.74 86.26 c 69.74 85.49 70.36 84.86 71.13 84.86 c 71.9 84.86 72.53 85.49 72.53 86.26 c f Q}}%
\put(0,0){\vectorpath{q 0 0 0 rg 110.88 71.71 m 110.88 72.48 110.26 73.1 109.49 73.1 c 108.71 73.1 108.09 72.48 108.09 71.71 c 108.09 70.94 108.71 70.31 109.49 70.31 c 110.26 70.31 110.88 70.94 110.88 71.71 c f Q}}%
\put(78.45,9.51){\makebox[0pt][l]{$\alpha_i$}}%
\put(95.02,113.37){\makebox[0pt][l]{$\gamma_i=H_i$}}%
\put(104.43,7.49){\makebox[0pt][l]{$H_i$}}%
\put(161.82,51.08){\makebox[0pt][l]{$T_i$}}%
\put(59.12,90){\makebox[0pt][l]{$Q_i$}}%
\put(111.68,75.11){\makebox[0pt][l]{$R_i$}}%
\put(62.15,45.88){\makebox[0pt][l]{$A$}}%
\put(137.27,87.21){\makebox[0pt][l]{$D$}}%
\put(137.47,32.1){\makebox[0pt][l]{$B$}}%
\put(39.96,7.8){\makebox[0pt][l]{$0$}}%
\put(156.18,7.8){\makebox[0pt][l]{$1$}}%
\put(39.84,113.37){\makebox[0pt][l]{$y$}}%
\put(161.82,14.74){\makebox[0pt][l]{$x$}}%
\put(0,0){\vectorpath{q 0.9 0.94 0.94 rg 296.57 16.46 m 345.39 16.46 l 345.39 108.3 l 267.52 108.3 l 296.57 16.46 l f Q}}%
\put(0,0){\vectorpath{q 0.27 0.34 0.42 RG 0.4 w 1 j 1 J [] 0 d 229.17 16.46 m 229.17 108.3 l 345.39 108.3 l 345.39 16.46 l 229.17 16.46 l S Q}}%
\put(0,0){\vectorpath{q 0.02 0.42 0.4 RG 0.8 w 1 j 1 J [] 0 d 296.57 16.46 m 345.39 16.46 l 345.39 108.3 l 267.52 108.3 l 296.57 16.46 l S Q}}%
\put(0,0){\vectorpath{q 0.02 0.42 0.4 rg 298.37 16.46 m 298.37 17.45 297.56 18.25 296.57 18.25 c 295.58 18.25 294.78 17.45 294.78 16.46 c 294.78 15.47 295.58 14.66 296.57 14.66 c 297.56 14.66 298.37 15.47 298.37 16.46 c f Q}}%
\put(0,0){\vectorpath{q 0.02 0.42 0.4 rg 347.18 16.46 m 347.18 17.45 346.38 18.25 345.39 18.25 c 344.4 18.25 343.59 17.45 343.59 16.46 c 343.59 15.47 344.4 14.66 345.39 14.66 c 346.38 14.66 347.18 15.47 347.18 16.46 c f Q}}%
\put(0,0){\vectorpath{q 0.02 0.42 0.4 rg 347.18 108.3 m 347.18 109.29 346.38 110.09 345.39 110.09 c 344.4 110.09 343.59 109.29 343.59 108.3 c 343.59 107.31 344.4 106.51 345.39 106.51 c 346.38 106.51 347.18 107.31 347.18 108.3 c f Q}}%
\put(0,0){\vectorpath{q 0.02 0.42 0.4 rg 269.31 108.3 m 269.31 109.29 268.51 110.09 267.52 110.09 c 266.53 110.09 265.73 109.29 265.73 108.3 c 265.73 107.31 266.53 106.51 267.52 106.51 c 268.51 106.51 269.31 107.31 269.31 108.3 c f Q}}%
\put(227.04,7.8){\makebox[0pt][l]{$0$}}%
\put(227.03,111.82){\makebox[0pt][l]{$z$}}%
\put(348.9,14.74){\makebox[0pt][l]{$x$}}%
\put(291.02,7.49){\makebox[0pt][l]{$H_0$}}%
\put(343.27,7.8){\makebox[0pt][l]{$1$}}%
\put(261.96,112.93){\makebox[0pt][l]{$H_1$}}%
\put(303.94,60.68){\makebox[0pt][l]{$\operatorname{proj}_{xz}\mathcal{V}$}}%
\put(305.81,24.39){\makebox[0pt][l]{$1-H_0$}}%
\put(295.35,96.03){\makebox[0pt][l]{$1-H_1$}}%
\end{diagram}

\anchorhere{figure:2}\textbf{Figure 2:} Left, a section at $z=i$ with $H_i=\gamma_i$. The colored segments are the assigned boundary
intervals. Right, the projection of the prism along $y$. At each of the four indicated vertices the two
cubes must share a point on the corresponding $y$-parallel segment.

\anchorhere{thm:5}\textbf{Theorem 5} (Prism inequality)\textbf{.} \textit{For all} $H_i,t_i,b_i\in[0,1]$ \textit{with} $H_0+H_1\le1$\textit{, the two sets in} (\hyperref[eq:6]{6}) \textit{satisfy}
$\max\{w(F_B),w(F_D)\}\ge1$\textit{.}

For fixed $H_0,H_1$, simultaneous feasibility for some $t_i,b_i$ would mean that two small cubes cover

\[
\mathcal{V}=\{(x,y,z)\in C:x\ge(1-z)H_0+zH_1\},
\]

each containing its assigned side $y=e_J$. Indeed, the four side points span each such side by
convexity. The convex hull of the four common points projects onto the whole trapezoid in Figure~\hyperref[figure:2]{2}.
Each $y$-parallel segment therefore has a common point, and the two cubes cover it from its ends.
Conversely, in such a cover the two closed intervals on each of the four extreme segments must meet,
giving the required $T_i,R_i$.

It suffices to prove the theorem for $H_0+H_1=1$. Otherwise raise $H_1$ to $1-H_0$ and take a new
common point on $[R_1,T_1]$. The side points move along already contained segments. Interchange the
two layers if needed so that $p=1-H_0\le1/2$. The two lengths in the $x$ direction are now $p$ and
$1-p$. Appendix~\hyperref[sec:G]{G} characterizes when the original contacts can be recovered. It also eliminates the
position variables for two fixed frames by at most $98$ affine tests.

This reduction also identifies the difficult boundary. At $p=0$ the short layer collapses to a line
segment, and the long layer is a full square. As $p$ tends to zero, an estimate that bounds a short-layer
height by an absolute constant can lose the information needed on the long layer. The next step
compares that height directly with $p$.

\paperpage{8}

\subsection{Proof of the prism inequality}\label{sec:7.1}

Use $1-x$ as first coordinate and measure height along $y$ from the assigned side. Write

\[
F(p;u,r,v,w)=\{000,p00,001,(1-p,0,1),0u0,pr0,0v1,(1-p,w,1)\}.
\]

Any one height can be decreased independently by moving toward its base point. At each base point
the two heights sum to one. Give the name $B$ to the cube with the larger sum of heights on the long
layer and, if necessary, reflect $y$. The profiles to be accommodated are

\[
B:(u,r,1-s,1-d),\quad D:(1-u,1-r,s,d),\quad s+d\le1.
\]

\textbf{A comparison at the short end.}\quad Let $t=\max(u,r)$. First suppose $t\le1/16$. In Table~\hyperref[table:2]{2}, $[t]$ means
either $(t,0)$ or $(0,t)$. Each row specifies profiles ruled out by Proposition~\hyperref[thm:4]{4} for all parameters in the
indicated range. See Appendix~\hyperref[sec:H.2]{H.2} for the substitutions and Lemma~\hyperref[thm:6]{6} for the verified inequalities.
Thus $B$ cannot reach a listed profile componentwise, and neither can $D$.

\anchorhere{table:2}\textbf{Table 2:} Thirteen exclusions for $F$. In the last two rows $t=pb$ and $(p,b)$ ranges over $[0,1/2]\times[0,1/4]$
and $[0,1/4]\times[0,1/2]$. The two rectangles include every required $(p,b)$ with $p,b\le1/2$ and
$pb\le1/16$.

\begin{grid}{lll}
Indices & Heights & Restrictions \\
\midrule
1 & $(1-t,1-t,3t/4,0)$ & $t/2\le p\le1/2$ \\
2 & $(1-t,1-t,3t/4,3t/4)$ & $0\le p\le t/2$ \\
3 & $(15/16,15/16,a,1-2a)$ & $p\le1/8,\quad 0\le a\le1/16$ \\
4, 5 & $([t],1-a,2a)$ & $p\le2t,\quad 0\le a\le3t/4$ \\
6, 7 & $([t],a,1-a)$ & $p\le t/2,\quad 0\le a\le3t/4$ \\
8, 11 & $(1-t,1-t,0,5b/4)$ & two rectangles \\
9, 10, 12, 13 & $([t],1-3t/4,1-5b/4)$ & two rectangles \\
\end{grid}

Both short-layer heights of $D$ are at least $1-t$. If $p\ge t/2$, row 1 gives $s<3t/4$. Otherwise row 2
gives $\min(s,d)<3t/4$. The option $d\le3t/4$ contradicts rows 6 and 7 for $B$, since $1-s\ge d$ and
we may choose $a=d$. Hence $s<3t/4$ in either case. This also eliminates $t=0$.

If $p\le2t$, then $p\le1/8$. Row 3 with $a=s$ gives $d<1-2s$. Now $B$ reaches $([t],1-s,2s)$,
contrary to rows 4 and 5. If $p\ge2t>0$, put $b=t/p$. Then $b\le1/2$, and row 8 or 11 gives $d<5b/4$.
Together with $s<3t/4$ this makes $B$ violate the last row.

\textbf{The remaining positions.}\quad Use a closed box in $(p,u,r,s,d)$ with subscripts $-,+$ for endpoints.
Apply $s+d\le1$ and the preceding exclusion. By decreasing heights we can test

\[
B:(u_{-},r_{-},1-s_{+},1-d_{+}),\quad D:(1-u_{+},1-r_{+},s_{-},d_{-}).
\]

When $s_{+}+d_{+}\ge1$, one more test preserves the sum of the two long heights. The intervals $[s,1-d]$
and $[1-d_{+},s_{+}]$ intersect since $s\le s_{+}$ and $1-d_{+}\le1-d$. At any intersection point $v$ we have
$1-v\le1-s$ and $v\le1-d$. Thus cube $B$ must accommodate $(u_{-},r_{-},1-v,v)$. The four corners
in $(p,v)$ suffice for interpolation over $[p_{-},p_{+}]\times[1-d_{+},s_{+}]$.

This test is useful when $s_{+}+d_{+}>1$. Independent lower bounds for the two long heights then sum
to less than one, although their actual sum is at least one. The verified tree for \texttt{prism} has 2,949 nodes.
Its 1,475 leaves consist of 33 scalar exclusions, 1,340 ordinary tests and 102 tests preserving the sum.
Appendix~\hyperref[sec:T.1]{T.1} traces one of these tests to its two polynomial inequalities in a particular chart. The
coverage checks in Appendix~\hyperref[sec:R]{R} and Lemma~\hyperref[thm:6]{6} certify the full closed domain, proving Theorem~\hyperref[thm:5]{5}.\proofend

\paperpage{9}

\section{Exhaustion of the cases and the lower bound}\label{sec:8}

\anchorhere{thm:6}\textbf{Lemma 6} (Finite verification)\textbf{.} \textit{All 193 templates and all individual tests at nonscalar leaves satisfy the coefficient test of Proposition~\hyperref[thm:4]{4}. Under the scalar implications in Appendix~\hyperref[sec:R.3]{R.3}, the eight trees cover their root domains. Each leaf yields a scalar contradiction or width exclusions covering all its alternatives.}

The data, checking procedure and proof of the lemma are given in Appendices R--T.

\anchorhere{table:3}\textbf{Table 3:} Scope of the integer verification. An orientation test excludes one family of points in \textit{all}
frames. The last column includes the templates. The group names link to proofs and the pattern codes
to point tables. The four patterns in \texttt{six} use 1, 1, 3 and 16 templates.

\begin{dense}{llrrr}
Group & Pattern & Templates & Position nodes & Orientation tests \\
\midrule
\texttt{prism} & \texttt{AAAABBDD/000} & 13 & 2,949 & 1,455 \\
\texttt{crossed} & \texttt{AAAABBDD/006} & 17 & 15,153 & 7,104 \\
\texttt{corner} & \texttt{AAAABBBD/002} & 23 & 4,723 & 2,251 \\
\texttt{double} & \texttt{AAAABBBD/006} & 15 & 4,930 & 2,793 \\
\texttt{pair} & \texttt{AAABDBDB/000} & 40 & 5,871 & 2,976 \\
\texttt{insert} & \texttt{AAABDBDB/002} & 8 & 3,829 & 1,823 \\
\texttt{adjacent} & \texttt{AAABDDDB/002} & 23 & 0 & 23 \\
\texttt{diagonal} & \texttt{AAABDBDD/000} & 12 & 0 & 12 \\
\texttt{six} & Patterns 9--12 & 21 & 0 & 21 \\
\texttt{single} & \texttt{AAAABBDD/001} & 21 & 3,973 & 2,232 \\
\midrule
Total & 13 patterns & 193 & 41,428 & 20,690 \\
\end{dense}

\textbf{What is certified.}\quad Each position node starts with a closed box. Necessary inequalities shrink
the box using rational arithmetic and outward rounding. The verifier checks that the recorded box
contains the recomputed feasible region. Each internal node has two children whose boxes reproduce
the recorded box. A leaf must give a scalar contradiction, exclude a single cube, or exclude two cubes
on the two sides of the same comparison. In the last case each side has its own orientation test. The
three frames are independent. We first check all width certificates, then derive the scalar implications
using only the templates and geometry, and finally check the trees.

There are eight trees because \texttt{double} starts with two comparisons of opposite sense. Their $20{,}718$
leaves give $1{,}378$ scalar contradictions, $18{,}183$ single tests and $1{,}157$ pairs. Including the templates
gives $193+18,183+2\cdot1,157=20,690$ orientation tests. The verifier checks every angular
subdivision and all $86{,}244{,}306$ resulting weighted coefficients. The inequalities underlying the
partition are proved in the case analyses indexed in Appendix~\hyperref[sec:A]{A}. Appendix~\hyperref[sec:R]{R} specifies the coverage
argument.

\textit{Proof of Theorem~\hyperref[thm:1]{1}.} Suppose three small cubes cover $C$. Their assigned points satisfy Lemma~\hyperref[thm:2]{2} and
all the strict inequalities (\hyperref[eq:2]{2}). By Lemma~\hyperref[thm:3]{3} and the finite enumeration one of the thirteen patterns
must be strictly feasible. For each pattern combine the geometric implications in its case proof with
Lemma~\hyperref[thm:6]{6}. Induction from the leaves to the roots excludes every residual position. This contradicts
strict feasibility. A cover by fewer cubes would yield one by three on repeating a cube. The
construction of Section~\hyperref[sec:2]{2} now gives $q(3)=4$.\proofend

\textbf{Scope.}\quad The result determines the number of cubes in dimension three. It also gives the exact
optimum of the common width for every surviving contact pattern, namely one. It does not determine
the least common side length for a four-cube cover and makes no assertion about the minimum
number in higher dimensions.

\paperpage{10}

\begingroup\small\phantomsection\endgroup

\section*{How to check the proof}

\textbf{Geometric argument.}\quad The construction in Section~\hyperref[sec:2]{2} proves the upper bound by rational inequalities.
For the converse, Proposition~\hyperref[thm:A.1]{A.1} identifies the exact data needed on edges and faces. The inequalities
of Appendix~\hyperref[sec:B]{B}, the midpoint calculation in Appendix~\hyperref[sec:C]{C} and the enumeration in Appendix~\hyperref[sec:D]{D} give the
thirteen tables in Appendix~\hyperref[sec:F]{F}. The case index links each table to its proof. All consequences used
from one case in another are stated with their hypotheses.

\textbf{Finite verification.}\quad Each case uses the same algebraic test, Proposition~\hyperref[thm:4]{4}. The angular subdivision
and coefficient formulas are in Appendix~\hyperref[sec:E]{E}. The position rules and the final induction are in Appendix~\hyperref[sec:R]{R} and Appendix~\hyperref[sec:T]{T}. The proof data and programs are supplied in \texttt{cube-certificates.zip}.
Appendix~\hyperref[sec:S]{S} gives the file formats, checksum and offline instructions. The public references above
give historical context and background on the methods. The proof supplies the arguments it uses.

\textbf{Status.}\quad Language-model assistance was used to develop the arguments, write the programs and
prepare this manuscript. Integer verification and a separate search were run locally. They share
the geometry and two arithmetic routines. This preprint has not undergone external peer review or
proof-assistant formalization.

\paperpage{11}

\appendix

\section{Guide to the proof and the supplement}\label{sec:A}

The appendices give the geometric bounds, the finite enumeration, the arithmetic behind Proposition~\hyperref[thm:4]{4},
the thirteen case analyses, and the verification of the recorded subdivisions. The following index uses
the names of the data files. Click a page number to go to the corresponding proof, list of points or
formulas. A dash in the last column means that the displayed families suffice without a position tree.

\begin{dense}{llrrrrr}
Pattern & File stem & Proof & Points & Formulas & Indices & Trees \\
\midrule
\texttt{AAAABBDD/000} & \texttt{prism} & \paperlink{7} & \paperlink{24} & \paperlink{28} & 1--13 & 1 \\
\texttt{AAAABBDD/006} & \texttt{crossed} & \paperlink{29} & \paperlink{24} & \paperlink{30} & 1--17 & 1 \\
\texttt{AAAABBBD/002} & \texttt{corner} & \paperlink{31} & \paperlink{24} & \paperlink{32} & 1--23 & 1 \\
\texttt{AAAABBBD/006} & \texttt{double} & \paperlink{33} & \paperlink{24} & \paperlink{34} & 1--15 & 2 \\
\texttt{AAABDBDB/000} & \texttt{pair} & \paperlink{35} & \paperlink{24} & \paperlink{36} & 1--40 & 1 \\
\texttt{AAABDBDB/002} & \texttt{insert} & \paperlink{38} & \paperlink{24} & \paperlink{38} & 1--8 & 1 \\
\texttt{AAABDDDB/002} & \texttt{adjacent} & \paperlink{39} & \paperlink{25} & \paperlink{40} & 1--23 & --- \\
\texttt{AAABDBDD/000} & \texttt{diagonal} & \paperlink{41} & \paperlink{25} & \paperlink{41} & 1--12 & --- \\
\texttt{AAAABBDD/005} & \texttt{six} & \paperlink{42} & \paperlink{25} & \paperlink{42} & 1 & --- \\
\texttt{AAAABBBD/003} & \texttt{six} & \paperlink{42} & \paperlink{25} & \paperlink{42} & 2 & --- \\
\texttt{AAABDDDB/006} & \texttt{six} & \paperlink{43} & \paperlink{25} & \paperlink{43} & 3--5 & --- \\
\texttt{AAABDBDB/202} & \texttt{six} & \paperlink{43} & \paperlink{25} & \paperlink{43} & 6--21 & --- \\
\texttt{AAAABBDD/001} & \texttt{single} & \paperlink{44} & \paperlink{25} & \paperlink{45} & 1--21 & 1 \\
\end{dense}

For instance, to check \texttt{crossed}, start with the three lists in Appendix~\hyperref[sec:F]{F}. Each use of a numbered
template refers to a row of the formulas for that group. Its infeasibility is certified by the corresponding
block in \texttt{crossed.txt.xz}. The residual region is covered by the tree in \texttt{crossed.nodes.xz}. Both
files are in \texttt{replay/data} in the supplement. Appendix~\hyperref[sec:S]{S} gives a short procedure to check all the
data.

\subsection{An exact criterion for a fixed placement}\label{sec:A.1}

\anchorhere{thm:A.1}\textbf{Proposition A.1.} \textit{For three fixed nonempty compact convex sets} $A,B,D$ \textit{in} $\mathbb{R}^3$\textit{, their union contains}
$C$ \textit{if and only if some assignment of owners, ordered transitions and face points as in Section~\hyperref[sec:3]{3} puts each listed point in its prescribed sets.}

\textit{Proof.} Necessity follows from the closed intervals on each edge and Lemma~\hyperref[thm:2]{2}, whose proof uses
only closedness and convexity. Conversely, the listed endpoints give every assigned segment by
convexity, even when two transitions coincide. Thus all edges are covered.

On a face with all three types of transition, join its common point to each boundary point. Each
segment belongs to the owner of its boundary endpoint. The segments fill the face, also when the
common point lies on the boundary.

Otherwise some pair, say $BD$, never occurs. If there is no transition, one set contains the whole
perimeter. If there are transitions, their convex hull $K$ lies in $A$. Through an interior point of the face
outside $K$, draw a line in the face perpendicular to the vector to a closest point of $K$. Convexity puts
$K$ entirely in one open half-plane. The closed boundary arc on the other side contains no transition,
so one set contains the arc. Its two endpoints span the chord through the given point. This argument
allows a singleton $K$ and repeated cuts.

Finally, suppose $x\in C^{\circ}$ is missed. For each of the three sets choose a nearest point $p_j$ and put
$n_j=x-p_j$. Minimizing along $[p_j,y]$ gives $n_j\cdot(y-p_j)\le0$ for all $y$ in that set, hence $n_j\cdot(y-x)<0$.
There is a nonzero $v$ with $n_j\cdot v\ge0$ for all $j$. Take a common null vector if the rows are dependent,
and otherwise solve $n_j\cdot v=1$ for all $j$. The ray $x+\mathbb{R}_{\ge0}v$ misses all three sets. Its first exit point on
$\partial C$ contradicts face coverage.\proofend

\paperpage{12}

\section{Geometric bounds for one cube}\label{sec:B}

We prove the remaining parts of Lemma~\hyperref[thm:3]{3}, followed by two bounds on heights. Throughout, the
absolute value of every component of every point difference in an orthonormal frame of the small
cube is strictly less than one.

\begin{diagram}{83}%
\put(0,0){\vectorpath{q 0.58 0.62 0.66 RG 0.4 w 1 j 1 J [ 2.98883 1.99255 ] 0 d 37.22 16.55 m 60.47 31.85 l 110.92 23.07 l 60.47 31.85 m 60.47 70.69 l S Q}}%
\put(0,0){\vectorpath{q 0.27 0.34 0.42 RG 0.4 w 1 j 1 J [] 0 d 37.22 16.55 m 87.68 7.76 l 110.92 23.07 l 110.92 61.9 l 60.47 70.69 l 37.22 55.38 l 37.22 16.55 l 37.22 55.38 m 87.68 46.59 l 110.92 61.9 l 87.68 46.59 m 87.68 7.76 l S Q}}%
\put(0,0){\vectorpath{q 0.58 0.62 0.66 RG 0.4 w 1 j 1 J [ 2.98883 1.99255 ] 0 d 161.38 16.55 m 184.62 31.85 l 235.08 23.07 l 184.62 31.85 m 184.62 70.69 l S Q}}%
\put(0,0){\vectorpath{q 0.27 0.34 0.42 RG 0.4 w 1 j 1 J [] 0 d 161.38 16.55 m 211.84 7.76 l 235.08 23.07 l 235.08 61.9 l 184.62 70.69 l 161.38 55.38 l 161.38 16.55 l 161.38 55.38 m 211.84 46.59 l 235.08 61.9 l 211.84 46.59 m 211.84 7.76 l S Q}}%
\put(0,0){\vectorpath{q 0.58 0.62 0.66 RG 0.4 w 1 j 1 J [ 2.98883 1.99255 ] 0 d 285.54 16.55 m 308.78 31.85 l 359.24 23.07 l 308.78 31.85 m 308.78 70.69 l S Q}}%
\put(0,0){\vectorpath{q 0.27 0.34 0.42 RG 0.4 w 1 j 1 J [] 0 d 285.54 16.55 m 336 7.76 l 359.24 23.07 l 359.24 61.9 l 308.78 70.69 l 285.54 55.38 l 285.54 16.55 l 285.54 55.38 m 336 46.59 l 359.24 61.9 l 336 46.59 m 336 7.76 l S Q}}%
\put(0,0){\vectorpath{q 0.02 0.42 0.4 RG 1.15 w 1 j 1 J [] 0 d 87.68 7.76 m 37.22 16.55 l 37.22 55.38 l 37.22 16.55 m 60.47 31.85 l S Q}}%
\put(0,0){\vectorpath{q 0.02 0.42 0.4 rg 38.91 16.55 m 38.91 17.48 38.16 18.24 37.22 18.24 c 36.29 18.24 35.53 17.48 35.53 16.55 c 35.53 15.61 36.29 14.85 37.22 14.85 c 38.16 14.85 38.91 15.61 38.91 16.55 c f Q}}%
\put(30.56,14.3){\makebox[0pt][l]{$0$}}%
\put(0,0){\vectorpath{q 0.02 0.42 0.4 rg 89.37 7.76 m 89.37 8.69 88.61 9.45 87.68 9.45 c 86.74 9.45 85.98 8.69 85.98 7.76 c 85.98 6.82 86.74 6.07 87.68 6.07 c 88.61 6.07 89.37 6.82 89.37 7.76 c f Q}}%
\put(90.37,6.76){\makebox[0pt][l]{$e_1$}}%
\put(0,0){\vectorpath{q 0.02 0.42 0.4 rg 62.16 31.85 m 62.16 32.79 61.4 33.55 60.47 33.55 c 59.53 33.55 58.77 32.79 58.77 31.85 c 58.77 30.92 59.53 30.16 60.47 30.16 c 61.4 30.16 62.16 30.92 62.16 31.85 c f Q}}%
\put(56.63,35.54){\makebox[0pt][l]{$e_2$}}%
\put(0,0){\vectorpath{q 0.02 0.42 0.4 rg 38.91 55.38 m 38.91 56.32 38.16 57.08 37.22 57.08 c 36.29 57.08 35.53 56.32 35.53 55.38 c 35.53 54.45 36.29 53.69 37.22 53.69 c 38.16 53.69 38.91 54.45 38.91 55.38 c f Q}}%
\put(26.86,54.38){\makebox[0pt][l]{$e_3$}}%
\put(0,0){\vectorpath{q 0.02 0.42 0.4 RG 1.2 w 1 j 1 J [] 0 d 211.84 46.59 m 184.62 70.69 l S Q}}%
\put(0,0){\vectorpath{q 0.71 0.27 0.12 RG 1.15 w 1 j 1 J [] 0 d 161.38 16.55 m 211.84 7.76 l 235.08 23.07 l 184.62 31.85 l 161.38 16.55 l S Q}}%
\put(0,0){\vectorpath{q 0.02 0.42 0.4 rg 213.53 46.59 m 213.53 47.53 212.77 48.29 211.84 48.29 c 210.9 48.29 210.14 47.53 210.14 46.59 c 210.14 45.66 210.9 44.9 211.84 44.9 c 212.77 44.9 213.53 45.66 213.53 46.59 c 186.32 70.69 m 186.32 71.62 185.56 72.38 184.62 72.38 c 183.69 72.38 182.93 71.62 182.93 70.69 c 182.93 69.75 183.69 69 184.62 69 c 185.56 69 186.32 69.75 186.32 70.69 c f Q}}%
\put(214.03,39.64){\makebox[0pt][l]{$P$}}%
\put(181.49,74.24){\makebox[0pt][l]{$Q$}}%
\put(0,0){\vectorpath{q 0.71 0.27 0.12 rg 200.95 29.31 m 200.95 30.24 200.19 31 199.26 31 c 198.32 31 197.56 30.24 197.56 29.31 c 197.56 28.37 198.32 27.61 199.26 27.61 c 200.19 27.61 200.95 28.37 200.95 29.31 c f Q}}%
\put(196.62,31.5){\makebox[0pt][l]{$S$}}%
\put(0,0){\vectorpath{q 0.02 0.42 0.4 RG 1.89 w 1 j 1 J [] 0 d 285.54 21.21 m 285.54 44.12 l 359.24 36.27 m 359.24 56.46 l S Q}}%
\put(0,0){\vectorpath{q 0.02 0.42 0.4 rg 286.98 21.21 m 286.98 22 286.34 22.65 285.54 22.65 c 284.74 22.65 284.09 22 284.09 21.21 c 284.09 20.41 284.74 19.76 285.54 19.76 c 286.34 19.76 286.98 20.41 286.98 21.21 c f Q}}%
\put(279.09,19.71){\makebox[0pt][l]{$c$}}%
\put(0,0){\vectorpath{q 0.02 0.42 0.4 rg 286.98 44.12 m 286.98 44.92 286.34 45.56 285.54 45.56 c 284.74 45.56 284.09 44.92 284.09 44.12 c 284.09 43.32 284.74 42.68 285.54 42.68 c 286.34 42.68 286.98 43.32 286.98 44.12 c f Q}}%
\put(278.5,41.7){\makebox[0pt][l]{$d$}}%
\put(0,0){\vectorpath{q 0.02 0.42 0.4 rg 360.69 36.27 m 360.69 37.07 360.04 37.71 359.24 37.71 c 358.44 37.71 357.8 37.07 357.8 36.27 c 357.8 35.47 358.44 34.83 359.24 34.83 c 360.04 34.83 360.69 35.47 360.69 36.27 c f Q}}%
\put(362.13,34.77){\makebox[0pt][l]{$a$}}%
\put(0,0){\vectorpath{q 0.02 0.42 0.4 rg 360.69 56.46 m 360.69 57.26 360.04 57.91 359.24 57.91 c 358.44 57.91 357.8 57.26 357.8 56.46 c 357.8 55.67 358.44 55.02 359.24 55.02 c 360.04 55.02 360.69 55.67 360.69 56.46 c f Q}}%
\put(362.13,54.04){\makebox[0pt][l]{$b$}}%
\put(0,0){\vectorpath{q 0.71 0.27 0.12 RG 0.4 w 1 j 1 J [ 2.98883 2.98883 ] 0 d 359.24 56.46 m 285.54 21.21 l 359.24 36.27 m 285.54 44.12 l S Q}}%
\end{diagram}

\anchorhere{figure:3}\textbf{Figure 3:} Three configurations in Lemma~\hyperref[thm:3]{3}. Left, a vertex and its three neighbors. Center, a diagonal
$PQ$ and a point $S$ on the opposite perimeter. Right, two segments on opposite edges, with extreme
differences of third coordinates $b-c$ and $a-d$.

\subsection{Vertex sets}\label{sec:B.1}

The diameter is less than $\sqrt{3}$, so at most one vertex from each antipodal pair belongs to the cube.
Three vertices of the same parity have sum of squared pairwise distances six. In any one row, sort
their projected coordinates as $r\le s\le t$. Since

\[
(s-r)^2+(t-s)^2+(t-r)^2\le2(t-r)^2<2,
\]

the sum over three orthogonal rows would be less than six.

Suppose four vertices belong to the cube. Reflect so that one is $0$. The others select one from each
pair $e_i,\mathbf{1}-e_i$. Choosing one complement gives a face and choosing all three violates the parity
bound. Choosing zero or two complements gives, up to reflection, the set $\{0,e_1,e_2,e_3\}$. Indeed in
the latter case reflect the coordinate of the one selected unit vector.

For this last set, a unit row $u$ of width less than one must have $|u\cdot\mathbf{1}|>1$. This holds for components
of one sign because at least two are nonzero. Otherwise, up to signs and order, write $u=(x,y,-z)$
with $x\ge y\ge0$ and $x,z>0$. Then $x+z<1$ gives $y^2>2xz$, so $z<y/2$ and $(x+y)z<xy$.
Thus $(x+y-z)^2>1$. Three orthogonal rows cannot all have this property since the sum of the
squared row sums is $\Vert\mathbf{1}\Vert^2=3$. This proves part 1.

\subsection{A diagonal forbids contact with the opposite perimeter}\label{sec:B.2}

By symmetry it suffices to exclude simultaneous membership of $P=(1,0,1),Q=(0,1,1),S= (u,1,0)$ for $0\le u\le1$. In the cube frame $U$ put $v=U(P-Q)$ and $m=U((P+Q)/2-S)$.
Orient and order the rows so $v=(a,b,c)$, $1>a\ge b\ge c\ge0$. Then

\[
a^2+b^2+c^2=2,\quad |m_i|\le1-v_i/2,\quad \Phi(m)=\Vert m\Vert^2+v\cdot m-(v\cdot m)^2=3/2.
\]

The bounds follow from $m\pm v/2$ and the identity follows from $v\cdot m=1-u$.

Put $p=1-a$, $q=1-b$, $E=p^2+q^2$, $K=c-p-q$. We have $p+q\le c/2$. Indeed, when
$c\le 4/5$, $(1-a^2)(1-b^2)\ge0$ gives $ab\ge\sqrt{1-c^2}$. Hence $a+b\ge1+\sqrt{1-c^2}\ge2-c/2$. When
$c\ge4/5$, use $p+q\le2(1-c)$. Thus $K\ge\sqrt{E}$ and $K>0$.
The quadratic coefficient of $\Phi$ in $m_i$ is $1-v^2_i>0$. Maximizing successively in each coordinate
gives a corner of the box. At any corner $\Vert m\Vert^2=3/2-K$. Writing $f(t)=t-t^2/2$, we have
$r=v\cdot m=\pm f(a)\pm f(b)\pm f(c)$. Expansion gives, up to an overall sign,

\[
1+K,\quad 1-K-E,\quad K+p^2,\quad K+q^2.
\]

All are nonnegative, since $1-K-E=f(a)+f(b)-f(c)$ and $f$ is increasing on $[0,1]$. For
$r\le0$ or $r=1+K$ we have $r-r^2\le0$. Otherwise $r-r^2=K+d-(K+d)^2<K$, where
$d\in\{E,p^2,q^2\}$ and $0\le d\le K^2$. In every case $\Phi<3/2$, a contradiction proving part 2.

\paperpage{13}

\subsection{Four segments on parallel edges}\label{sec:B.3}

\textbf{Two intervals of differences.}\quad Take the parallel edges along the third coordinate. Subtracting the
two segments in each opposite pair gives differences $(1,1,t)$ and $(1,-1,t)$ over two closed intervals
of lengths $L_p,L_q$. Each length is the sum of the lengths of the corresponding segments. Let $p,q,z$
be the images of $(1,1,0),(1,-1,0),(0,0,1)$ in the cube frame. They are mutually orthogonal with
lengths $\sqrt{2},\sqrt{2},1$. All components of $p+tz$ and $q+tz$ have absolute value less than one over the
respective intervals.

Negate rows to make $z_i\ge0$. In fact $z_i>0$, since otherwise $|p_i|,|q_i|<1$ would contradict
$p^2_i+q^2_i=2(1-z^2_i)$. For distinct $i,j,k$ we claim

\[
|q_i|+L_{p}z_{j}z_k<z_j+z_k,\quad |p_i|+L_{q}z_{j}z_k<z_j+z_k.\tag{B.1}\label{eq:B.1}
\]

For the first inequality, evaluate rows $j,k$ of $p+tz$ at opposite ends of the interval, multiply by $z_k,z_j$,
respectively, and subtract. Exchanging the endpoints gives both signs in $p_{j}z_k-p_{k}z_j\pm L_{p}z_{j}z_k$.
Both absolute values are less than $z_j+z_k$ and $|p_{j}z_k-p_{k}z_j|=|q_i|$. Exchange $p,q$ for the second
inequality.

As $p^2_i+q^2_i=2(z^2_j+z^2_k)\ge(z_j+z_k)^2$, neither $p_i$ nor $q_i$ vanishes. Each of $p,q$ is orthogonal to the
positive vector $z$, so each has one component of sign opposite to the other two. These positions differ
since otherwise all $p_{i}q_i$ have the same sign. Permute rows and, if necessary, negate whole vectors
and reverse the associated intervals to write

\[
z=(a,b,c),\quad p=(P,-R,-T),\quad q=(-U,V,-W),
\]

with all nine letters positive. From (\hyperref[eq:B.1]{B.1}) we get $L_q<(b+c-P)/(bc)$ and $L_p<(a+c-V)/(ac)$.
To prove $L_p+L_q<1$ it therefore suffices to show

\[
aP+bV\ge a(b+c)+b(a+c)-abc.\tag{B.2}\label{eq:B.2}
\]

\textbf{An auxiliary rotation.}\quad We have $q=z\times p$ since its second component must be positive, and
$p=q\times z$. In particular $V=cP+aT$ and $T=bU+aV$. Combining these equations and their
analogues gives

\[
V=\frac{cP+abU}{b^2+c^2},\qquad P=\frac{cV+abR}{a^2+c^2}.\tag{B.3}\label{eq:B.3}
\]

Keep $z$ fixed and rotate $p_{\theta}=p\cos\theta-q\sin\theta$, $q_{\theta}=q\cos\theta+p\sin\theta$. Continue to use the same
signed component names. Equation (\hyperref[eq:B.3]{B.3}) persists. On the interval

\[
-\arctan(R/V)\le\theta\le\arctan(U/P)
\]

we have $P'_{\theta}=U_{\theta}=U\cos\theta-P\sin\theta\ge0$ and $V'_{\theta}=-R_{\theta}=-R\cos\theta-V\sin\theta\le0$. At the right
endpoint $U_\theta=0$, so $P_\theta=\sqrt{2(b^2+c^2)}\ge b+c$, and at the left $R_\theta=0$, so $V_\theta\ge a+c$. The other
component at either end is positive by (\hyperref[eq:B.3]{B.3}). Thus $P_{\theta},V_{\theta}$ are positive throughout.

At zero we have $P<b+c,V<a+c$. Shorten the interval to end at $V_{\theta}=a+c$ on the left and
$P_{\theta}=b+c$ on the right. The second derivative of $aP_{\theta}+bV_{\theta}$ is its negative, so its minimum is attained
at an endpoint. We only use the rotation to prove (\hyperref[eq:B.2]{B.2}). It need not preserve the segment conditions.

At the right endpoint $U_{\theta}=|b-c|$. By (\hyperref[eq:B.3]{B.3}) and $|b-c|\ge b-c$,

\[
V_\theta=\frac{c(b+c)+ab|b-c|}{b^2+c^2}\ge a+c-ac+
\frac{(1-a)c(b+c-b^2-c^2)}{b^2+c^2}\ge a+c-ac.
\]

Hence (\hyperref[eq:B.2]{B.2}) holds there. Interchanging $a,b$ and $P,V$ gives $P_{\theta}\ge b+c-bc$ at the left endpoint.
Concavity proves (\hyperref[eq:B.2]{B.2}) at zero, completing part 4 of Lemma~\hyperref[thm:3]{3}.

\paperpage{14}

\subsection{Two heights and two opposite segments}\label{sec:B.4}

\anchorhere{thm:B.1}\textbf{Lemma B.1} (Two heights)\textbf{.} \textit{If a small cube contains} $000,110,10h,01k$ \textit{with} $h,k\in[0,1]$\textit{, then}
$h+k<1$\textit{.}

\textit{Proof.} Assume $h+k\ge1$. Put $\delta=(h-k)/2$ and orient each orthonormal row $(x,y,z)$ of the cube
so that $z\ge0$. In this row put $X=x+\delta z$ and $Y=y-\delta z$. The projections of $110-000$ and
$10h-01k$ are $X+Y$ and $X-Y$. Thus $|X|+|Y|<1$. Subtracting $000$ and $110$ in turn from $10h$
and $01k$ gives

\[
|X|+(h+k)z/2<1,\quad |Y|+(h+k)z/2<1.
\]

Set $M=1-z/2\in[1/2,1]$. The maximum of $u^2+v^2$ subject to $0\le u,v\le M$, $u+v\le1$ is
$M^2+(1-M)^2$, as one sees from the vertices. The strict upper bounds for $|X|,|Y|$ give

\[
1-z^2+2\delta z(x-y)+2\delta^{2}z^2=X^2+Y^2<1-z+z^2/2.
\]

This excludes $z=0$. Rearranging and dividing by $z$ shows that each row has inner product greater
than one with $v=(-2\delta,2\delta,3/2-2\delta^2)$. Orthonormality gives $\Vert v\Vert^2>3$, while

\[
\Vert v\Vert^2=9/4+2\delta^2+4\delta^4\le3
\]

by $|\delta|\le1/2$. This is impossible.\proofend

\textbf{Forms of the product bound.}\quad Several arguments use the increasing function

\[
P(t)=\frac{t}{2-t},\qquad 0\le t\le1.\tag{B.4}\label{eq:B.4}
\]

Here are three forms of (\hyperref[eq:1]{1}) for intervals on opposite edges in the same free coordinate.

\begin{grid}{lll}
First interval & Second interval & Necessary conditions \\
\midrule
$[0,a]$ & $[0,b]$ & $(1+a)(1+b)<2$, hence $a<P(1-b)$ \\
$[a,1]$ & $[b,1]$ & $(2-a)(2-b)<2$, hence $1-a<P(b)$ \\
$[a,b]$ & $[c,1]$ & $b-a<c$ and $b-c<P(a)$ \\
\end{grid}

In the last line the first assertion is the length bound. If $b\ge c$, the second follows from $(1+b- c)(2-a)<2$. If $b<c$, it follows from $P(a)\ge0$. The conclusions apply to any closed subsegments,
including specified points of length zero.

\textbf{Using a prescribed point.}\quad For example, suppose a list contains $100,110,a00,c10,10f,11g$ and
$h0i$. By convexity, on the lines $x00,x10$ it contains $[a,1],[c,1]$. These lines are adjacent, so no
opposite-edge bound follows for that pair alone. If the list also contains $b01$, we can compare the
point $b01$ with $[c,1]$ on $x10$, giving $b-c<P(b)$. Equivalently $c>b(1-b)/(2-b)$. This use of a
single point is important for insertions of arbitrarily short length.

\paperpage{15}

\subsection{A cube containing a full face}\label{sec:B.5}

\anchorhere{thm:B.2}\textbf{Lemma B.2} (Full-face height bound)\textbf{.} \textit{In coordinates} $(u,v,h)$ \textit{suppose a small cube} $K$ \textit{contains}
$[0,1]^2\times\{0\}$\textit{. For} $i=0,1$ \textit{let} $H_i=\max\{h:(i,v,h)\in K,0\le v\le1\}$\textit{. Then} $H_0+H_1<1$\textit{. If one side contains a point at height} $1-s$ \textit{for} $0<s\le1/4$\textit{, then on the opposite side}

\[
H_{\mathrm{opp}}<5s/8,\quad H_{\mathrm{opp}}<9s/16\quad\text{when}\quad s\le1/8.
\]

\textit{Proof.} Write $(f_j,g_j,k_j)$ for the three orthonormal rows. The base gives $|f_j|+|g_j|<1$, so $k_j\ne0$
and we can choose all $k_j>0$. As

\[
1=\sum_jg_j^2<\sum_j(1-|f_j|)^2=4-2\sum_j|f_j|,
\qquad 1\le\max_j|f_j|\sum_j|f_j|,
\]

some row has $|f_j|>2/3$. Reflect $u$ if necessary, exchanging $H_0,H_1$, so this row is $(m,n,k)$ with
$m>2/3$. Now $|n|<1-m$ gives $k^2>2m(1-m)$. Comparing the point attaining $H_1$ with the
base point at $u=0$ and the same $v$ gives

\[
H_1<(1-m)/k.\tag{B.5}\label{eq:B.5}
\]

Put $R=\sqrt{m^2+k^2}$. The projection of $K$ onto the plane normal to this row is a square of side
$\ell<1$. The projection of the base edge $u=1$ has length $R$ and constant coordinate $-k/R$ in
the unit direction $N=(-k,0,m)/R$. Orient the two axes of the square so $N$ has components
$d_1,d_2\ge0$. The projected edge is perpendicular to $N$, so its half-lengths along these axes are
$Rd_2/2,Rd_1/2$. From its midpoint, the available displacements in the two positive directions are at
most $\ell-Rd_2/2,\ell-Rd_1/2$. Apply this to the point attaining $H_0$. For $J=d_1+d_2$,

\[
\frac{mH_0+k}{R}\le\ell J-Rd_1d_2<J-\frac{R}{2}(J^2-1)
\le\frac{1+R^2}{2R},
\]

where the last step is $(RJ-1)^2\ge0$. Hence

\[
H_0<\frac{m^2+(1-k)^2}{2m}.\tag{B.6}\label{eq:B.6}
\]

The sum of the two bounds decreases with $k$. At $k_0=\sqrt{2m(1-m)}$ the sum minus one equals
$(r(2-r)-k_0)/(2m)$, where $r=1-m<1/3$. This quantity is nonpositive because $r(2-r)^2\le 4r\le2(1-r)$. This proves the first claim.
For the sharper bounds, $r<k^2/(2m)<3k^2/4$ and $r/k<\sqrt{r/(2m)}<1/2$. The high point
therefore lies on the side $u=0$. By (\hyperref[eq:B.6]{B.6}),

\[
1-s<1-k+\frac{(k-r)^2}{2m}\le1-k+k^2/2.
\]

The last step follows from $r\le2k-k^2$, since $r<k/2$ and $k<1$. Consequently

\[
k<1-\sqrt{1-2s},\qquad H_1<\frac{k}{2m}<\frac{s}{2m(1-k/2)}.
\]

For $s\le1/8$ this gives $k<135/1000$ and $m>986/1000$ by $r<3k^2/4$. For $s\le1/4$ we have
$k<293/1000$, giving first $m>935/1000$ and then $m>95/100$ by $r<k^2/(2m)$. Substitution
gives $9/16$ and $5/8$, respectively, as strict upper bounds on $H_1/s$.\proofend

In particular if $A$ contains the face $x=0$ and the points $a00$, $b01$, $d10$, $f11$, $i0j$, $k1l$, then
$\max(a,b,i)+\max(d,f,k)<1$. This treats a triple point in the interior of a face just like a
point on its perimeter. One can also interchange $y$ and $z$.

\paperpage{16}

\subsection{What covering the edges implies}\label{sec:B.6}

Write the vertices as strings of three bits, and use a free coordinate in a string to denote an edge. Two
parallel edges are opposite if both fixed bits differ. In particular, the opposite of $x00$ is $x11$.

\begin{diagram}{87}%
\put(0,0){\vectorpath{q 0.82 0.9 0.89 rg 68.25 43.19 m 139.12 34.12 l 139.12 70.37 l 68.25 79.44 l 68.25 43.19 l f Q}}%
\put(0,0){\vectorpath{q 0.88 0.89 0.94 rg 37.92 27.03 m 108.79 17.96 l 108.79 54.21 l 37.92 63.29 l 37.92 27.03 l f Q}}%
\put(0,0){\vectorpath{q 0.78 0.79 0.88 rg 37.92 63.29 m 108.79 54.21 l 68.25 79.44 l 37.92 63.29 l f Q}}%
\put(0,0){\vectorpath{q 0.6 0.76 0.75 rg 108.79 54.21 m 139.12 70.37 l 68.25 79.44 l 108.79 54.21 l f Q}}%
\put(0,0){\vectorpath{q 0.9 0.75 0.69 rg 37.92 21.62 m 108.79 12.54 l 139.12 28.7 l 139.12 34.12 l 108.79 17.96 l 37.92 27.03 l 37.92 21.62 l f Q}}%
\put(0,0){\vectorpath{q 0.27 0.34 0.42 RG 0.4 w 1 j 1 J [ 2.98883 1.99255 ] 0 d 37.92 21.62 m 68.25 37.77 l 139.12 28.7 l S Q}}%
\put(0,0){\vectorpath{q 0.27 0.34 0.42 RG 0.4 w 1 j 1 J [] 0 d 37.92 63.29 m 108.79 54.21 l 139.12 70.37 l 68.25 79.44 l 37.92 63.29 l 108.79 54.21 m 68.25 79.44 l 37.92 21.62 m 108.79 12.54 l 139.12 28.7 l 37.92 27.03 m 108.79 17.96 l 139.12 34.12 l S Q}}%
\put(0,0){\vectorpath{q 0.02 0.42 0.4 RG 1.2 w 1 j 1 J [] 0 d 68.25 43.19 m 68.25 79.44 l S Q}}%
\put(0,0){\vectorpath{q 0.27 0.33 0.63 RG 1.2 w 1 j 1 J [] 0 d 37.92 27.03 m 37.92 63.29 l S Q}}%
\put(0,0){\vectorpath{q 0.71 0.27 0.12 RG 1.3 w 1 j 1 J [] 0 d 37.92 21.62 m 37.92 27.03 l S Q}}%
\put(0,0){\vectorpath{q 0.71 0.27 0.12 RG 1.3 w 1 j 1 J [] 0 d 68.25 37.77 m 68.25 43.19 l S Q}}%
\put(0,0){\vectorpath{q 0.02 0.42 0.4 RG 1.2 w 1 j 1 J [] 0 d 139.12 34.12 m 139.12 70.37 l S Q}}%
\put(0,0){\vectorpath{q 0.27 0.33 0.63 RG 1.2 w 1 j 1 J [] 0 d 108.79 17.96 m 108.79 54.21 l S Q}}%
\put(0,0){\vectorpath{q 0.71 0.27 0.12 RG 1.3 w 1 j 1 J [] 0 d 108.79 12.54 m 108.79 17.96 l S Q}}%
\put(0,0){\vectorpath{q 0.71 0.27 0.12 RG 1.3 w 1 j 1 J [] 0 d 139.12 28.7 m 139.12 34.12 l S Q}}%
\put(77.76,43.36){\makebox[0pt][l]{$B$}}%
\put(119.64,65.27){\makebox[0pt][l]{$D$}}%
\put(0,0){\vectorpath{q 0.71 0.27 0.12 RG 0.4 w 1 j 1 J [] 0 d 108.79 17.96 m 120.13 16.51 l S Q}}%
\put(122.32,14.52){\makebox[0pt][l]{$z=\frac{1}{32}$}}%
\put(0,0){\vectorpath{q 0.96 0.9 0.88 rg 242.02 21.62 m 312.89 12.54 l 343.22 28.7 l 272.35 37.77 l 242.02 21.62 l f Q}}%
\put(0,0){\vectorpath{q 0.47 0.52 0.57 RG 0.4 w 1 j 1 J [] 0 d 242.02 63.29 m 312.89 54.21 l 343.22 70.37 l 272.35 79.44 l 242.02 63.29 l S Q}}%
\put(0,0){\vectorpath{q 0.49 0.54 0.59 RG 0.4 w 1 j 1 J [] 0 d 242.02 21.62 m 242.02 63.29 l S Q}}%
\put(0,0){\vectorpath{q 0.71 0.27 0.12 rg 243.56 21.62 m 243.56 22.47 242.87 23.16 242.02 23.16 c 241.17 23.16 240.48 22.47 240.48 21.62 c 240.48 20.76 241.17 20.07 242.02 20.07 c 242.87 20.07 243.56 20.76 243.56 21.62 c f Q}}%
\put(0,0){\vectorpath{q 0.49 0.54 0.59 RG 0.4 w 1 j 1 J [] 0 d 272.35 37.77 m 272.35 79.44 l S Q}}%
\put(0,0){\vectorpath{q 0.71 0.27 0.12 rg 273.9 37.77 m 273.9 38.63 273.2 39.32 272.35 39.32 c 271.5 39.32 270.81 38.63 270.81 37.77 c 270.81 36.92 271.5 36.23 272.35 36.23 c 273.2 36.23 273.9 36.92 273.9 37.77 c f Q}}%
\put(0,0){\vectorpath{q 0.49 0.54 0.59 RG 0.4 w 1 j 1 J [] 0 d 312.89 12.54 m 312.89 54.21 l S Q}}%
\put(0,0){\vectorpath{q 0.71 0.27 0.12 rg 314.43 12.54 m 314.43 13.4 313.74 14.09 312.89 14.09 c 312.03 14.09 311.34 13.4 311.34 12.54 c 311.34 11.69 312.03 11 312.89 11 c 313.74 11 314.43 11.69 314.43 12.54 c f Q}}%
\put(0,0){\vectorpath{q 0.49 0.54 0.59 RG 0.4 w 1 j 1 J [] 0 d 343.22 28.7 m 343.22 70.37 l S Q}}%
\put(0,0){\vectorpath{q 0.71 0.27 0.12 rg 344.76 28.7 m 344.76 29.56 344.07 30.25 343.22 30.25 c 342.37 30.25 341.67 29.56 341.67 28.7 c 341.67 27.85 342.37 27.16 343.22 27.16 c 344.07 27.16 344.76 27.85 344.76 28.7 c f Q}}%
\put(0,0){\vectorpath{q 0.71 0.27 0.12 RG 0.8 w 1 j 1 J [] 0 d 242.02 21.62 m 312.89 12.54 l 343.22 28.7 l 272.35 37.77 l 242.02 21.62 l S Q}}%
\put(0,0){\vectorpath{q 0.71 0.27 0.12 RG 0.8 w 1 j 1 J [ 2.98883 2.98883 ] 0 d 268.1 35.51 m 268.1 56.35 l 317.13 14.81 m 317.13 35.64 l S Q}}%
\put(0,0){\vectorpath{q 0.02 0.42 0.4 rg 270 56.35 m 270 57.39 269.15 58.24 268.1 58.24 c 267.06 58.24 266.21 57.39 266.21 56.35 c 266.21 55.3 267.06 54.45 268.1 54.45 c 269.15 54.45 270 55.3 270 56.35 c 319.03 35.64 m 319.03 36.69 318.18 37.53 317.13 37.53 c 316.09 37.53 315.24 36.69 315.24 35.64 c 315.24 34.6 316.09 33.75 317.13 33.75 c 318.18 33.75 319.03 34.6 319.03 35.64 c f Q}}%
\put(257.64,54.05){\makebox[0pt][l]{$p'$}}%
\put(320.65,34.7){\makebox[0pt][l]{$p$}}%
\put(0,0){\vectorpath{q 0.27 0.34 0.42 RG 0.4 w 1 j 1 J [] 0 d 343.35 14.51 m 343.35 29.22 l S Q}}%
\put(0,0){\vectorpath{q 0.27 0.34 0.42 RG 0.4 w 0 j 1 J [] 0 d 0.27 0.34 0.42 rg 343.35 12.02 m 344.7 15.59 l 343.35 14.41 l 342.01 15.59 l 343.35 12.02 l B Q}}%
\put(0,0){\vectorpath{q 0.27 0.34 0.42 RG 0.4 w 0 j 1 J [] 0 d 0.27 0.34 0.42 rg 343.35 31.72 m 342.01 28.15 l 343.35 29.32 l 344.7 28.15 l 343.35 31.72 l B Q}}%
\put(346.87,20.03){\makebox[0pt][l]{$\frac{1}{2}$}}%
\put(267.55,8.43){\makebox[0pt][l]{$z=0$}}%
\end{diagram}

\anchorhere{figure:4}\textbf{Figure 4:} Left, the bottom layer, two strips and two triangles in the edge example. Right, any cube
completing the fixed pair would contain all four bottom vertices and the points $p,p'$ at half height on
opposite sides. The layer thickness and the horizontal offsets are enlarged.

\anchorhere{thm:B.3}\textbf{Proposition B.3.} \textit{The minimum number of small cubes that cover all twelve edges is three. In the example of Section~\hyperref[sec:3]{3}, keeping the two cubes defined by} $V$ \textit{fixed makes it impossible to complete them to a cover of} $C$ \textit{with one more small cube.}

\textit{Proof.} Any two such cubes covering the edges would cover all eight vertices. Each contains at most
four by the antipodal restriction. Thus each contains exactly four, their vertex sets are disjoint and
each set spans a face by Lemma~\hyperref[thm:3]{3}. These faces must be opposite. Consider two opposite edges
joining them. Each cube intersects both edges in nonempty segments whose lengths sum to less than
one. Covering the two edges requires total length at least two, a contradiction. The explicit three-cube
construction on page 3 proves attainability.

Now keep the second and third cubes $B,D$ of that construction (Figure~\hyperref[figure:4]{4}), with $c,s,d,t$ as there.
Neither contains a bottom vertex. Indeed, at $z=0,y=0$ row three of $V$ has value $stx+d\ge d> c-ct$. At $z=0,y=1$ row two has value $-sdx+cd+t\ge-sd+cd+t>c-sd$. The inequalities
follow from $d+t>1$ and $0<c<1$. The reflection preserves the set of bottom vertices. Therefore
a completing cube must contain the bottom face.

Both fixed cubes miss $p=(1,1/200,1/2)$ by the row calculations of Section~\hyperref[sec:3]{3}. Their union is
invariant under $(x,y,z)\mapsto(1-x,1-y,z)$, so both also miss $p'=(0,199/200,1/2)$. A completing
cube must contain $p$ and $p'$. In Lemma~\hyperref[thm:B.2]{B.2} take $(u,v,h)=(x,y,z)$. We get $H_0+H_1\ge1$,
contradicting that lemma.\proofend

\subsection{Strict inequalities and the common margin}\label{sec:B.7}

Fix one combinatorial pattern, with its points $P_{Ja}(\xi)$ in list $J$ and $\xi$ ranging over all cut and face
coordinates in their closed intervals, subject to the weak orders. For independent orthogonal matrices
$U_J$ set

\[
\delta(\xi,U)=1-\max_{J,i,a,b}[U_J(P_{Ja}(\xi)-P_{Jb}(\xi))]_i.\tag{B.7}\label{eq:B.7}
\]

The points depend affinely on the shared coordinates. Thus $\delta$ attains a maximum on a nonempty
compact set. A placement realizing this pattern with side lengths $\ell_J<1$ gives $\delta\ge1-\max_J\ell_J>0$.
Conversely, if $\delta>0$, use length $1-\delta/2$ in all three cubes. In the $i$th coordinate of frame $J$ use the
lower endpoint

\[
\min_a[U_{J}P_{Ja}(\xi)]_i-\delta/4.
\]

The largest listed coordinate is at most the minimum plus $1-\delta$, so all listed points lie inside the three
resulting cubes with at least $\delta/4$ to spare in each relevant row. Proposition~\hyperref[thm:A.1]{A.1} reconstructs a cover.
This also proves that one may require a common side length in the existence problem.

In particular, a positive solution requires one and the same choice of $\xi$ for all three frames. At fixed
$\xi$ optimizing the frames separately gives $1-\max_{J}w((P_{Ja}(\xi))_a)$. Every list lies in $C$, so taking
coordinate frames gives $\delta\ge0$. Once strict feasibility has been excluded, the maximum in (\hyperref[eq:B.7]{B.7}) is
exactly zero, even for each fixed admissible $\xi$ of a surviving pattern.

\paperpage{17}

\subsection{A common point in the open cube}\label{sec:B.8}

The next consequence describes what the contacts force before any of the thirteen systems is excluded.
It also distinguishes a statement about the original sets from a perturbation of their point lists.

\anchorhere{thm:B.4}\textbf{Proposition B.4.} \textit{If three small cubes} $A,B,D$ \textit{cover} $C$\textit{, then} $A\cap B\cap D\cap C^{\circ}\ne\varnothing$\textit{. This follows using only the vertex, diagonal and parallel-edge restrictions and the triangle argument of Lemma~\hyperref[thm:2]{2}.}

\textit{Proof.} Each cube meets $C^{\circ}$. Otherwise the other two cover $C^{\circ}$ and, by closedness, $C$, contrary to
Proposition~\hyperref[thm:B.3]{B.3}. Call a pair $X,Y$ missing if $X\cap Y\cap C^{\circ}=\varnothing$, and write $Z$ for the third cube. We
claim

\[
X,Y\ \text{missing}\quad \Longrightarrow\quad X\cap Y\cap C\subset Z.\tag{B.8}\label{eq:B.8}
\]

Otherwise take $p\in X\cap Y\cap C$ in an open ball disjoint from $Z$. Move from $p$ a sufficiently small
positive distance along segments toward points of $X\cap C^{\circ}$ and $Y\cap C^{\circ}$, respectively. The resulting
points belong to the same ball and to $C^{\circ}$. The segment joining them is covered by $X,Y$ alone. Its
two nonempty closed intersections must meet by connectedness, proving (\hyperref[eq:B.8]{B.8}).

In any one direction a cube contributes at most two in total edge length. Indeed each opposite pair
contributes at most one, including when an edge is missed. A cube meeting all four edges contributes
strictly less than one by Lemma~\hyperref[thm:3]{3}, part 4. Consequently two cubes cannot both meet all four edges of
a direction in a cover by three.

Assign owners to the vertices. If one cube $A$ owns four vertices they form a face, say $x=0$. The
other face has owners $B,D$, both occurring by the preceding length argument. Two adjacent vertices
on it have distinct owners, and $A$ misses their entire edge by the diagonal restriction. The edge gives
a $BD$ contact outside $A$. Hence $B,D$ are not missing. If $A,Y$ were missing for $Y=B$ or $D$, the
remaining cube $Z$ would meet every $x$-edge. Indeed it contains the endpoint of every edge ending in
$Z$. On an edge ending in $Y$, either it occurs between $A,Y$ or the direct transition lies in $Z$ by (\hyperref[eq:B.8]{B.8}).
This is impossible since $A$ meets all four edges.

Otherwise the counts are $3,3,2$. Three owned vertices must form a path of length two, since the
vertex of minority parity is adjacent to the other two by the antipodal restriction. Put one path at
$000,001,010$. In the remaining five vertices the other path can have middle vertex $100$, $101$, $110$ or
$111$. The first three choices force both neighbors, and $101,110$ are exchanged by swapping $y,z$. At
$111$ the two neighbors cannot be $101,110$ together, since this leaves an antipodal pair. This gives the
following three words after naming the other cubes.

\begin{grid}{llll}
Owners & $AB$ contact & $AD$ contact & $BD$ contact \\
\midrule
\texttt{AAABDDDB} & $0y1$ vs. $1y0$ & $x00$ vs. $x11$ & $1y1$ vs. $0y0$ \\
\texttt{AAABDBDD} & $0y1$ vs. $1y0$ & $x00$ vs. $011,101$ & $1y1$ vs. $0y0$ \\
\texttt{AAABDBDB} & $0y1$ vs. $1y0$ & $x00$ vs. $x11$ & $11z$ vs. $00z$ \\
\end{grid}

In each entry the third cube contains the second edge or the two indicated vertices. Hence it misses
the first edge by the opposite-edge or diagonal bound. A direct contact outside that cube follows,
ruling out every missing pair by (\hyperref[eq:B.8]{B.8}).

Take a point of each pair in $C^{\circ}$. Their compact convex hull is in $C^{\circ}$ and is covered. The triangle
argument of Lemma~\hyperref[thm:2]{2}, including its collinear case, supplies a triple point in that hull.\proofend

\paperpage{18}

\section{An explicit certificate for a midpoint}\label{sec:C}

\anchorhere{thm:C.1}\textbf{Lemma C.1} (Midpoint)\textbf{.} \textit{Let} $0\le h\le1$ \textit{and} $0\le m\le t\le1$\textit{. If a small cube contains the following six points, then} $h+t-m<1$\textit{.}

\[
P_0=000,\quad P_1=110,\quad P_2=(0,1/2,0),\quad P_3=00h,\quad P_4=10m,\quad P_5=10t.
\]

\textit{Proof.} Suppose $h+t-m\ge1$. Then $(h,m,t)$ is in the convex hull of

\[
(0,0,1),\quad (1,0,0),\quad (1,1,1),\quad (1,0,1)
\]

with weights $1-h,1-t,m,h+t-m-1$. By (\hyperref[eq:3]{3}), $\sqrt{2}-1<5/12$ and a small perturbation of the
frame preserving all strict inequalities, an unnormalized representative can be written

\[
Q=(12,5\sigma_{1}x,5\sigma_{2}y,5\sigma_{3}z),\quad 0<x,y,z<1,\quad \sigma_i\in\{-1,1\}.
\]

Here the magnitudes need not be sorted. For an ordered pair of points and row $i=1,2,3$ we require

\[
F_{abi}=2\|Q\|^2-\bigl[Q(2P_a-2P_b)\bar Q\bigr]_i>0.
\]

With $Q=(w,p_1,p_2,p_3)$ and components $X,Y,Z$ of $2P_a-2P_b$ in cyclic order $i,j,k$, this is

\[
F_{abi}=(w^2+p^2_i)(2-X)+(p^2_j+p^2_k)(2+X)+2(wp_k-p_{i}p_j)Y-2(wp_j+p_{i}p_k)Z.
\]

It is affine in $(h,m,t)$ and at most quadratic separately in $x,y,z$.

For each sign pattern add the indicated terms to form $G$. Three digits denote $abi$. A lowercase
suffix multiplies by that variable and an uppercase suffix multiplies by its complement. A coefficient
precedes a star. A missing coefficient is one. For example the first row is $F_{132}+xF_{152}$ and \texttt{2*101z}
means $2zF_{101}$. Thus $G>0$ would be necessary. The last column counts the negative coefficients
across all four position vertices.

\begin{grid}{llr}
Signs & Summands of $G$ & Negative \\
\midrule
\texttt{+++} & \texttt{132 152x} & 239 \\
\texttt{++-} & \texttt{2*101z 101x 501XZ 501XY 132xZ 152Z 152y 152Xy 313yz 343yZ} & 243 \\
\texttt{+-+} & \texttt{431xZ 132 152Z 152y 103xy} & 240 \\
\texttt{+--} & \texttt{4*131 2*431xZ 6*152yZ 4*252yz 2*103xy 2*503yz 3*503Xy} & 239 \\
\texttt{-++} & \texttt{421xY 521 521YZ 2*102z 313y 313xz 513xz} & 239 \\
\texttt{-+-} & \texttt{101z 501 501YZ 313y} & 231 \\
\texttt{--+} & \texttt{3*421xY 5*431 6*431Z 5*102z 313xz 3*513xz 6*513xy 2*523y 6*523yZ} & 232 \\
\texttt{---} & \texttt{131 131Y 503y} & 239 \\
\end{grid}

For each row substitute $x=u/(1+u),y=v/(1+v),z=w'/(1+w')$ and multiply by $[(1+ u)(1+v)(1+w')]^3$. The polynomial has degree at most three separately in each variable. At each
of the four vertices there are $4^3=64$ integer coefficients to check. The contribution of $x^{\alpha}(1-x)^{\beta}$
to the coefficient at $u^j$ after clearing the denominator is $\binom{3-\alpha-\beta}{j-\alpha}$, with out-of-range entries zero.
Multiply these factors for the three variables and sum with the indicated coefficients.

Expansion gives $1{,}902$ negative entries and $146$ zero entries among the $8\cdot4\cdot64=2{,}048$ coefficients.
The code in \texttt{search/midpoint.py} implements exactly this calculation. Thus $G\le0$ on each vertex
and, by affinity, throughout the convex hull. This contradicts $G>0$.\proofend

\paperpage{19}

\section{Exhaustive enumeration}\label{sec:D}

\subsection{A direct classification with seven vertex words}\label{sec:D.1}

One can obtain all the required representatives by hand. Number the four $x$-edges $0,1,2,3$ in the
order $x00,x01,x10,x11$. Thus the opposite pairs are $\{0,3\}$ and $\{1,2\}$. Edge 9 is $01z$. The following
table gives a list sufficient for every cover of the closed edges. Its last column is the list before the
three contradictions in Appendix~\hyperref[sec:D.4]{D.4}. The mask count precedes identification by symmetry.

\begin{dense}{lrrll}
Word & Labeled words & Masks & Possible insertion edges & Representatives \\
\midrule
\texttt{AAAABBBB} & 18 & 0 & none survive & --- \\
\texttt{AAAABBDD} & 72 & 9 & $0,1,2,3$ & \texttt{000,001,005,006} \\
\texttt{AAAABDDB} & 36 & 4 & $0,1,2,3$ & \texttt{003} \\
\texttt{AAAABBBD} & 144 & 5 & $0,1,2$ & \texttt{002,003,006} \\
\texttt{AAABDDDB} & 72 & 4 & $1,2$ & \texttt{000,002,006} \\
\texttt{AAABDBDB} & 144 & 4 & $1,9$ & \texttt{000,002,202} \\
\texttt{AAABDBDD} & 144 & 3 & $1,3$ & \texttt{000,002} \\
\end{dense}

\textbf{The vertex words.}\quad By Lemma~\hyperref[thm:3]{3}, an owner of four vertices owns a face. Place it at $x=0$. The
opposite face can be monochromatic, split into two edges, split into two diagonals, or split into a path
and a singleton. This gives the first four words. There are $3\cdot6$ ways to name and place the first face.
For an edge or diagonal split, a specified remaining label has four or two choices. For a singleton
choose its label and one of four corners. For two complete faces count the three directions and six
ordered pairs of labels. If no owner takes four vertices, the path classification in Appendix~\hyperref[sec:B.8]{B.8} gives
the last three words. Choose the two-vertex label in three ways and put the first of the two paths at
any of $8\cdot3$ positions. The second path has $1,2,2$ choices respectively.

\textbf{When} $A$ \textbf{owns a face.}\quad Only the $x$-edges admit insertions, since $A$ misses the opposite perimeter.
Their assigned lengths sum to four. Owner $A$ contributes strictly less than one. Each remaining label
must contribute more than one since the other contributes at most two. Thus each must touch both
opposite pairs but cannot touch all four edges. This rules out two complete faces.

\itemline \textbullet{} For the edge split each upper label can be inserted on at most one of the two edges ending in the
other label. There are $3^2$ choices. Reflecting $y$ or $z$ and renaming gives the empty mask, a single
insertion, or two insertions with equal or different $z$ bits.

\itemline \textbullet{} For the diagonal split each upper label must be inserted once on the other pair. All four choices
are equivalent under symmetries of the square.

\itemline \textbullet{} For a singleton at $111$, the label owning the other three corners cannot be inserted. The singleton
label needs at least one insertion on edges 1 and 2 and at most two on edges $0,1,2$. This leaves
five choices, paired by swapping $y,z$ except for $\{1,2\}$.

\textbf{When two owners have three vertices each.}\quad For \texttt{AAABDDDB} the two diagonals in the faces $x=0,1$
leave only $x$-edges, and $B$ owns edge 3, forbidding insertion on edge 0. Edges 1 and 2 are exchanged
by swapping $y,z$. For \texttt{AAABDBDB} the diagonals in $x=0,z=1$ and the full edge $1y0$ leave edges
1 and 9. They are exchanged by $(x,y,z)\mapsto(1-z,1-y,1-x)$. For \texttt{AAABDBDD} the diagonals in
$x=0,1$ and $z=1$ leave edges 1 and 3. Reflecting $x,y$ exchanges them. Using both would make
$A,D$ each touch all four $x$-edges. This proves the list.

\paperpage{20}

\subsection{Checking the counts by labeled enumeration}\label{sec:D.2}

Number vertices by their binary values. Use edge order

\[
x00,x01,x10,x11,\quad 0y0,0y1,1y0,1y1,\quad 00z,01z,10z,11z.
\]

For each of the $3^8$ words in $A,B,D$, reject any owner violating Lemma~\hyperref[thm:3]{3}, part 1. A set of four
vertices forms a face precisely when it induces four edges. Indeed the cube graph is bipartite and
every cycle of length four alternates two coordinate directions.

Let $M$ be the mask of edges with distinct end owners. Iterate over all subsets of $M$, including the
empty set. For each insertion mask, put an edge in $E_J$ if either endpoint has owner $J$ or there is an
insertion on that edge. The latter condition assigns all three owners a nonempty closed segment. A
singleton counts. For each $J$ and each owned face diagonal reject if any edge of $E_J$ is on the opposite
face. If $J$ owns both ends of any edge, reject if $E_J$ contains the opposite edge.

For each direction and each $J$, let $n_J$ count edges of that direction in $E_J$ and $o_J$ count complete
opposite pairs there. The upper bound for this owner's contribution in that direction is

\[
U_J=\begin{cases}1&o_J=2,\\n_J-o_J&o_J<2.\end{cases}
\]

It is strict if $o_J>0$. The case $o_J=2$ uses the four-segment argument of Appendix~\hyperref[sec:B.3]{B.3}. In the
remaining cases each occupied opposite pair contributes at most one. Reject if $\sum_J U_J<4$ or if
$\sum_J U_J=4$ and some $o_J>0$. Each rejection follows from Lemma~\hyperref[thm:3]{3} since the assigned lengths sum
to four.

\subsection{Symmetries and counts}\label{sec:D.3}

The $3!2^3=48$ permutations and independent reflections of the coordinates are all automorphisms
of the cube graph. There are no others. The image of $000$ and the images of its three neighbors
determine the vertices at distance two as the other common neighbors of pairs, and then the last
vertex. Reversing an edge reverses its order of cuts and complements their coordinates, leaving its
insertion bit unchanged.

Order words lexicographically by $A<B<D$, breaking ties by the integer mask. The verifier
\texttt{replay/cases.py} generates all labeled survivors, obtains the 48 symmetries from the $8!$ vertex
permutations, and repeatedly removes the orbit of the least remaining pattern under these symmetries
and the six renamings. The search program first reduces the words, then the masks under the stabilizer
of each word. The filters are invariant under both operations. These calculations give Table~\hyperref[table:1]{1}.

\begin{dense}{lrrlrr}
Representative & Index & Size & Representative & Index & Size \\
\midrule
\texttt{AAAABBDD/000} & 1 & 72 & \texttt{AAAABBDD/005} & 9 & 144 \\
\texttt{AAAABBDD/006} & 2 & 144 & \texttt{AAAABBBD/003} & 10 & 288 \\
\texttt{AAAABBBD/002} & 3 & 288 & \texttt{AAABDDDB/006} & 11 & 72 \\
\texttt{AAAABBBD/006} & 4 & 144 & \texttt{AAABDBDB/202} & 12 & 144 \\
\texttt{AAABDBDB/000} & 5 & 144 & \texttt{AAAABBDD/001} & 13 & 288 \\
\texttt{AAABDBDB/002} & 6 & 288 & \texttt{AAABDDDB/000} & I & 72 \\
\texttt{AAABDDDB/002} & 7 & 144 & \texttt{AAABDBDD/002} & II & 288 \\
\texttt{AAABDBDD/000} & 8 & 144 & \texttt{AAAABDDB/003} & III & 144 \\
\end{dense}

The sizes count labeled patterns. They sum to $2{,}808$. Roman numerals denote the three contradictions
proved next. Arabic numerals follow the order of the case index.

\paperpage{21}

\subsection{Three contradictions without any further search}\label{sec:D.4}

In each case read the four $x$-parallel edges in their standard order. The stated points are among
the required vertices or transitions. The arguments do not depend on the positions chosen on the
remaining edges.

\textbf{I.} \texttt{AAABDDDB/000}\textbf{.}\quad The chains are $AD,AD,AD,B$ with cuts $a,b,c$ on the first three. On $x01$ and
$x10$, the segments assigned to $A$ give $b+c<1$ by the opposite-edge bound. Those assigned to $D$
give $(1-b)+(1-c)<1$. The two inequalities are incompatible.

\textbf{II.} \texttt{AAABDBDD/002}\textbf{.}\quad The chains are $AD,ADB,AD,BD$ with cuts $a,(b,c),d,e$. The two opposite
segments assigned to $A$ give $b+d<1$. But $D$ contains $100,111,b01,d10$. In coordinates $(y,z,1-x)$
these are $000,110,(0,1,1-b),(1,0,1-d)$. By Lemma~\hyperref[thm:B.1]{B.1}, $2-b-d<1$, a contradiction.

\textbf{III.} \texttt{AAAABDDB/003}\textbf{.}\quad The chains are $ADB,ABD,AD,AB$ with cuts $(a,b),(c,d),e,f$. Part 4 of
Lemma~\hyperref[thm:3]{3} for $A$ and part 3 for $B,D$ give

\[
a+c+e+f<1,\quad b+f>1,\quad d+e>1.
\]

There is no insertion between $111$ and $110$. At least one of $B,D$ contains the midpoint of this edge.

\itemline \textbullet{} If $B$ contains it, use coordinates $(1-y,1-z,1-x)$. Here $111,100$ give the two vertices
in Lemma~\hyperref[thm:C.1]{C.1}. The segment from $111$ to $f11$ gives $h=1-f$ and the segment on $x01$ has
$m=1-d,t=1-c$. The lemma gives $1-f+d-c<1$. But $d>1-e>f+c$.

\itemline \textbullet{} If $D$ contains it, use coordinates $(1-y,z,1-x)$. Now $110,101$ give the vertices, the segment
from $110$ to $e10$ gives $h=1-e$ and the segment on $x00$ gives $m=1-b,t=1-a$. The
lemma gives $1-e+b-a<1$, whereas $b>1-f>e+a$.

This eliminates the last of the three orbits and leaves $2,808-72-288-144=2,304$ labeled
patterns.

\subsection{Reconstructing the point tables}\label{sec:D.5}

For each surviving representative start the three lists with owned vertices in binary order. Traverse the
twelve edges. Give consecutive lowercase letters to the cuts, always proceeding from free coordinate
zero to one. Enter the point at each cut in the two incident lists. Record its unordered pair of labels
on both incident faces. On an edge with two cuts retain the weak order of their parameters.

Next visit $x=0,x=1,y=0,y=1,z=0,z=1$ in that order. For each face with all three pairs,
use Lemma~\hyperref[thm:2]{2} and give two new letters to a shared point, assigning them to its free coordinates in
coordinate order. Append the same point to all three lists.

For instance \texttt{AAAABBDD/006} has chains $AB,ADB,ABD,AD$ and cuts $a,(b,c),(d,e),f$ on the
four $x$-edges. There are $BD$ cuts $g,h$ on $1y0,1y1$. Each of $y=0$ and $y=1$ has all three transition
types, so we get $i0j,k1l$. This yields precisely pattern 2, with $b\le c$ and $d\le e$.

This gives the full discrete implication used in Section~\hyperref[sec:8]{8}. A cover gives one of thirteen triples of lists
in which \textit{the same} letter has the same value throughout, both within and between cubes. Every row
must have width strictly less than one in its own frame.

\paperpage{22}

\section{Exact verification of the width inequalities}\label{sec:E}

\subsection{Strict feasibility at the boundary}\label{sec:E.1}

There are three uses of continuity in this proof. We specify their scope because equality in a single
width constraint can invalidate a covering.

\textbf{Positions in an original table.}\quad Keep all point indices even when two points coincide. Strict
feasibility of the finite system (\hyperref[eq:2]{2}) is open in the point coordinates for fixed frames. The original
parameters in Appendix~\hyperref[sec:F]{F} range over a product of intervals and triangles $b\le c$. Given a feasible
point, move it a sufficiently small distance toward one with all letters strictly interior and all orders
strict. This preserves the inequalities and every shared letter. In the resulting open set we can avoid
all grid planes at multiples of $2^{-20}$ and any finite collection of proper affine hyperplanes used to
separate cases. This argument is applied \textit{before} deriving additional restrictions. In the independent
prism theorem all positions in its closed domain, including isolated endpoints of contracted intervals,
are kept.

\textbf{Frames.}\quad A matrix in $\mathrm{SO}(3)$ fixes an axis $n$ and acts on the perpendicular plane by a rotation of
angle $\theta$. With Hamilton multiplication

\[
(a,u)(b,v)=(ab-u\cdot v,av+bu+u\times v),\qquad\overline{(a,u)}=(a,-u),
\]

the unit quaternion $q=(\cos(\theta/2),n\sin(\theta/2))$ sends a pure vector $v$ to

\[
qv\bar{q}=v\cos\theta+(n\times v)\sin\theta+n(n\cdot v)(1-\cos\theta).
\]

Thus these representatives cover the required frames. For every equivalent frame, exclude vanishing
components, ties between absolute values and the relation $S=T$. Before dividing by the scalar
component, the latter is an equality of the magnitudes of two products of disjoint pairs of components.
Each exclusion is a finite union of zero sets of nonzero homogeneous polynomials, each with empty
interior on the unit sphere. Left multiplication by any unit quaternion is an invertible linear map, and
the symmetry group is finite. We can therefore perturb a strictly feasible rotation and then choose a
representative as in Section~\hyperref[sec:5]{5}, with none of these degeneracies.

\textbf{Local parameters.}\quad For a fixed angular box and a specified side of $S=T$, the selected upper
bounds are polynomials. If all are strictly positive at a boundary point, they remain positive at nearby
interior parameters, including the strict side inequality when applicable. The same holds in each
interval or simplex used for position interpolation. This permits multiplication by local variables and
complements. A collapsed physical interval can be parameterized by a constant on a full unit interval.
This argument applies to the relaxed polynomial conditions alone. It does not require a perturbation
of a prism height, a contact or a common face point in the original geometry.

\subsection{Taking upper bounds in a chart}\label{sec:E.2}

Write $\sigma_i=\operatorname{sgn}q_i$ and $\pi=\sigma_1\sigma_2\sigma_3$. In (\hyperref[eq:4]{4}), $d>0$ since $2(27/64)^2<1$. The signs of $\alpha,\beta$ are
normally $\sigma_k,-\sigma_j$. Only the following exceptions are possible.

\itemline \textbullet{} For $\pi=1$ and $|q_k|$ smallest, multiply the sign of $\alpha$ by $\operatorname{sgn}(S-T)$.

\itemline \textbullet{} For $\pi=-1$ and $|q_j|$ smallest, multiply the sign of $\beta$ by $\operatorname{sgn}(S-T)$.

Indeed the exceptional comparisons reduce to $TRS-T^{2}R=TR(S-T)$. Therefore the verifier
can determine signs at $T=1/4,R=1/2$ and $S=1/8$ or $1/2$ in each chart. For each difference it
subtracts the upper endpoint of the second point from the lower endpoint of the first if the rotation
entry is positive, and uses the opposite extremes otherwise. These endpoint choices maximize the
slack separately in each row and are affine in the weights in (\hyperref[eq:5]{5}). Each choice only weakens a necessary
condition. When every interval is a singleton, the signs are immaterial.

\paperpage{23}

\subsection{Integer coefficients from ordered pairs of corners}\label{sec:E.3}

Let $v$ be a selected difference, identified with a pure quaternion. For row $i$ define the bilinear form

\[
A_i(L,R)=\operatorname{Re}(L\bar R)-[Lv\bar R]_i.
\]

The unreduced upper bound is $A_i(Q,Q)$ with $Q=(1,q_1,q_2,q_3)$. If $v_i=1$ at \textit{all} controls, put
$m=\max(|q_j|,|q_k|)$ and write $Q=Q_0+mV$, where $Q_0$ retains only the scalar and $i$ components.
Then $A_i(Q_0,Q_0)=0$, and bilinearity gives

\[
A_i(Q,Q)/m=A_i(V,Q)+A_i(Q_0,V).\tag{E.1}\label{eq:E.1}
\]

The only nonzero components of $V$ are signed versions of $1$ and one of $R,S,RS$. Formula (\hyperref[eq:E.1]{E.1})
evaluates the polynomial extension even when $m=0$ at a corner.

The quaternions $Q,Q_0,V$ are affine separately in $T,R,S$ on every angular box. Their controls are
their values at its eight corners. Use the unnormalized basis $t^a(1-t)^{n-a}$ in each local coordinate.
For $\nu\in\{0,1,2\}^3$ the coefficient of $A_i(L,R)$ is

\[
\sum_{\substack{\alpha,\beta\in\{0,1\}^3\\ \alpha+\beta=\nu}} A_i(L_\alpha,R_\beta).\tag{E.2}\label{eq:E.2}
\]

Indeed products of two degree-one basis functions add their indices. Enumerating all 64 ordered pairs
gives the 27 columns, with $S$ fastest, then $R$, then $T$. In the reduced case use both terms of (\hyperref[eq:E.1]{E.1}). For
the side row $\pm(S-T)$ take the product with the constant polynomial one.

Position endpoints are multiples of $1/U$ with $U=2^{20}$. After $b_T,b_R,b_S$ bisections in the three axes,
the respective endpoint denominators divide $64\cdot2^{b_T},2^{b_R},2^{b_S}$. Put $D=2^{6+b_T+b_R+b_S}$. At angular
corners all components of $DQ,DQ_0,DV$ are integers because no monomial uses a variable twice.
Multiplying all rows, including the side row, by $UD^2$ clears denominators in (\hyperref[eq:E.2]{E.2}). The verifier
accumulates the resulting sums using unbounded integers.

\subsection{Products and common columns}\label{sec:E.4}

Multiplying a row by $1-t$ or $t$ in the unnormalized basis raises its degree by one and adds zero or
one to its index. In the normalized basis the corresponding identities are

\[
(1-t)B_a^n(t)=\frac{n+1-a}{n+1}B_a^{n+1}(t),\qquad
tB_a^n(t)=\frac{a+1}{n+1}B_{a+1}^{n+1}(t).
\]

Use a common set of variables for all terms of a given certificate. Each term chooses a factor or its
complement in each selected variable. This gives a common column set in Proposition~\hyperref[thm:4]{4}. Omitting
positive binomial factors common to a column preserves the sign test. If a quadratic position variable
participates in a product, its three input controls must first acquire multipliers $1,2,1$ to give the
unnormalized basis. The position weights not involved in products remain common nonnegative
factors.

\subsection{Covering the orientation space}\label{sec:E.5}

Bisect in cyclic order $T,R,S,T,R,S,\ldots$. A terminal box gives a prefix of length $b=b_T+b_R+b_S\le 36$. Interleave the three binary subinterval indices, most significant bits first, in the same order to
obtain integer $k$. The descendants at depth 36 occupy exactly $[k2^{36-b},(k+1)2^{36-b})$. The verifier
requires these integer intervals to be consecutive from zero to $2^{36}$ for each of the 48 charts. The
geometric boxes are closed. A box can be discarded if $T(1+R+RS)>1$ already at the lower
corner. Otherwise one certificate covers the whole box for fixed coordinates, or one covers each
strict side it intersects for interval coordinates. By Proposition~\hyperref[thm:4]{4} and the perturbation argument this
excludes every strictly feasible frame.

\paperpage{24}

\section{The thirteen point tables}\label{sec:F}

\setlength{\parskip}{4.3pt}

Read three symbols $abc$ as the point $(a,b,c)$. Each letter denotes a variable in $[0,1]$ shared by every
occurrence in its pattern. Variables in different patterns are independent. The inequalities alongside a
pattern specify the order of cuts on edges with two transitions. In each row vertices come first, then
transitions in edge order, then triple points in face order. Each row must fit in one small cube. The
names on the right link to the proofs.

\begingroup\setlength{\parskip}{1.2pt}

\pointheader{\textbf{1}\quad \texttt{AAAABBDD/000}}{\hyperlink{leaf7}{\texttt{prism}, p. 7}}
\pointrow{$A$}{$000$\quad $001$\quad $010$\quad $011$\quad $a00$\quad $b01$\quad $c10$\quad $d11$\quad $gh0$\quad $ij1$}{$10$}
\pointrow{$B$}{$100$\quad $101$\quad $a00$\quad $b01$\quad $1e0$\quad $1f1$\quad $gh0$\quad $ij1$}{$8$}
\pointrow{$D$}{$110$\quad $111$\quad $c10$\quad $d11$\quad $1e0$\quad $1f1$\quad $gh0$\quad $ij1$}{$8$}

\pointheader{\textbf{2}\quad \texttt{AAAABBDD/006}\quad $b\le c,$\quad $d\le e$}{\hyperlink{leaf29}{\texttt{crossed}, p. 29}}
\pointrow{$A$}{$000$\quad $001$\quad $010$\quad $011$\quad $a00$\quad $b01$\quad $d10$\quad $f11$\quad $i0j$\quad $k1l$}{$10$}
\pointrow{$B$}{$100$\quad $101$\quad $a00$\quad $c01$\quad $d10$\quad $e10$\quad $1g0$\quad $1h1$\quad $i0j$\quad $k1l$}{$10$}
\pointrow{$D$}{$110$\quad $111$\quad $b01$\quad $c01$\quad $e10$\quad $f11$\quad $1g0$\quad $1h1$\quad $i0j$\quad $k1l$}{$10$}

\pointheader{\textbf{3}\quad \texttt{AAAABBBD/002}\quad $b\le c$}{\hyperlink{leaf31}{\texttt{corner}, p. 31}}
\pointrow{$A$}{$000$\quad $001$\quad $010$\quad $011$\quad $a00$\quad $b01$\quad $d10$\quad $e11$\quad $h0i$\quad $j1k$}{$10$}
\pointrow{$B$}{$100$\quad $101$\quad $110$\quad $a00$\quad $c01$\quad $d10$\quad $1f1$\quad $11g$\quad $h0i$\quad $j1k$}{$10$}
\pointrow{$D$}{$111$\quad $b01$\quad $c01$\quad $e11$\quad $1f1$\quad $11g$\quad $h0i$\quad $j1k$}{$8$}

\pointheader{\textbf{4}\quad \texttt{AAAABBBD/006}\quad $b\le c,$\quad $d\le e$}{\hyperlink{leaf33}{\texttt{double}, p. 33}}
\pointrow{$A$}{$000$\quad $001$\quad $010$\quad $011$\quad $a00$\quad $b01$\quad $d10$\quad $f11$\quad $i0j$\quad $kl0$}{$10$}
\pointrow{$B$}{$100$\quad $101$\quad $110$\quad $a00$\quad $c01$\quad $e10$\quad $1g1$\quad $11h$\quad $i0j$\quad $kl0$}{$10$}
\pointrow{$D$}{$111$\quad $b01$\quad $c01$\quad $d10$\quad $e10$\quad $f11$\quad $1g1$\quad $11h$\quad $i0j$\quad $kl0$}{$10$}

\pointheader{\textbf{5}\quad \texttt{AAABDBDB/000}}{\hyperlink{leaf35}{\texttt{pair}, p. 35}}
\pointrow{$A$}{$000$\quad $001$\quad $010$\quad $a00$\quad $b01$\quad $c10$\quad $0d1$\quad $01e$\quad $h0i$\quad $j1k$}{$10$}
\pointrow{$B$}{$011$\quad $101$\quad $111$\quad $b01$\quad $0d1$\quad $01e$\quad $10f$\quad $11g$\quad $h0i$\quad $j1k$}{$10$}
\pointrow{$D$}{$100$\quad $110$\quad $a00$\quad $c10$\quad $10f$\quad $11g$\quad $h0i$\quad $j1k$}{$8$}

\pointheader{\textbf{6}\quad \texttt{AAABDBDB/002}\quad $b\le c$}{\hyperlink{leaf38}{\texttt{insert}, p. 38}}
\pointrow{$A$}{$000$\quad $001$\quad $010$\quad $a00$\quad $b01$\quad $d10$\quad $0e1$\quad $01f$\quad $i1j$\quad $kl1$}{$10$}
\pointrow{$B$}{$011$\quad $101$\quad $111$\quad $c01$\quad $0e1$\quad $01f$\quad $10g$\quad $11h$\quad $i1j$\quad $kl1$}{$10$}
\pointrow{$D$}{$100$\quad $110$\quad $a00$\quad $b01$\quad $c01$\quad $d10$\quad $10g$\quad $11h$\quad $i1j$\quad $kl1$}{$10$}

\endgroup

\textbf{Example.}\quad In pattern 1 the assignments of Section~\hyperref[sec:7]{7} are $(\alpha_0,\alpha_1)=(a,b)$ and $(\gamma_0,\gamma_1)=(c,d)$.
The four points on the two faces $z=0,1$ are $T_0=1e0$, $T_1=1f1$, $Q_0=gh0$ and $Q_1=ij1$. The
last column counts points before any coincidences.

\paperpage{25}

\setlength{\parskip}{4.3pt}

\subsection{Point tables for the remaining seven patterns}\label{sec:F.1}

\setlength{\parskip}{4.3pt}

The four patterns grouped under \texttt{six} will each be reduced to a set of six points. The last pattern,
\texttt{single}, uses the full table again.

\begingroup\setlength{\parskip}{1.2pt}

\pointheader{\textbf{7}\quad \texttt{AAABDDDB/002}\quad $b\le c$}{\hyperlink{leaf39}{\texttt{adjacent}, p. 39}}
\pointrow{$A$}{$000$\quad $001$\quad $010$\quad $a00$\quad $b01$\quad $d10$\quad $0e1$\quad $01g$\quad $i0j$\quad $k1l$}{$10$}
\pointrow{$B$}{$011$\quad $111$\quad $b01$\quad $c01$\quad $0e1$\quad $1f1$\quad $01g$\quad $11h$\quad $i0j$\quad $k1l$}{$10$}
\pointrow{$D$}{$100$\quad $101$\quad $110$\quad $a00$\quad $c01$\quad $d10$\quad $1f1$\quad $11h$\quad $i0j$\quad $k1l$}{$10$}

\pointheader{\textbf{8}\quad \texttt{AAABDBDD/000}}{\hyperlink{leaf41}{\texttt{diagonal}, p. 41}}
\pointrow{$A$}{$000$\quad $001$\quad $010$\quad $a00$\quad $b01$\quad $c10$\quad $0e1$\quad $01g$\quad $i0j$\quad $k1l$}{$10$}
\pointrow{$B$}{$011$\quad $101$\quad $b01$\quad $d11$\quad $0e1$\quad $1f1$\quad $01g$\quad $10h$\quad $i0j$\quad $k1l$}{$10$}
\pointrow{$D$}{$100$\quad $110$\quad $111$\quad $a00$\quad $c10$\quad $d11$\quad $1f1$\quad $10h$\quad $i0j$\quad $k1l$}{$10$}

\pointheader{\textbf{9}\quad \texttt{AAAABBDD/005}\quad $a\le b,$\quad $d\le e$}{\hyperlink{leaf42}{\texttt{six}, p. 42}}
\pointrow{$A$}{$000$\quad $001$\quad $010$\quad $011$\quad $a00$\quad $c01$\quad $d10$\quad $f11$\quad $i0j$\quad $k1l$\quad $mn0$\quad $op1$}{$12$}
\pointrow{$B$}{$100$\quad $101$\quad $b00$\quad $c01$\quad $d10$\quad $e10$\quad $1g0$\quad $1h1$\quad $i0j$\quad $k1l$\quad $mn0$\quad $op1$}{$12$}
\pointrow{$D$}{$110$\quad $111$\quad $a00$\quad $b00$\quad $e10$\quad $f11$\quad $1g0$\quad $1h1$\quad $i0j$\quad $k1l$\quad $mn0$\quad $op1$}{$12$}

\pointheader{\textbf{10}\quad \texttt{AAAABBBD/003}\quad $a\le b,$\quad $c\le d$}{\hyperlink{leaf42}{\texttt{six}, p. 42}}
\pointrow{$A$}{$000$\quad $001$\quad $010$\quad $011$\quad $a00$\quad $c01$\quad $e10$\quad $f11$\quad $i1j$\quad $kl0$}{$10$}
\pointrow{$B$}{$100$\quad $101$\quad $110$\quad $b00$\quad $d01$\quad $e10$\quad $1g1$\quad $11h$\quad $i1j$\quad $kl0$}{$10$}
\pointrow{$D$}{$111$\quad $a00$\quad $b00$\quad $c01$\quad $d01$\quad $f11$\quad $1g1$\quad $11h$\quad $i1j$\quad $kl0$}{$10$}

\pointheader{\textbf{11}\quad \texttt{AAABDDDB/006}\quad $b\le c,$\quad $d\le e$}{\hyperlink{leaf43}{\texttt{six}, p. 43}}
\pointrow{$A$}{$000$\quad $001$\quad $010$\quad $a00$\quad $b01$\quad $d10$\quad $0f1$\quad $01h$\quad $j0k$\quad $lm0$}{$10$}
\pointrow{$B$}{$011$\quad $111$\quad $b01$\quad $c01$\quad $d10$\quad $e10$\quad $0f1$\quad $1g1$\quad $01h$\quad $11i$\quad $j0k$\quad $lm0$}{$12$}
\pointrow{$D$}{$100$\quad $101$\quad $110$\quad $a00$\quad $c01$\quad $e10$\quad $1g1$\quad $11i$\quad $j0k$\quad $lm0$}{$10$}

\pointheader{\textbf{12}\quad \texttt{AAABDBDB/202}\quad $b\le c,$\quad $f\le g$}{\hyperlink{leaf43}{\texttt{six}, p. 43}}
\pointrow{$A$}{$000$\quad $001$\quad $010$\quad $a00$\quad $b01$\quad $d10$\quad $0e1$\quad $01f$\quad $0jk$\quad $lm1$}{$10$}
\pointrow{$B$}{$011$\quad $101$\quad $111$\quad $c01$\quad $0e1$\quad $01g$\quad $10h$\quad $11i$\quad $0jk$\quad $lm1$}{$10$}
\pointrow{$D$}{$100$\quad $110$\quad $a00$\quad $b01$\quad $c01$\quad $d10$\quad $01f$\quad $01g$\quad $10h$\quad $11i$\quad $0jk$\quad $lm1$}{$12$}

\pointheader{\textbf{13}\quad \texttt{AAAABBDD/001}\quad $a\le b$}{\hyperlink{leaf44}{\texttt{single}, p. 44}}
\pointrow{$A$}{$000$\quad $001$\quad $010$\quad $011$\quad $a00$\quad $c01$\quad $d10$\quad $e11$\quad $h0i$\quad $jk1$}{$10$}
\pointrow{$B$}{$100$\quad $101$\quad $b00$\quad $c01$\quad $1f0$\quad $1g1$\quad $h0i$\quad $jk1$}{$8$}
\pointrow{$D$}{$110$\quad $111$\quad $a00$\quad $b00$\quad $d10$\quad $e11$\quad $1f0$\quad $1g1$\quad $h0i$\quad $jk1$}{$10$}

\endgroup

\paperpage{26}

\section{The prism reduction in both directions}\label{sec:G}

Here we make precise the effect of discarding $A$ in Section~\hyperref[sec:7]{7}. We also give an exact elimination
of the shared positions for two prescribed frames. This separates the role of the positions from the
universal obstruction supplied by Theorem~\hyperref[thm:5]{5}.

\subsection{Which positions can be recovered?}\label{sec:G.1}

In pattern 1 the four cuts from the face $x=0$ and the common points $Q_i$ give two distinct restrictions
on $A$,

\[
\alpha_0+\alpha_1+\gamma_0+\gamma_1<1,\tag{G.1}\label{eq:G.1}
\]

\[
\max(\alpha_0,\gamma_0,x_0)+\max(\alpha_1,\gamma_1,x_1)<1.\tag{G.2}\label{eq:G.2}
\]

The first is Lemma~\hyperref[thm:3]{3}, part 4, applied to the segments starting at $x=0$. The second is Lemma~\hyperref[thm:B.2]{B.2} in
coordinates $(u,v,h)=(z,y,x)$. A face point can be much farther from $x=0$ than the cuts on its
two edges. It is essential in (\hyperref[eq:G.2]{G.2}).

For $J=B,D$ recall $e_B=0,e_D=1$. Fix two actual small cubes $B,D$ containing their respective
lists (\hyperref[eq:6]{6}) for some $H_i,t_i,b_i$. Their four entry points are

\[
d^J_i=\min\{x\in[0,1]:(x,e_J,i)\in J\},\quad E^J_i=(d^J_i,e_J,i).
\]

The minimum exists because $J$ is closed and contains $(1,e_J,i)$. Convexity gives exactly $[d^J_i,1]$ as its
interval on that edge. Hence some four cuts for $B,D$ satisfy (\hyperref[eq:G.1]{G.1}) precisely if $\sum_{i,J}d_i^J<1$. The
choice $H_i$ used to define the prism is only an upper bound for each entry coordinate on that layer.

\anchorhere{thm:G.1}\textbf{Proposition G.1.} \textit{The fixed cubes} $B,D$ \textit{can be completed to a cover realizing pattern 1 if and only if there are two points} $Q_i\in B\cap D\cap C\cap\{z=i\}$ \textit{for which the set}

\[
\{(0,j,i):i,j\in\{0,1\}\}\cup\{E^J_i:i\in\{0,1\},J=B,D\}\cup\{Q_0,Q_1\}
\]

\textit{has width} $w$ \textit{strictly less than one.}

\textit{Proof.} Given a completion, keep its face points. The cuts may be decreased to the respective entry
coordinates, because $A$ contains the segments up to the old cuts. This yields the stated ten points in
$A$. Conversely choose a cube for these ten points by (\hyperref[eq:2]{2}). Use the entries as the four cuts and keep
the two transitions $T_i$ of the fixed pair. The two new common points supply the remaining entries of
pattern 1. Apply Proposition~\hyperref[thm:A.1]{A.1} to these three actual cubes.\proofend

\subsection{Passing to equality}\label{sec:G.2}

The proof of Theorem~\hyperref[thm:5]{5} needs only one direction of the following equivalence. A strict fit of both
lists for some $H_0+H_1<1$ is equivalent to a strict fit for some $H_0+H_1=1$. To increase $H_1$ to
$1-H_0$, move the two side points along their own segments and take the new $R_1$ on $[R_1,T_1]$ at the
new first coordinate. This also works if $R_1$ has to move all the way to $T_1$. Conversely, decrease a
positive $H_i$ slightly, holding $b_i,t_i$ and both frames fixed. The strict finite widths persist by continuity,
so one can choose new translations. Similarly a strict fit at a saturated endpoint or equal lengths
would persist for nearby unequal positive lengths. The closed-domain computation of Section~\hyperref[sec:7.1]{7.1}
covers the endpoints directly.

\paperpage{27}

\subsection{Eliminating the common length for two fixed frames}\label{sec:G.3}

Set $X=1-x$, $Y_B=y$, $Y_D=1-y$. Let the two lengths be $L_0=p$, $L_1=1-p$. By the preceding
argument and a possible exchange of the layers we may test strict existence for $0<p<1/2$. Fix
both orthonormal frames in these local coordinates. For each row $f=(a_f,b_f,c_f)$ choose its sign to
make $b_f\ge0$. Write

\[
O_i=(0,i),\quad E_i=(L_i,i),\quad \mathcal{B}=\{O_0,E_0,O_1,E_1\},\quad A_f(X,z)=a_{f}X+c_{f}z.
\]

Here $\mathcal{B}$ is the base in the $(X,z)$ plane. Both cubes have the four corresponding points at their own
height $Y_J=0$.

\anchorhere{thm:G.2}\textbf{Proposition G.2.} \textit{For these frames there is a strict fit of both saturated lists for some} $p\in(0,1/2)$
\textit{and some four common heights if and only if the following family of at most} $98$ \textit{affine functions of} $p$ \textit{is simultaneously positive.}

\itemline \textit{1. Include} $p$ \textit{and} $1/2-p$\textit{. For each of the six rows require}

\[
|c_f+a_f(1-p)|<1,\quad |c_f-a_{f}p|<1.\tag{G.3}\label{eq:G.3}
\]

\textit{Each absolute value gives two affine tests.}

\itemline \textit{2. For every cross pair of rows} $f$ \textit{of} $B$ \textit{and} $g$ \textit{of} $D$ \textit{with} $b_{f}b_g>0$\textit{, put}

\[
P_f(i)=\begin{cases}O_i&a_f\ge0,\\ E_i&a_f<0,\end{cases}
\qquad V_z=\begin{cases}E_z&a_fb_g+a_gb_f\ge0,\\ O_z&\text{otherwise.}\end{cases}
\]

\textit{Define} $P_g$ \textit{in the same way as} $P_f$ \textit{. For every} $i,j,z\in\{0,1\}$ \textit{include the function}

\[
b_f+b_g-b_{f}b_g-b_g[A_f(V_z)-A_f(P_f(i))]-b_f[A_g(V_z)-A_g(P_g(j))].\tag{G.4}\label{eq:G.4}
\]

\textit{Proof.} On a single layer all base differences have magnitude at most $|a_f|L_i<1$. The two extreme
signed cross-layer differences are those in (\hyperref[eq:G.3]{G.3}), in either order. This proves the base test. Adding
nonnegative heights at the four base points leaves each row minimum unchanged. Thus rows with
$b_f=0$ need no further test. At $V\in\mathcal{B}$ the admissible heights must satisfy $Y_J<C_J(V)$, where

\[
C_J(V)=\min_{\substack{f\ \text{of}\ J\\ b_f>0}}
\frac{1+\min_{W\in\mathcal B}A_f(W)-A_f(V)}{b_f}.
\]

The minimum ranges over at least one row and all its terms are positive by the base test. Since
$Y_B+Y_D=1$, a common point exists exactly when $C_B(V)+C_D(V)>1$. For sufficiency take
$Y_B$ strictly between $\max(0,1-C_D(V))$ and $\min(1,C_B(V))$. The four choices are independent
because the minima stay fixed.

Test every row pair and clear $b_{f}b_g$. The reference minima can be taken separately at $P_f(i),P_g(j)$ by
testing both layers for each. The coefficient of $X$ at the tested point is $-a_{f}b_g-a_{g}b_f$, so the smaller
value on layer $z$ is at $V_z$. This proves (\hyperref[eq:G.4]{G.4}). There are at most $2+24+9\cdot8=98$ tests.\proofend

Write the functions as $s_{\nu}+t_{\nu}p$. Strict feasibility is equivalent to $s_{\nu}>0$ for every $t_{\nu}=0$, and
$t_{\mu}s_{\nu}-t_{\nu}s_{\mu}>0$ for every $t_{\mu}>0>t_{\nu}$. Indeed each lower bound must be below each upper
bound, and both kinds occur. A failed pair gives a nonpositive constant combination with coefficients
$-t_{\nu},t_{\mu}$. This explains why the two layers must use the same length in the proof. Testing them at two
independently chosen lengths loses precisely such comparisons.

\paperpage{28}

\section{Reading the 193 template exclusions}\label{sec:H}

Each numbered row below is a universal statement. For \textit{every} allowed choice of its parameters, the
designated points fail to fit in any small cube. The proof of each such statement is Proposition~\hyperref[thm:4]{4} with
the finite integer weights in the corresponding orientation test. The row numbers are local to the
file stem. Each group begins with these tests in the printed order. The remaining tests in the file are
associated with the position trees.

\subsection{Conventions for the tables}\label{sec:H.1}

Unless specified otherwise, use the entire point list for the indicated cube from Appendix~\hyperref[sec:F]{F}. The
uppercase parameters $X,Y,Z$ vary independently in $[0,1]$ and are local to one row. All lowercase letters belong to $[0,1]$. For example $a,d,k\le9X/128$ places \textit{each} of those coordinates in $[0,9X/128]$.
An unmentioned letter may take any value in $[0,1]$. This relaxes unlisted orders and dependencies.
Bounds on common letters in different rows are not propagated automatically. We prove each such
implication in the case analysis.

For endpoints affine in each variable separately, take controls in binary order with $X$ varying fastest,
then $Y$, then $Z$. Interpolation uses products of the corresponding linear weights. Repetitions are
harmless if an endpoint is constant in some variable. In \textnormal{corner} 17, \textnormal{corner} 20 and \textnormal{double} 15, use the
degree-two controls for $X$,

\[
(X,X^2)=(0,0),(1/2,0),(1,1),\quad \lambda=((1-X)^2,2X(1-X),X^2).
\]

The middle control need not be an actual position. For \textnormal{single} 1 and \textnormal{six} 1--21, the case analyses
specify the domains and controls separately. The verifier reconstructs all these bounds as fractions
and checks containment by the stored intervals in units of $2^{-20}$. Since all weights are nonnegative,
outward rounding in the data preserves every required point.

\subsection{Templates for the truncated prism}\label{sec:H.2}

For pattern 1 use the eight points $F(p;u,r,v,w)$ in Section~\hyperref[sec:7.1]{7.1}, in the order given there. The
following are the exact substitutions behind Table~\hyperref[table:2]{2}. The unlisted coordinate $1-p$ is evaluated with
the same weights as $p$.

\begin{dense}{rrrrrr}
No. & $p$ & $u$ & $r$ & $v$ & $w$ \\
\midrule
1 & $X/32+Y/2-XY/32$ & $1-X/16$ & $1-X/16$ & $3X/64$ & $0$ \\
2 & $XY/32$ & $1-X/16$ & $1-X/16$ & $3X/64$ & $3X/64$ \\
3 & $Y/8$ & $15/16$ & $15/16$ & $X/16$ & $1-X/8$ \\
4 & $XY/8$ & $X/16$ & $0$ & $1-3XZ/64$ & $3XZ/32$ \\
5 & $XY/8$ & $0$ & $X/16$ & $1-3XZ/64$ & $3XZ/32$ \\
6 & $XY/32$ & $X/16$ & $0$ & $3XZ/64$ & $1-3XZ/64$ \\
7 & $XY/32$ & $0$ & $X/16$ & $3XZ/64$ & $1-3XZ/64$ \\
8 & $Y/2$ & $1-XY/8$ & $1-XY/8$ & $0$ & $5X/16$ \\
9 & $Y/2$ & $XY/8$ & $0$ & $1-3XY/32$ & $1-5X/16$ \\
10 & $Y/2$ & $0$ & $XY/8$ & $1-3XY/32$ & $1-5X/16$ \\
11 & $Y/4$ & $1-XY/8$ & $1-XY/8$ & $0$ & $5X/8$ \\
12 & $Y/4$ & $XY/8$ & $0$ & $1-3XY/32$ & $1-5X/8$ \\
13 & $Y/4$ & $0$ & $XY/8$ & $1-3XY/32$ & $1-5X/8$ \\
\end{dense}

For example, in row 1 put $t=X/16$. Then $p=t/2+Y(1/2-t/2)$ ranges over the entire
required interval. In rows 4 and 5 use $p=2tY$ and $a=3tZ/4$. In rows 8--10 the substitution is
$(p,b)=(Y/2,X/4)$ and in rows 11--13 it is $(Y/4,X/2)$. These rectangles are deliberately large
enough to contain the comparison region. The proof in Section~\hyperref[sec:7.1]{7.1} uses no claim about profiles
outside the stated families.

\paperpage{29}

\section{Insertions on opposite edges of a face pattern}\label{sec:I}

Use pattern 2, \texttt{AAAABBDD/006}, with $b\le c,d\le e$. Put $R=1-e$, $J=1-j$. The segments on
$x01,x10$ give $e-c<P(d)$ for $B$ and $c-e<P(b)$ for $D$, by (\hyperref[eq:B.4]{B.4}). In particular

\[
1-c\le R+P(d).\tag{I.1}\label{eq:I.1}
\]

Reflecting both $y$ and $z$ and interchanging $B,D$ gives

\[
a\leftrightarrow f,\quad b\leftrightarrow d,\quad c\leftrightarrow e,\quad i\leftrightarrow k,\quad j\leftrightarrow1-l,\quad g\leftrightarrow1-h.
\]

We may assume $g+h\ge1$. Since $a+d<1$, \textnormal{crossed} 1 with $X=d,Y=1-g$ gives $c>5/8$.
The arguments below do not assume this choice of symmetry unless stated, so they apply in both
directions.

\subsection{A bound for the first cut on each inserted edge}\label{sec:I.1}

Suppose $s=1-b\le1/8$. Apply Lemma~\hyperref[thm:B.2]{B.2} to $A$ along both $y$ and $z$ to get $a,d,f,k\le9s/16$.
Since $c\ge b$, the product bound for $D$ gives

\[
e\ge c-P(b)\ge\frac{s(1-s)}{1+s}\ge 3s/4.
\]

Use $X=8s$ in \textnormal{crossed} 2--7. When $e\le1/4$, rows 4 and 5 imply $l>s/2$ and $g>1-s/8$. These
violate row 3. When $e\ge1/4$, row 2 gives $l<s/2$, and rows 6 and 7 with $Y=4R/3$ and $Y=J$
give $l>R$ and $l>J$. Now $p=\max(d,k)\le1/8$ and $i\le1-p$ by the full-face bound. Row 8 with
$X=8l,Y=8p$ excludes $B$. Thus $b<7/8$ and by reflection $d<7/8$.

\subsection{A high point on the side of the full face}\label{sec:I.2}

Three bounds on $R$ follow from \textnormal{crossed} 9--11.

\begin{grid}{rllll}
No. & Bound on $b$ & Bound on $c$ & Other hypotheses & Conclusion \\
\midrule
9 & $b\le1/2$ & $c\ge5/8$ & $f\le1/4$ & $R<3f/4$ \\
10 & $b\le1/2$ & $c\ge3/4$ & $f\le1/4$ & $R<5f/8$ \\
11 & $b\le7/8$ & $c\ge15/16$ & $f,k,l\le1/8$ & $R<5f/8$ \\
\end{grid}

Indeed if the bound fails, move $e10$ toward $110$ in $D$ to attain the stated threshold, and take $X= 4f,4f,8f$, respectively. All other positions remain available to $D$.

Now put $s=1-\max(a,i)$. We exclude the following three combinations. The last three columns
are consequences of the hypotheses, used to apply the indicated pair of templates.

\begin{grid}{rlllllll}
Rows & $s$ & $l$ & $b$ & $c$ & $d,f,k$ & $1-c$ & $R$ \\
\midrule
12, 13 & $\le1/4$ & $\le1/4$ & $\le1/2$ & $\ge5/8$ & $\le5s/8$ & $\le7s/8$ & $\le s/2$ \\
14, 15 & $\le1/8$ & $\le1$ & $\le1/2$ & $\ge5/8$ & $\le9s/16$ & $\le3s/4$ & $\le3s/8$ \\
16, 17 & $\le1/8$ & $\le1/8$ & $\le7/8$ & $\ge15/16$ & $\le9s/16$ & $\le3s/4$ & $\le3s/8$ \\
\end{grid}

The bounds on $d,f,k$ are Lemma~\hyperref[thm:B.2]{B.2}. In the first line, row 9 gives $R<15s/32$, so (\hyperref[eq:I.1]{I.1}) gives
$1-c<7s/8$ since $P(5s/8)\le20s/59$. In the second line this preliminary estimate implies $c>3/4$.
Apply row 10 to get $R<45s/128$ and (\hyperref[eq:I.1]{I.1}) to obtain $1-c<3s/4$. In the third line use row 11 for
the same estimates.

\paperpage{30}

For the three lines choose $(X,Y)=(4l,4s),(l,8s),(8l,8s)$, respectively. If $J\le sl$, cube $B$ has
$j\ge1-sl$ and violates the first template of the pair. If $J\ge sl$, replace $i0j$ in $D$ by a point on
the segment toward $b01$ with third coordinate $1-sl$. Its first coordinate may now range freely.
The second template excludes the new list. This proves the three claims including equality in the
comparison.

\subsection{Templates for \texttt{crossed}}\label{sec:I.3}

\begin{templates}{rcl}
No. & Cube & Constraints on its points \\
\midrule
1 & $B$ & $a\le1-X$,\quad $c\le5/8$,\quad $d=X$,\quad $g=1-Y$ ,\quad $h\ge Y$ \\
2 & $B$ & $a,d,k\le9X/128$,\quad $c\ge1-X/8$,\quad $e\ge1/4$,\quad $l\ge X/16$ \\
3 & $B$ & $a,d,k\le9X/128$,\quad $c\ge1-X/8$,\quad $e\ge3X/32$,\quad $g\ge1-X/64$,\quad $l\ge X/16$ \\
4 & $D$ & $b=1-X/8$,\quad $c\ge1-X/8$,\quad $e\le1/4$,\quad $f,k\le9X/128$,\quad $l\le X/16$ \\
5 & $D$ & $b=1-X/8$,\quad $c\ge1-X/8$,\quad $e\le1/4$,\quad $f,k\le9X/128$,\quad $g\le1-X/64$ \\
6 & $D$ & $b=1-X/8$,\quad $c\ge1-X/8$,\quad $e=1-3Y/4$,\quad $f,k\le9X/128$,\quad $l\le3Y/4$ \\
7 & $D$ & $b=1-X/8$,\quad $c\ge1-X/8$,\quad $e\ge1/4$,\quad $f,k\le9X/128$,\quad $j=1-Y$ ,\quad $l\le Y$ \\
8 & $B$ & $a\le1/8$,\quad $c\ge7/8$,\quad $d,k\le Y/8$,\quad $e,j\ge1-X/8$,\quad $i\le1-Y/8$,\quad $l=X/8$ \\
9 & $D$ & $b\le1/2$,\quad $c\ge5/8$,\quad $e=1-3X/16$,\quad $f\le X/4$ \\
10 & $D$ & $b\le1/2$,\quad $c\ge3/4$,\quad $e=1-5X/32$,\quad $f\le X/4$ \\
11 & $D$ & $b\le7/8$,\quad $c\ge15/16$,\quad $e=1-5X/64$,\quad $f\le X/8$,\quad $k,l\le1/8$ \\
12 & $B$ & $a,i\le1-Y/4$,\quad $c\ge1-7Y/32$,\quad $d,k\le5Y/32$,\quad $e\ge1-Y/8$,\quad $j\ge1-XY/16$, \\
 &  & $l=X/4$ \\
13 & $D$ & $b\le1/2$,\quad $c\ge1-7Y/32$,\quad $e\ge1-Y/8$,\quad $f,k\le5Y/32$,\quad $j=1-XY/16$,\quad $l=X/4$ \\
14 & $B$ & $a,i\le1-Y/8$,\quad $c\ge1-3Y/32$,\quad $d,k\le9Y/128$,\quad $e\ge1-3Y/64$,\quad $j\ge1-XY/8$, \\
 &  & $l=X$ \\
15 & $D$ & $b\le1/2$,\quad $c\ge1-3Y/32$,\quad $e\ge1-3Y/64$,\quad $f,k\le9Y/128$,\quad $j=1-XY/8$,\quad $l=X$ \\
16 & $B$ & $a,i\le1-Y/8$,\quad $c\ge1-3Y/32$,\quad $d,k\le9Y/128$,\quad $e\ge1-3Y/64$,\quad $j\ge1-XY/64$, \\
 &  & $l=X/8$ \\
17 & $D$ & $b\le7/8$,\quad $c\ge1-3Y/32$,\quad $e\ge1-3Y/64$,\quad $f,k\le9Y/128$,\quad $j=1-XY/64$, \\
 &  & $l=X/8$ \\
\end{templates}\vspace{9pt}

\subsection{Remaining positions}\label{sec:I.4}

The tree uses $g+h\ge1$, the two orders, $a+b+d+f<1$ by the four-segment bound, and

\[
d+i,f+i,a+k,b+k,i+k<1
\]

by the full-face bound. Use both product inequalities above. Apply the high-point bounds and the
three exclusions in both reflected positions. For example if $\max(a,i)\ge7/8$ and $c\ge15/16$, then
$l>1/8$ by rows 16 and 17. On reflection this gives the corresponding bound $j<7/8$.

Some leaves compare $J$ with $\rho l$, where $\rho\in\{1,1/2,2,1/4,4\}$. Use $j\ge1-\rho l$ in $B$ on the first
side. On the other side move toward $b01$ inside $D$ as before to get $j=1-\rho l$, allowing the new first
coordinate to lie in the interval spanned by the ranges of $i,b$. These are the two tests checked at a
paired leaf. The $15{,}153$ nodes are verified by the procedure in Appendix~\hyperref[sec:R]{R}.

\paperpage{31}

\section{A single insertion with one isolated vertex}\label{sec:J}

Use pattern 3, \texttt{AAAABBBD/002}, with $b\le c$. Put $r=1-c$ and $\delta=1-i$. The four-segment, height
and opposite-edge bounds give

\[
a+b+d+e<1,\quad d+h,e+h,a+j,b+j,h+j<1,\quad r<P(d),\quad (1+b)(1+d)<2.
\]

For a test of $B$ alone, we can replace $d$ by any $p\in[d,1-\max(a,h)]$, since $p10\in[d10,110]$.

\subsection{Comparisons used more than once}\label{sec:J.1}

Here and below the row numbers refer to the \texttt{corner} templates. Negating each conclusion with the
given hypotheses places the designated list in the corresponding template.

\begin{grid}{rlll}
Rows & Cube & Additional assumptions & Necessary conclusion \\
\midrule
1, 2 & $B$ & none & $k,g<3d/8$ \\
3 & $B$ & none & $2g<\delta$ \\
4 & $B$ & $p\le3/4$ & $3pk<\delta$ \\
5 & $B$ & $p\le1$ & $15pk/8<\delta$ \\
6 & $B$ & $a,d\le1/4$ & $2k<\delta$ \\
7 & $B$ & $a,d\le1/2$ & $3k/2<\delta$ \\
8, 10 & $B$ & $a,d\le1/4$ & $k,g<ad/2$ \\
9, 11 & $B$ & $a,d,h,\delta\le1/4$ & $k<3d\delta/4,g<d\delta/2$ \\
12, 13 & $B$ & $a,h\le1/4$ & $r<\delta$ \\
14 & $A$ & $j\ge3/4$ & $e<1-j$ \\
15 & $A$ & $j\ge1/2$ & $e<5(1-j)/4$ \\
\end{grid}

For rows 3--7 use $g,k<3d/8$, so for example row 4 allows $k\le3/8$ and sets $d=p$, $i\ge1-3pk$.
For rows 6 and 7, $d\le m$ gives $k\le m/2$. In rows 12 and 13 split at $d=3/4$ to keep $\min(1/4,1-d)$
affine. In rows 14 and 15 use $1-j$ and $k$ as parameters and $d\ge8k/3$.

\subsection{Five exclusions for the cube at the isolated vertex}\label{sec:J.2}

To lower $\delta$ to $u$, take a point on the segment from $h0i$ toward $b01$ inside $D$, giving a new first
coordinate between $h$ and $b$ and a third coordinate $1-u$.

\textbf{Row 16.}\quad If $s=1-b\le1/4$, then $a,d,e,j\le s$, $d\le s/(1+b)$ and $r\le s/(1+3b)\le5s/16$. Lower
$\delta$ to $u=\min(\delta,s/2)$. Rows 3, 6, 8 and 10 give $g,k\le\min(\delta/2,ad/2)\le u/2$. Take $s=X/4$,
$u=sY/2$ and leave the new first coordinate free. Row 16 is impossible.

\textbf{Row 17.}\quad If $s=1-e\le1/4$, then $a,b,d,h\le s$ and row 15 forces $j<1/2$. Also $r\le P(s)\le 37s/64$. Lower $\delta$ to $u=\min(\delta,s)$, retaining the new first coordinate at most $s$. For $\delta\le s$ use rows 9
and 11, and for $\delta>s$ use 8 and 10. Both give $g\le su/2$, $k\le3su/4$. Set $s=X/4$, $u=sY$.

\textbf{Rows 18 and 19.}\quad Suppose $a,b,e,h\le1/4$ and $\delta\le3/8$. Rows 12 and 13 give $r<\delta$, and row 3
gives $g<\delta/2$. Taking $p=1-\max(a,h)\ge3/4$ in row 5 yields $k<8\delta/(15p)\le32\delta/45<\delta$. If
$j\le3/4$, use row 18. Otherwise $b,h<1-j$ by the height bound and $e<1-j$ by row 14, so we
use row 19. In both cases take $\delta=3Y/8$.

\paperpage{32}

\textbf{Row 20.}\quad If $d,b,e\le1/4$, $j\le1/2$ and $g\le1/8$, rows 3 and 4 with $p=d$ give $2g,3dk<\delta$. Hence
we may lower $\delta$ to $u=g+3dk/2$. Use $r\le37d/64$ and substitute $d=X/4$, $k=3dY/8$, $g=Z/8$.

\textbf{A final maximum.}\quad If $d,j\ge3/4$, $c\le3/4$ and $f\le1/4$, put $z=\max(1-d,1-j,f)\le1/4$.
Then $a,h\le1-d\le z$. With $X=4z$ rows 21--23 exclude $B$ according to which quantity attains the
maximum.

\subsection{Templates for \texttt{corner}}\label{sec:J.3}

\begin{templates}{rcl}
No. & Cube & Constraints on its points \\
\midrule
1 & $B$ & $a\le1-X$,\quad $d=X$,\quad $k\ge3X/8$ \\
2 & $B$ & $a\le1-X$,\quad $d=X$,\quad $g\ge3X/8$ \\
3 & $B$ & $a,h\le1-X$,\quad $d=X$,\quad $g=Y/2$,\quad $i\ge1-Y$ \\
4 & $B$ & $a,h\le1-3X/4$,\quad $d=3X/4$,\quad $i\ge1-27XY/32$,\quad $k=3Y/8$ \\
5 & $B$ & $a,h\le1-X$,\quad $d=X$,\quad $i\ge1-15XY/16$,\quad $k=Y/2$ \\
6 & $B$ & $a\le1/4$,\quad $d=X/4$,\quad $h\le1-X/4$,\quad $i\ge1-Y/4$,\quad $k=Y/8$ \\
7 & $B$ & $a\le1/2$,\quad $d=X/2$,\quad $h\le1-X/2$,\quad $i\ge1-3Y/8$,\quad $k=Y/4$ \\
8 & $B$ & $a=X/4$,\quad $d=Y/4$,\quad $k\ge XY/32$ \\
9 & $B$ & $a,h\le1/4$,\quad $d=Y/4$,\quad $i=1-X/4$,\quad $k\ge3XY/64$ \\
10 & $B$ & $a=X/4$,\quad $d=Y/4$,\quad $g\ge XY/32$ \\
11 & $B$ & $a,h\le1/4$,\quad $d=Y/4$,\quad $g\ge XY/32$,\quad $i=1-X/4$ \\
12 & $B$ & $a,h\le1/4$,\quad $c=1-Y$ ,\quad $d=3X/4$,\quad $i\ge1-Y$ \\
13 & $B$ & $a,h\le1/4-X/4$,\quad $c=1-Y$ ,\quad $d=3/4+X/4$,\quad $i\ge1-Y$ \\
14 & $A$ & $d\ge Y$ ,\quad $e\ge X/4$,\quad $j=1-X/4$,\quad $k=3Y/8$ \\
15 & $A$ & $d\ge Y$ ,\quad $e\ge5X/8$,\quad $j=1-X/2$,\quad $k=3Y/8$ \\
16 & $D$ & $b=1-X/4$,\quad $c\ge1-5X/64$,\quad $e,j\le X/4$,\quad $g,k\le XY/16$,\quad $i=1-XY/8$ \\
17 & $D$ & $b,h\le X/4$,\quad $c\ge1-37X/256$,\quad $e=1-X/4$,\quad $g\le X^{2}Y/32$,\quad $i=1-XY/4$, \\
 &  & $j\le1/2$,\quad $k\le3X^{2}Y/64$ \\
18 & $D$ & $b,e,h\le1/4$,\quad $c\ge1-3Y/8$,\quad $g\le3Y/16$,\quad $i=1-3Y/8$,\quad $j\le3/4$,\quad $k\le3Y/8$ \\
19 & $D$ & $b,e,h\le X/4$,\quad $c\ge1-3Y/8$,\quad $g\le3Y/16$,\quad $i=1-3Y/8$,\quad $j=1-X/4$,\quad $k\le3Y/8$ \\
20 & $D$ & $b,e\le1/4$,\quad $c\ge1-37X/256$,\quad $g=Z/8$,\quad $i=1-Z/8-9X^{2}Y/256$,\quad $j\le1/2$, \\
 &  & $k=3XY/32$ \\
21 & $B$ & $a,f,h\le X/4$,\quad $c\le3/4$,\quad $d=1-X/4$,\quad $j\ge1-X/4$ \\
22 & $B$ & $a,f,h\le X/4$,\quad $c\le3/4$,\quad $d\ge1-X/4$,\quad $j=1-X/4$ \\
23 & $B$ & $a,h\le X/4$,\quad $c\le3/4$,\quad $d,j\ge1-X/4$,\quad $f=X/4$ \\
\end{templates}\vspace{9pt}

\subsection{An upper bound depending on a face coordinate}\label{sec:J.4}

In the remaining boxes put $p_0=1-\max(a_{+},h_{+})$, where subscripts denote interval endpoints. Use
the first applicable line to choose a lower bound $M$ for $\delta/k$ when $k>0$.

\[
M=\begin{cases}
4&\max(a_+,d_+,h_+,1-i_-)\le1/4,\\
3/2&a_+,d_+\le1/2,\\
3\min(p_0,3/4)&d_+\le3/4,\\
15p_0/8&\text{otherwise.}
\end{cases}
\]

The first two lines use rows 9 and 7. For the last two, increase $d$ to $\min(1-\max(a,h),3/4)$ or
$1-\max(a,h)$ and apply row 4 or 5. When $M>0$, at a given $i$ use

\[
g\le\min(g_{+},(1-i)/2),\quad k\le\min(k_{+},(1-i)/M).
\]

These piecewise affine bounds are covered by checking each interpolation segment at its endpoints
and at $1-2g_{+}$ and $1-Mk_{+}$ if inside. This verifies the tests of $D$ in the tree of $4{,}723$ nodes, together
with ordinary single-list tests and the scalar exclusions.

\paperpage{33}

\section{Two insertions with one isolated vertex}\label{sec:K}

Use pattern 4, \texttt{AAAABBBD/006}, with $b\le c,d\le e$. Put $R=1-e$ and $L=1-l$. Applying Lemma~\hyperref[thm:3]{3}
and Lemma~\hyperref[thm:B.2]{B.2} gives

\[
a+b+d+f<1,\quad i+d,i+f,k+b,k+f<1,\quad R<P(c),\quad c+e<1+b+d.
\]

The last two bounds use $B$ and $D$ on $x01,x10$, respectively. Whenever $R+b<1$, we also have

\[
c\le d+P(R+b).\tag{K.1}\label{eq:K.1}
\]

Indeed, if $c\ge d$ then $(1+c-d)(1+e-b)<2$, and if $c<d$ the claim is immediate. The row
numbers below refer to the \texttt{double} templates.

In row 1, if $1-k\le3a/4$, shorten the segment of $A$ on $x10$ to length $d'=\min(d,1/2)$ and put
$X=a,Y=2d'$. This gives

\[
1-k\le3a/4\quad \Longrightarrow\quad L>\min(d,1/2)/4.\tag{K.2}\label{eq:K.2}
\]

\subsection{Large first cuts, before ordering the second cuts}\label{sec:K.1}

Suppose $s=1-d\le1/8$. Then $a,b,f,i\le s$. In particular $s>0$.

\textbf{If} $R\ge5s/8$\textbf{.}\quad Shorten the segment of $B$ on $x10$ to length $5s/8$. Rows 2--4 with $X=8s$ imply

\[
c>3/4,\quad 1-j>2h,\quad 1-j>1-c.
\]

For row 3 use $Y=2h$ if $h\le1/2$. A larger value could be reduced to $1/2$ along the segment from $110$
to $11h$, already a contradiction. Row 5 for $D$ forces $j>5/8$. But row 6 with $X=8s,Y=8(1-j)/3$
excludes $D$ since $c\ge j$ and $h\le(1-j)/2$.

\textbf{If} $R\le5s/8$\textbf{.}\quad We claim $1-c\ge5a/8$. Indeed $b\le s-a$, so (\hyperref[eq:K.1]{K.1}) gives

\[
c\le1-s+P(13s/8-a).
\]

On $0\le a\le s$ the function $P(13s/8-a)+5a/8$ is convex. Its endpoint values are $P(13s/8)$ and
$P(5s/8)+5s/8$, both at most $s$ for $0\le s\le1/8$.

Row 7 with $X=8a$ now gives $g<a/4$. If $1-k\ge3a/4$, row 8 with $X=8a,Y=16g$ gives
$L>g$. In the other case (\hyperref[eq:K.2]{K.2}) gives $L>1/8>g$. In $D$ move the point $kl0$ toward $d10$ until $L=g$,
leaving its first coordinate free. This violates row 9 with $X=8s,Y=4g/s$.

Thus $d<7/8$. Interchanging $y,z$ exchanges $b,d$ and $c,e$ and $g,h$, and interchanges $(i,j)$ with $(k,l)$.
The argument gives $b<7/8$ as well.

\subsection{A small second cut and the bound on the face point}\label{sec:K.2}

From now on use the same symmetry to take $c\le e$. If $c\le1/4$ then $R\le1/7$ and $b+R<2-\sqrt{2}$.
On $[0,b+R]$ we have $P'\le1$. Thus by (\hyperref[eq:K.1]{K.1}),

\[
c\le b+d+P(R)\le b+d+\frac{c}{4-3c},\qquad b+d\ge 2c/3.
\]

Hence $a\le1-5c/8$ and $R\le5c/8$. Row 10 with $X=4c$ gives $g<c/4$.

\paperpage{34}

If $1-k\le3a/4$, we can also rule out $\max(c,d,f)\le1/8$. Otherwise $b,R\le1/8$ and row 11 implies
$L<g/8$. Indeed, if $L\ge g/8$, move $kl0$ toward $d10$ in $D$ until $L=g/8$ and set $X=8g$. Now (\hyperref[eq:K.2]{K.2})
gives $d<4L<g/2\le c/8$. Row 12 with $X=4c$ excludes this, since $d\le3c/4$, $b\le c$, $f\le1/2$,
$R\le11c/16$ and $g\le3c/8$.

\subsection{A large cut at the remaining corner}\label{sec:K.3}

If $s=1-f\le1/8$, then $a,b,d,i,k\le s$ and $b+d\le s$. From $c\le e$ and $c+e<1+b+d$ we get
$c\le9/16$. Thus $b+R\le1/8+9/23<2-\sqrt{2}$, so again

\[
c\le s+c/(4-3c)\le s+16c/37.
\]

It follows that $c\le37s/21<1/4$. Applying the preceding estimates for $c\le1/4$ gives $c\le3s/2$ and
$R\le P(3s/2)\le27s/32$. Row 13 with $X=4a,Y=4c$ gives $g<ac/2$. If $L\le1/4$, row 14 with
$X=4L,Y=4c$ also gives $g<cL/2$.

Take $u=\min(L,s)$. In $D$ decrease $L$ to $u$ along the segment toward $d10$. The new first coordinate is
at most $s$ and $g\le3su/4$. Row 15 with $X=8s,Y=u/s$ excludes the resulting points. This proves
$f<7/8$.

\subsection{Templates for \texttt{double}}\label{sec:K.4}

\begin{templates}{rcl}
No. & Cube & Constraints on its points \\
\midrule
1 & $A$ & $a=X$,\quad $d=Y/2$,\quad $k\ge1-3X/4$,\quad $l\ge1-Y/8$ \\
2 & $B$ & $a,i\le X/8$,\quad $c\le3/4$,\quad $e=1-5X/64$ \\
3 & $B$ & $a,i\le X/8$,\quad $e=1-5X/64$,\quad $h=Y/2$,\quad $j\ge1-Y$ \\
4 & $B$ & $a,i\le X/8$,\quad $c=1-Y$ ,\quad $e=1-5X/64$,\quad $j\ge1-Y$ \\
5 & $D$ & $b,f,i\le X/8$,\quad $c\ge1/2$,\quad $d=1-X/8$,\quad $e\ge1-X/8$,\quad $j\le5/8$ \\
6 & $D$ & $b,f,i\le X/8$,\quad $c\ge1-3Y/8$,\quad $d=1-X/8$,\quad $h\le3Y/16$,\quad $j=1-3Y/8$ \\
7 & $B$ & $a\le X/8$,\quad $c\le1-5X/64$,\quad $g\ge X/32$ \\
8 & $B$ & $a\le X/8$,\quad $c\le1-5X/64$,\quad $g=Y/16$,\quad $k\le1-3X/32$,\quad $l\ge1-Y/16$ \\
9 & $D$ & $b,f,i\le X/8$,\quad $d=1-X/8$,\quad $e\ge1-5X/64$,\quad $g\le XY/32$,\quad $l=1-XY/32$ \\
10 & $B$ & $a\le1-5X/32$,\quad $c=X/4$,\quad $e\ge1-5X/32$,\quad $g\ge X/16$ \\
11 & $D$ & $b,d,f\le1/8$,\quad $e\ge7/8$,\quad $g\le X/8$,\quad $l=1-X/64$ \\
12 & $D$ & $b\le X/4$,\quad $c=X/4$,\quad $d\le3X/16$,\quad $e\ge1-11X/64$,\quad $f\le1/2$,\quad $g\le3X/32$ \\
13 & $B$ & $a=X/4$,\quad $c=Y/4$,\quad $g\ge XY/32$ \\
14 & $B$ & $a,k\le1/4$,\quad $c=Y/4$,\quad $g\ge XY/32$,\quad $l=1-X/4$ \\
15 & $D$ & $b,d,i,k\le X/8$,\quad $c\le3X/16$,\quad $e\ge1-27X/256$,\quad $f=1-X/8$,\quad $g\le3X^{2}Y/256$, \\
 &  & $l=1-XY/8$ \\
\end{templates}\vspace{9pt}

\subsection{The two trees}\label{sec:K.5}

Split into $1-k\ge3a/4$ and $1-k\le3a/4$, retaining equality twice. Use the initial bounds, $c\le e$,
the three endpoint exclusions, the bound for $g$ at $c\le1/4$ and, on the second branch, (\hyperref[eq:K.2]{K.2}) and the
exclusion of $\max(c,d,f)\le1/8$.

Paired leaves compare $L$ with $\rho g$ for $\rho=1,2,1/2$. For $L\ge\rho g$, decrease $L$ to $\rho g$ in $D$ as above with
free first coordinate. For $L\le\rho g$, retain $l\ge1-\rho g$ in $B$. On the first branch with $k_{-}\ge1/4$ one
may also use $k$ as a parameter and impose $a\le4(1-k)/3$ throughout its interval. Both sides must
be excluded. Together the trees have $4{,}930$ verified nodes.

\paperpage{35}

\section{Two three-vertex lists without insertions}\label{sec:L}

Use pattern 5, \texttt{AAABDBDB/000}. Write

\[
x=1-a,\quad s=1-b,\quad p=1-f,\quad q=1-k.
\]

The opposite-edge inequalities for $A$ on $x01,x10$ and $B$ on $01z,10z$ give

\[
c<P(s),\quad (1+p)(2-e)<2.\tag{L.1}\label{eq:L.1}
\]

The symmetry $(X,Y,Z)\mapsto(1-Z,1-Y,1-X)$ interchanges $A,B$ and preserves the tables with
the substitutions

\[
a\leftrightarrow1-g,\quad b\leftrightarrow1-e,\quad c\leftrightarrow1-f,\quad d\leftrightarrow1-d,\quad h\leftrightarrow1-k,\quad i\leftrightarrow1-j.
\]

Rows 1--20 are on page 36 and rows 21--40 on page 37. A change along a segment in one cube is
used only to test that cube.

\subsection{Excluding \texorpdfstring{$f+g\le1$}{f+g <= 1}}\label{sec:L.1}

Assume $f+g\le1$. Rows 1 and 2 imply $s,1-h<3f/8$. Row 3 with $X=s,Y=g$ gives $d>s$.
Row 4 with $X=s$ and its reflected form imply, without the current assumption,

\[
a+b\ge1\Longrightarrow d<3s/8,\quad g+e\le1\Longrightarrow1-d<3e/8.\tag{L.2}\label{eq:L.2}
\]

Thus $a<s$. If $e\ge1/2$, row 5 gives $j<s$. Indeed, given $j\ge s$, move $j1k$ toward $010$ in $A$ to
make its first coordinate $s$, with the last coordinate free. Take $X=8s/3$. If $e\le1/2$, then by (\hyperref[eq:L.1]{L.1}),
$f>1-e\ge1/2$, so $g\le1-f<e\le1/2$. The second implication of (\hyperref[eq:L.2]{L.2}) holds. Row 6 with
$X=8s/3,Y=e$ gives $j<s$ here as well.

Rows 7 and 8 with $Y=f,X=8s/(3f)$ give $k>5/8$ and $k>1-f$. Moreover

\[
c<P(s)\le3f/13<f/4.
\]

Thus $a,j\le3f/8$, $h\ge1-3f/8$. For $f\le1/2$ use $k\ge1-f$ in row 9, and for $f\ge1/2$ use
$k\ge5/8$ in row 10. Both exclude $D$.

By symmetry $a+c\ge1$ is excluded too. Interchange the two three-vertex lists if needed so $f\le1-c$.
From now on we have

\[
c<x,\quad c\le p<g.\tag{L.3}\label{eq:L.3}
\]

\subsection{The lower endpoint range of \texorpdfstring{$f$}{f}}\label{sec:L.2}

Assume $f\le1/4$. Then (\hyperref[eq:L.1]{L.1}) implies $e\ge3/4$.

\textbf{When} $b\le1/2$\textbf{.}\quad Rows 11 and 12 with $X=4f$ give $1-g,q<3f/4$. If either were larger, move
the corresponding point in $B$ toward $111$ to attain equality. Row 13 with $Y=a,X=4q$ gives
$j<x$. In $D$, move $c10$ toward $110$ to reach first coordinate $\min(x,p)$ and move $j1k$ toward $11g$
to reach first coordinate $x$. The latter point still has last coordinate at least $1-3f/4$. When $a\ge f$
write $a=f+(1-f)Y$ and use row 14. When $a\le f$ write $a=fY$ and use row 15. In both cases
$X=4f$.

\textbf{When} $b\ge1/2$\textbf{.}\quad If $j\ge s$, set $X=j,Y=k$ in row 16, using $b=1-s\ge1-j$. This proves $j<s$
for any $b$ when $e\ge3/4$. With the reflected statement we obtain

\[
e\ge3/4\Longrightarrow j<s,\quad b\le1/4\Longrightarrow i>1-e.\tag{L.4}\label{eq:L.4}
\]

\paperpage{36}

Row 17 with $X=4f,Y=2s$ gives $q<1/2$. Row 18 gives $f>sq$, for otherwise move $10f$ toward
$101$ in $B$ to height $sq$ and set $X=2q,Y=2s$. If $a\ge b$, row 19 gives $j<x$, and (\hyperref[eq:L.2]{L.2}) together with
row 20 gives $g>1-3f/4$.

Put $t=\min(x,s)$. Then $j\le t$ and $tq\le f\le1/4$. To apply rows 21 and 22 put $X=2q$, $Y=2t$
and write $f=(1-Z)tq+Z/4$. When $a\le b$ we have $t=s$, $c<P(s)\le2t/3<11t/16$ and
$g\ge1-f$. Row 21 excludes $D$. When $a\ge b$ we have $a=1-t$, $c\le t$ and $g\ge1-3f/4$. Row 22
excludes $D$. This finishes $f\le1/4$.

\subsection{Templates for \texttt{pair}, rows 1--20}\label{sec:L.3}

\begin{templates}{rcl}
No. & Cube & Constraints on its points \\
\midrule
1 & $B$ & $b\le1-3X/8$,\quad $f=X$,\quad $g\le1-X$ \\
2 & $B$ & $f=X$,\quad $g\le1-X$,\quad $h\le1-3X/8$ \\
3 & $B$ & $b=1-X$,\quad $d\le X$,\quad $f\le1-Y$ ,\quad $g\le Y$ \\
4 & $A$ & $a\ge X$,\quad $b=1-X$,\quad $d\ge3X/8$ \\
5 & $A$ & $b\ge1-3X/8$,\quad $e\ge1/2$,\quad $j=3X/8$,\quad $k=Y$ \\
6 & $A$ & $b\ge1-3X/8$,\quad $d\ge1-3Y/8$,\quad $e\ge Y$ ,\quad $j\ge3X/8$ \\
7 & $B$ & $b=1-3XY/8$,\quad $f=Y$ ,\quad $g\le1-Y$ ,\quad $j\le3XY/8$,\quad $k\le5/8$ \\
8 & $B$ & $b=1-3XY/8$,\quad $f=Y$ ,\quad $g,k\le1-Y$ ,\quad $j\le3XY/8$ \\
9 & $D$ & $a,j\le3Y/16$,\quad $c\le Y/8$,\quad $f=Y/2$,\quad $h\ge1-3Y/16$,\quad $k=1-Y/2+XY/2$ \\
10 & $D$ & $a,j\le3/16+3Y/16$,\quad $c\le1/8+Y/8$,\quad $f=1/2+Y/2$,\quad $h\ge13/16-3Y/16$, \\
 &  & $k=5/8+3X/8$ \\
11 & $B$ & $b\le1/2$,\quad $f=X/4$,\quad $g=1-3X/16$ \\
12 & $B$ & $b\le1/2$,\quad $f=X/4$,\quad $k=1-3X/16$ \\
13 & $A$ & $a=Y$ ,\quad $e\ge3/4$,\quad $j\ge1-Y$ ,\quad $k=1-X/4$ \\
14 & $D$ & $a=X/4+Y-XY/4$,\quad $c=j=1-X/4-Y+XY/4$,\quad $f=X/4$,\quad $g,k\ge1-3X/16$ \\
15 & $D$ & $a=XY/4$,\quad $c=1-X/4$,\quad $f=X/4$,\quad $g,k\ge1-3X/16$,\quad $j=1-XY/4$ \\
16 & $A$ & $b\ge1-X$,\quad $e\ge3/4$,\quad $j=X$,\quad $k=Y$ \\
17 & $B$ & $b=1-Y/2$,\quad $f=X/4$,\quad $j\le Y/2$,\quad $k\le1/2$ \\
18 & $B$ & $b=1-Y/2$,\quad $f=XY/4$,\quad $j\le Y/2$,\quad $k=1-X/2$ \\
19 & $A$ & $a=1/2+Y/2$,\quad $b\ge1/2$,\quad $e\ge3/4$,\quad $j\ge1/2-Y/2$,\quad $k=1-X/2$ \\
20 & $B$ & $b=1-Y/2$,\quad $d\le3Y/16$,\quad $f=X/4$,\quad $g\le1-3X/16$,\quad $j\le Y/2$ \\
\end{templates}\vspace{9pt}

\subsection{The upper endpoint range of \texorpdfstring{$f$}{f}}\label{sec:L.4}

Suppose $p\le1/4$. Since $c$ is interior and $c\le p$, we have $p>0$. From $c\le p<g$, row 23
gives $x<3p/4$ by taking $X=4p,Y=c/p$. Now $c\le x$, so row 24 with $Y=4x/(3p)$ gives
$1-h<3p/8$. Hence $x\le3/16$ and $h\ge29/32$. Rows 25--27 force $j<x$ when $b\ge1/4$, when
$e\ge1/2$, or when $e\le1/2$ and $i\ge1-e$, respectively. These alternatives exhaust the possibilities
by (\hyperref[eq:L.4]{L.4}).

Use $X=4p,Y=4x/(3p)$ in row 28. As $c,j\le x$ it gives $k<p$. But row 29 gives $k>p$ when
$b\le1/4$. When $b\ge1/4$, we have $a+b\ge1$ since $x\le3/16$. Apply (\hyperref[eq:L.2]{L.2}) and row 30 with $Y=s$ to
obtain the same contradiction.

\paperpage{37}

\subsection{The middle range}\label{sec:L.5}

It remains to treat $1/4\le p\le3/4$. In this range $e\ge2/5$ by (\hyperref[eq:L.1]{L.1}).

\textbf{When} $a\ge7/8$\textbf{.}\quad Row 31 gives $j<x$. For $p\le1/2$, use $x\le p/2$ in row 32. For $p\ge1/2$, use
$x\le p/4$ in row 33. In both cases $c,j\le x$ and the conclusion for $D$ is $k<p$. If $b\le3/4$, row 34
with $j\le p/2$ gives $k>p$. Otherwise row 35 with $X=4s,Y=4x$ gives $d<xs/2\le s/16$, and
row 36 also gives $k>p$.

\textbf{When} $a\le7/8$ \textbf{and} $b\ge7/8$\textbf{.}\quad Row 37 gives $j<s$ by the segment argument of row 5. Thus
$c,j\le1/8$. In $D$ we may increase $a$ toward one along the segment to $100$. Row 38, testing $a=1/8$,
excludes $a\le1/8$. Row 39, testing $a=7/8$, excludes $k\ge p/2$. But now $a+b\ge1$, giving $d\le3s/8$
by (\hyperref[eq:L.2]{L.2}). Row 40 forces $k>p/2$.

\subsection{Templates for \texttt{pair}, rows 21--40}\label{sec:L.6}

\begin{templates}{rcl}
No. & Cube & Constraints on its points \\
\midrule
21 & $D$ & $a\le1-Y/2$,\quad $c\le11Y/32$,\quad $f=Z/4+XY/4-XYZ/4$, \\
 &  & $g\ge1-Z/4-XY/4+XYZ/4$,\quad $j\le Y/2$,\quad $k=1-X/2$ \\
22 & $D$ & $a=1-Y/2$,\quad $c,j\le Y/2$,\quad $f=Z/4+XY/4-XYZ/4$, \\
 &  & $g\ge1-3Z/16-3XY/16+3XYZ/16$,\quad $k=1-X/2$ \\
23 & $D$ & $a\le1-3X/16$,\quad $c=XY/4$,\quad $f=1-X/4$,\quad $g\ge X/4$ \\
24 & $D$ & $a=1-3XY/16$,\quad $c\le3XY/16$,\quad $f=1-X/4$,\quad $g\ge X/4$,\quad $h\le1-3X/32$ \\
25 & $A$ & $a=1-3X/16$,\quad $b\ge1/4$,\quad $h\ge29/32$,\quad $j\ge3X/16$ \\
26 & $A$ & $a=1-3X/16$,\quad $e\ge1/2$,\quad $h\ge29/32$,\quad $j\ge3X/16$ \\
27 & $A$ & $a=1-3X/16$,\quad $e\ge Y/2$,\quad $h\ge29/32$,\quad $i\ge1-Y/2$,\quad $j\ge3X/16$ \\
28 & $D$ & $a=1-3XY/16$,\quad $c,j\le3XY/16$,\quad $f=1-X/4$,\quad $g,k\ge X/4$ \\
29 & $B$ & $b\le1/4$,\quad $f=1-X/4$,\quad $j\le3X/16$,\quad $k\le X/4$ \\
30 & $B$ & $b=1-Y$ ,\quad $d\le3Y/8$,\quad $f=1-X/4$,\quad $j\le3X/16$,\quad $k\le X/4$ \\
31 & $A$ & $a=1-X/8$,\quad $e\ge3/8$,\quad $j\ge X/8$ \\
32 & $D$ & $a=1-Y/8-XY/8$,\quad $c,j\le Y/8+XY/8$,\quad $f=3/4-X/4$,\quad $g,k\ge1/4+X/4$ \\
33 & $D$ & $a=1-Y/8-XY/16$,\quad $c,j\le Y/8+XY/16$,\quad $f=1/2-X/4$,\quad $g,k\ge1/2+X/4$ \\
34 & $B$ & $b\le3/4$,\quad $f=3/4-X/2$,\quad $j=Y/8+XY/4$,\quad $k\le1/4+X/2$ \\
35 & $A$ & $a=1-Y/4$,\quad $b=1-X/4$,\quad $d\ge XY/32$ \\
36 & $B$ & $b=1-Y/4$,\quad $d\le Y/64$,\quad $f=3/4-X/2$,\quad $j\le1/8$,\quad $k\le1/4+X/2$ \\
37 & $A$ & $b\ge1-X/8$,\quad $e\ge3/8$,\quad $j=X/8$,\quad $k=Y$ \\
38 & $D$ & $a=1/8$,\quad $c,j\le1/8$,\quad $f=3/4-X/2$,\quad $g\ge1/4+X/2$ \\
39 & $D$ & $a=7/8$,\quad $c,j\le1/8$,\quad $f=3/4-X/2$,\quad $g\ge1/4+X/2$,\quad $k\ge1/8+X/4$ \\
40 & $B$ & $b=1-Y/8$,\quad $d\le3Y/64$,\quad $f=3/4-X/2$,\quad $j\le Y/8$,\quad $k\le1/8+X/4$ \\
\end{templates}\vspace{9pt}

\textbf{The remaining box.}\quad Use $a,b\le7/8$, $1/4\le f\le3/4$, and all of (\hyperref[eq:L.1]{L.1}), (\hyperref[eq:L.2]{L.2}), (\hyperref[eq:L.3]{L.3}) and (\hyperref[eq:L.4]{L.4}). The
residual tree of $5{,}871$ nodes uses only scalar implications and ordinary single-list tests.

\paperpage{38}

\section{Two three-vertex lists with an insertion}\label{sec:M}

For pattern 6, \texttt{AAABDBDB/002}, rename the twelve letters in order as $a,b,u,c,d,e,f,g,j,k,l,m$. The
order is now $b\le u$. The three lists become

\[
A\quad 000,001,010,a00,b01,c10,0d1,01e,j1k,lm1
\]

\[
B\quad 011,101,111,u01,0d1,01e,10f,11g,j1k,lm1
\]

\[
D\quad 100,110,a00,b01,u01,c10,10f,11g,j1k,lm1.
\]

Put $s=1-u$, $\delta=1-b$. The opposite-edge bounds give

\[
c<\frac{1-b}{1+b},\qquad u<c+P(b).\tag{M.1}\label{eq:M.1}
\]

For the second use $[b,u]$ and $[c,1]$ in $D$. We reuse certain single-list templates of Appendix~\hyperref[sec:L]{L}, with
$u$ in place of $b$ for $B$. In those rows the point $h0i$ is unrestricted. Fill it with $000$ in $A$ or $101$ in $B$.
When using symmetry we transform only the list under consideration.

\subsection{Consequences of the insertion}\label{sec:M.1}

Since $b+c\le1$, \textnormal{insert} 1 with $X=b,c=(1-b)Y$ gives $g<5/16$. If $a+c\ge1$, the reflected
forms of \textnormal{pair} 1 and \textnormal{pair} 3 give $e<3(1-c)/8$ and $d+e<1$. In particular $g+e<1$, so the reflected
form of \textnormal{pair} 4 gives $1-d<3e/8$, a contradiction. Thus $a+c<1$. In $D$, increase $a$ to $1-c$ along
the segment toward $100$. Row 2 of the present table strengthens the bound to $g<1/8$.

If $f+g\ge1$, make the same change to $a$ and take $g=X/8$, $c=Y$. Rows 3 and 4 cover the two
halves of $0\le b\le1-c$, a contradiction. Thus $f+g<1$. Now \textnormal{pair} 1 and \textnormal{pair} 3 give $s<3f/8$ and
$d>s$.

\subsection{Large values on the two opposite edges}\label{sec:M.2}

If $c\ge3/4$, put $v=1-c$. We have $a\le v$, $b\le P(v)\le4v/7$ and

\[
s\ge v-P(b)\ge v-4v/13>5v/8,\quad u>5/8.
\]

With $X=4v$, row 5 gives $m<v/2$. If $e\le7/8$ we have $g+e\le1$, giving $d\ge5/8$ by the reflected
form of \textnormal{pair} 4. If $e\ge7/8$ use $d>5v/8$. Rows 6 and 7 give $l<1/2$ in the two cases. Then row 8
with $Y=8g$ excludes $B$.

If $b\ge3/4$, then (\hyperref[eq:M.1]{M.1}) gives $s>3b\delta/[(1+b)(2-b)]\ge\delta$ since $(1+b)(2-b)\le9/4$. This
contradicts $b\le u$.

\subsection{Templates for \texttt{insert}}\label{sec:M.3}

\begin{templates}{rcl}
No. & Cube & Constraints on its points \\
\midrule
1 & $D$ & $b=X$,\quad $c=Y-XY$ ,\quad $g\ge5/16$ \\
2 & $D$ & $a=1-Y+XY$ ,\quad $b=X$,\quad $c=Y-XY$ ,\quad $g\ge1/8$ \\
3 & $D$ & $a=1-Y$ ,\quad $b\le1/2-Y/2$,\quad $c=Y$ ,\quad $f\ge1-X/8$,\quad $g=X/8$ \\
4 & $D$ & $a=1-Y$ ,\quad $b\in[1/2-Y/2,1-Y]$,\quad $c=Y$ ,\quad $f\ge1-X/8$,\quad $g=X/8$ \\
5 & $D$ & $a\le X/4$,\quad $b\le5X/32$,\quad $c=1-X/4$,\quad $m\ge X/8$,\quad $u\ge5/8$ \\
6 & $A$ & $c=1-X/4$,\quad $d\ge5/8$,\quad $l\ge1/2$,\quad $m\le X/8$ \\
7 & $A$ & $c=1-X/4$,\quad $d\ge5X/32$,\quad $e\ge7/8$,\quad $l\ge1/2$,\quad $m\le X/8$ \\
8 & $B$ & $f\le1-Y/8$,\quad $g\le Y/8$,\quad $l\le1/2$,\quad $m\le X/8$,\quad $u\le1-5X/32$ \\
\end{templates}\vspace{9pt}

The tree of $3{,}829$ nodes uses $b,c\le3/4$, $g\le1/8$, $b\le u$, (\hyperref[eq:M.1]{M.1}), $(2-e)(2-f)<2$ from $B$, and
the bounds $a+c<1,f+g<1,d>s,s<3f/8$. Ordinary single-list tests suffice at all nonscalar
leaves.

\paperpage{39}

\section{Two adjacent vertices in the middle list}\label{sec:N}

For pattern 7, \texttt{AAABDDDB/002}, the order is $b\le c$. Write $x=1-d$, $v=1-j$. Reflection of the
first coordinate exchanges $A,D$ and complements each of $a,d$, so arrange $a\ge x$. The opposite-edge
inequalities for $A,D$ give

\[
b\le\frac{x}{2-x},\qquad c\ge\frac{2x}{1+x}.\tag{N.1}\label{eq:N.1}
\]

Rows 1 and 2 of the \texttt{adjacent} templates applied to $A$ give $g,l<3x/8$. We use $v$ to transfer further
restrictions from $A$ and $D$ to $B$.

\subsection{The range \texorpdfstring{$x\le1/4$}{x <= 1/4}}\label{sec:N.1}

Here $b\le5x/8$ and $c\ge3x/2$ by (\hyperref[eq:N.1]{N.1}). If $v\ge x$, move $i0j$ toward $b01$ in $B$ until $v=x$. The new
first coordinate is unrestricted, so row 3 excludes the resulting list. Hence $v<x$, and we can write
$v=xy$ with $0\le y\le1$. Use $X=4x$.

\itemline \textbullet{} If $i\ge x$, row 4 gives $2g<v$. Indeed the contrary enters this row with $Y=4v$, so $g\ge Y/8$ and
$j\ge1-Y/4$. Then row 5 with $Y=y$ excludes $B$ using $g\le v/2$ and $l\le3x/8$.

\itemline \textbullet{} If $i\le x$, rows 6 and 7 with $Y=y$ give $1-c<v$ and $h<v$ for $D$. These bounds and
$g,l\le3x/8$ put $B$ in row 8 with the same $Y$.

This completes all small $x$, including the limiting case $x=0$ which already contradicts $g<3x/8$.

\subsection{The range \texorpdfstring{$x\ge3/4$}{x >= 3/4}}\label{sec:N.2}

Put $p=d\le1/4$. By (\hyperref[eq:N.1]{N.1}) we have $c\ge1-5p/8$ and $b\le1-3p/2$. If $b\ge p$, row 9 with $X=4p$
implies $e<p/2$. In the other case keep $b\le p$.

Put $w=\min(v,3/8)$. For $v\le3/8$ take $X=4x-3,Y=8v/3$. If $i\ge x/2$, row 10 forces $g<v$.
If $i\le x/2$, row 11 forces $h<v$. When $v\ge3/8$ we already have $g\le w$. In all cases $v\ge w$, and
either $g\le w$ or both $h\le w$ and $g\le3/8$.

Use $X=4p$ and $Y=8w/3$ in rows 12--15. For $b\ge p$ the two possibilities just obtained are excluded
by rows 12 and 13 since $e<p/2$. For $b\le p$ they are excluded by rows 14 and 15 without using a
bound on $e$.

\subsection{The middle range}\label{sec:N.3}

Use $x=1/4+X/4$ in rows 16--19 and $x=1/2+X/4$ in rows 20--23. Put $u=x-3/32$ on the first
interval and $u=x-5/32$ on the second. Interpolation between the endpoints of (\hyperref[eq:N.1]{N.1}) is justified by
convexity for the upper bound on $b$ and concavity for the lower bound on $c$.

For $v\le3/8$ use $Y=8v/3$. In either group the first row gives $g<v$ when $i\ge u$, and the second
gives $h<3v/2$ when $i\le u$. Again put $w=\min(v,3/8)$. For $B$ keep $l\le3x/8$ and $v\ge w$, and
set $Y=8w/3$. The third row excludes $g\le w$, which in particular treats all $v\ge3/8$. The fourth
excludes $i\le u$, $h\le3w/2$, $g\le3x/8$ together. This exhausts the range and completes the exclusion
without a position tree.

\paperpage{40}

\subsection{Templates for \texttt{adjacent}}\label{sec:N.4}

\begin{templates}{rcl}
No. & Cube & Constraints on its points \\
\midrule
1 & $A$ & $a\ge X$,\quad $d=1-X$,\quad $g\ge3X/8$ \\
2 & $A$ & $a\ge X$,\quad $d=1-X$,\quad $l\ge3X/8$ \\
3 & $B$ & $b\le5X/32$,\quad $c\ge3X/8$,\quad $g,l\le3X/32$,\quad $j=1-X/4$ \\
4 & $A$ & $a,i\ge X/4$,\quad $d=1-X/4$,\quad $g\ge Y/8$,\quad $j\ge1-Y/4$ \\
5 & $B$ & $b\le5X/32$,\quad $c\ge3X/8$,\quad $g\le XY/8$,\quad $i\ge X/4$,\quad $j=1-XY/4$,\quad $l\le3X/32$ \\
6 & $D$ & $c\le1-XY/4$,\quad $d=1-X/4$,\quad $i\le X/4$,\quad $j\ge1-XY/4$ \\
7 & $D$ & $d=1-X/4$,\quad $h\ge XY/4$,\quad $i\le X/4$,\quad $j\ge1-XY/4$ \\
8 & $B$ & $b\le5X/32$,\quad $c\ge1-XY/4$,\quad $g,l\le3X/32$,\quad $h\le XY/4$,\quad $i\le X/4$,\quad $j=1-XY/4$ \\
9 & $A$ & $a\ge1-X/4$,\quad $b\ge X/4$,\quad $d=X/4$,\quad $e\ge X/8$ \\
10 & $A$ & $a\ge3/4+X/4$,\quad $d=1/4-X/4$,\quad $g\ge3Y/8$,\quad $i\ge3/8+X/8$,\quad $j\ge1-3Y/8$ \\
11 & $D$ & $a\ge3/4+X/4$,\quad $d=1/4-X/4$,\quad $h\ge3Y/8$,\quad $i\le3/8+X/8$,\quad $j\ge1-3Y/8$ \\
12 & $B$ & $b\le1-3X/8$,\quad $c\ge1-5X/32$,\quad $e\le X/8$,\quad $g\le3Y/8$,\quad $j\le1-3Y/8$ \\
13 & $B$ & $b\le1-3X/8$,\quad $c\ge1-5X/32$,\quad $e\le X/8$,\quad $g\le3/8$,\quad $h\le3Y/8$,\quad $j\le1-3Y/8$ \\
14 & $B$ & $b\le X/4$,\quad $c\ge1-5X/32$,\quad $g\le3Y/8$,\quad $j\le1-3Y/8$ \\
15 & $B$ & $b\le X/4$,\quad $c\ge1-5X/32$,\quad $g\le3/8$,\quad $h\le3Y/8$,\quad $j\le1-3Y/8$ \\
16 & $A$ & $a\ge1/4+X/4$,\quad $d=3/4-X/4$,\quad $g\ge3Y/8$,\quad $i\ge5/32+X/4$,\quad $j\ge1-3Y/8$ \\
17 & $D$ & $a\ge1/4+X/4$,\quad $d=3/4-X/4$,\quad $h\ge9Y/16$,\quad $i\le5/32+X/4$,\quad $j\ge1-3Y/8$ \\
18 & $B$ & $b\le1/7+4X/21$,\quad $c\ge2/5+4X/15$,\quad $g\le3Y/8$,\quad $j\le1-3Y/8$,\quad $l\le3/32+3X/32$ \\
19 & $B$ & $b\le1/7+4X/21$,\quad $c\ge2/5+4X/15$,\quad $g,l\le3/32+3X/32$,\quad $h\le9Y/16$, \\
 &  & $i\le5/32+X/4$,\quad $j\le1-3Y/8$ \\
20 & $A$ & $a\ge1/2+X/4$,\quad $d=1/2-X/4$,\quad $g\ge3Y/8$,\quad $i\ge11/32+X/4$,\quad $j\ge1-3Y/8$ \\
21 & $D$ & $a\ge1/2+X/4$,\quad $d=1/2-X/4$,\quad $h\ge9Y/16$,\quad $i\le11/32+X/4$,\quad $j\ge1-3Y/8$ \\
22 & $B$ & $b\le1/3+4X/15$,\quad $c\ge2/3+4X/21$,\quad $g\le3Y/8$,\quad $j\le1-3Y/8$,\quad $l\le3/16+3X/32$ \\
23 & $B$ & $b\le1/3+4X/15$,\quad $c\ge2/3+4X/21$,\quad $g,l\le3/16+3X/32$,\quad $h\le9Y/16$, \\
 &  & $i\le11/32+X/4$,\quad $j\le1-3Y/8$ \\
\end{templates}\vspace{9pt}

\textbf{Checking the interpolation.}\quad At the three endpoints of the two middle intervals the exact bounds
of (\hyperref[eq:N.1]{N.1}) are

\begin{grid}{lrrr}
$x$ & $1/4$ & $1/2$ & $3/4$ \\
\midrule
$x/(2-x)$ & $1/7$ & $1/3$ & $3/5$ \\
$2x/(1+x)$ & $2/5$ & $2/3$ & $6/7$ \\
\end{grid}

For example on the first interval the two interpolants are $1/7+4X/21$ and $2/5+4X/15$. Their
errors enlarge the admissible intervals in the required directions. To see the role of the other variable,
in row 19 take $Y=8w/3$. Then $j\le1-3Y/8$ and $h\le9Y/16$ express $v\ge w$ and $h\le3w/2$ with
the \textit{same} $w$. Interpolating the two restrictions together preserves the relation needed as $w$ tends to
zero.

\paperpage{41}

\section{Two diagonally opposite vertices of a face in the middle list}\label{sec:O}

For pattern 8, \texttt{AAABDBDD/000}, the symmetry $(X,Y,Z)\mapsto(1-X,1-Y,Z)$ exchanges $A,D$ and
sends $a,c$ to $1-c,1-a$. Arrange $a+c\ge1$ and put $u=1-a$, $x=1-c$, $v=1-j$. Thus $u\le c$,
$a\ge x$. Opposite edges in $A,D,B$ respectively give

\[
b\le P(x),\quad u\le P(d),\quad 1-h\le P(g)\le g.
\]

\subsection{Coupling two directions in the first list}\label{sec:O.1}

Rows 1 and 2 give $g,l<3x/8$, so $1-h\le P(3/8)=3/13$ and $h\ge3/4$. Row 3 with $X= 1-i,Y=j$ forces $i>1-d$. Row 4 with $X=c$, $u=cY$ and $l\le3(1-c)/8$ gives $k>u$. Now
$c,k\ge u$ together with $l\le3/8$ allows rows 5 and 6 with $X=u$. We obtain

\[
b<3u/4,\quad g<u/4.
\]

In particular $b\le3/8$, since when $u\ge1/2$ we have $x\le1/2$ and $b\le P(x)\le1/3$. Also
$g\le\min(u/4,3(1-u)/8)\le3/20<5/32$.

\subsection{Splitting at the midpoint of the cut}\label{sec:O.2}

If $d\le1/2$, then $u\le P(d)\le2d/3$ and $i\ge1/2$. In row 7 take $X=2u,Y=v$. It follows that
$g<3uv/4\le dv/2$. Hence $g,1-h\le dv/2$, $b\le3d/4$, $i\ge1-d$, $j=1-v$ and $l\le3/8$. Row 8
with $X=2d,Y=v$ excludes $B$. Both $uv$ and $dv$ are affine in each variable separately, retaining the
product bound when both factors become small.

If $d\ge1/2$ and $v\le1/4$, use row 9 with $X=x,Y=4v$ and $h,j\ge3/4$ to get $i>x$. Row 10 then
forces $2g<v$. Otherwise move $01g$ toward $010$ in $A$ to attain $g=v/2$, with $a,i\ge x$. Finally use
$X=2d-1$ in rows 11 and 12. Both retain $b,l\le3/8$, $i\ge1-d$, $j=1-v$. Row 11 excludes
$v\le1/4$ with $g,1-h\le v/2$, and row 12 excludes $v\ge1/4$ with $g,1-h\le5/32$. This completes
the case.

\subsection{Templates for \texttt{diagonal}}\label{sec:O.3}

\begin{templates}{rcl}
No. & Cube & Constraints on its points \\
\midrule
1 & $A$ & $a\ge X$,\quad $c=1-X$,\quad $g\ge3X/8$ \\
2 & $A$ & $a\ge X$,\quad $c=1-X$,\quad $l\ge3X/8$ \\
3 & $D$ & $d\le X$,\quad $h\ge3/4$,\quad $i=1-X$,\quad $j=Y$ \\
4 & $D$ & $a=1-XY$ ,\quad $c=X$,\quad $h\ge3/4$,\quad $k\le XY$ ,\quad $l\le3/8-3X/8$ \\
5 & $A$ & $a=1-X$,\quad $b\ge3X/4$,\quad $c,k\ge X$,\quad $l\le3/8$ \\
6 & $A$ & $a=1-X$,\quad $c,k\ge X$,\quad $g\ge X/4$,\quad $l\le3/8$ \\
7 & $A$ & $a=1-X/2$,\quad $c\ge X/2$,\quad $g\ge3XY/8$,\quad $i\ge1/2$,\quad $j\ge1-Y$ ,\quad $l\le3/8$ \\
8 & $B$ & $b\le3X/8$,\quad $d=X/2$,\quad $g\le XY/4$,\quad $h\ge1-XY/4$,\quad $i\ge1-X/2$,\quad $j=1-Y$ , \\
 &  & $l\le3/8$ \\
9 & $D$ & $c=1-X$,\quad $h\ge3/4$,\quad $i\le X$,\quad $j=1-Y/4$ \\
10 & $A$ & $a,i\ge X$,\quad $c=1-X$,\quad $g=Y/8$,\quad $j\ge1-Y/4$ \\
11 & $B$ & $b,l\le3/8$,\quad $d=1/2+X/2$,\quad $g\le Y/8$,\quad $h\ge1-Y/8$,\quad $i\ge1/2-X/2$,\quad $j=1-Y/4$ \\
12 & $B$ & $b,l\le3/8$,\quad $d=1/2+X/2$,\quad $g\le5/32$,\quad $h\ge27/32$,\quad $i\ge1/2-X/2$,\quad $j=3/4-3Y/4$ \\
\end{templates}\vspace{9pt}

\paperpage{42}

\section{Four reductions to six points}\label{sec:P}

In the next four patterns the opposite-edge bounds force six points of one cube into a family of width
at least one. The points can include a midpoint or a point chosen inside an inserted segment. We give
the points in the exact order used in the 21 tests of the group \texttt{six}. All coordinates other than those
indicated explicitly are fixed. None of these patterns needs a position tree.

\begin{diagram}{98}%
\put(102.11,88.27){\makebox[0pt][l]{\textbf{Pattern 9}}}%
\put(37.15,69.98){\makebox[0pt][l]{$x00$}}%
\put(0,0){\vectorpath{q 0 0 0 rg 57.79 72.55 m 57.79 73.04 57.39 73.44 56.89 73.44 c 56.4 73.44 56 73.04 56 72.55 c 56 72.05 56.4 71.65 56.89 71.65 c 57.39 71.65 57.79 72.05 57.79 72.55 c f Q}}%
\put(0,0){\vectorpath{q 0 0 0 rg 179.68 72.55 m 179.68 73.04 179.28 73.44 178.78 73.44 c 178.29 73.44 177.89 73.04 177.89 72.55 c 177.89 72.05 178.29 71.65 178.78 71.65 c 179.28 71.65 179.68 72.05 179.68 72.55 c f Q}}%
\put(37.15,50.42){\makebox[0pt][l]{$x01$}}%
\put(0,0){\vectorpath{q 0 0 0 rg 57.79 52.99 m 57.79 53.48 57.39 53.88 56.89 53.88 c 56.4 53.88 56 53.48 56 52.99 c 56 52.49 56.4 52.09 56.89 52.09 c 57.39 52.09 57.79 52.49 57.79 52.99 c f Q}}%
\put(0,0){\vectorpath{q 0 0 0 rg 179.68 52.99 m 179.68 53.48 179.28 53.88 178.78 53.88 c 178.29 53.88 177.89 53.48 177.89 52.99 c 177.89 52.49 178.29 52.09 178.78 52.09 c 179.28 52.09 179.68 52.49 179.68 52.99 c f Q}}%
\put(37.15,30.86){\makebox[0pt][l]{$x10$}}%
\put(0,0){\vectorpath{q 0 0 0 rg 57.79 33.43 m 57.79 33.92 57.39 34.32 56.89 34.32 c 56.4 34.32 56 33.92 56 33.43 c 56 32.93 56.4 32.53 56.89 32.53 c 57.39 32.53 57.79 32.93 57.79 33.43 c f Q}}%
\put(0,0){\vectorpath{q 0 0 0 rg 179.68 33.43 m 179.68 33.92 179.28 34.32 178.78 34.32 c 178.29 34.32 177.89 33.92 177.89 33.43 c 177.89 32.93 178.29 32.53 178.78 32.53 c 179.28 32.53 179.68 32.93 179.68 33.43 c f Q}}%
\put(37.15,11.3){\makebox[0pt][l]{$x11$}}%
\put(0,0){\vectorpath{q 0 0 0 rg 57.79 13.87 m 57.79 14.36 57.39 14.76 56.89 14.76 c 56.4 14.76 56 14.36 56 13.87 c 56 13.37 56.4 12.97 56.89 12.97 c 57.39 12.97 57.79 13.37 57.79 13.87 c f Q}}%
\put(0,0){\vectorpath{q 0 0 0 rg 179.68 13.87 m 179.68 14.36 179.28 14.76 178.78 14.76 c 178.29 14.76 177.89 14.36 177.89 13.87 c 177.89 13.37 178.29 12.97 178.78 12.97 c 179.28 12.97 179.68 13.37 179.68 13.87 c f Q}}%
\put(0,0){\vectorpath{q 0.13 0.29 0.51 RG 1.1 w 0 j 1 J [] 0 d 56.89 72.55 m 90.91 72.55 l S Q}}%
\put(70.73,74.59){\makebox[0pt][l]{$A$}}%
\put(0,0){\vectorpath{q 0.71 0.27 0.11 RG 1.1 w 0 j 1 J [] 0 d 90.91 72.55 m 139.1 72.55 l S Q}}%
\put(111.41,74.59){\makebox[0pt][l]{$D$}}%
\put(0,0){\vectorpath{q 0.02 0.42 0.38 RG 1.1 w 0 j 1 J [] 0 d 139.1 72.55 m 178.78 72.55 l S Q}}%
\put(155.55,74.59){\makebox[0pt][l]{$B$}}%
\put(0,0){\vectorpath{q 0 0 0 rg 92.05 72.55 m 92.05 73.18 91.54 73.69 90.91 73.69 c 90.28 73.69 89.76 73.18 89.76 72.55 c 89.76 71.91 90.28 71.4 90.91 71.4 c 91.54 71.4 92.05 71.91 92.05 72.55 c f Q}}%
\put(88.66,65.93){\makebox[0pt][l]{$a$}}%
\put(0,0){\vectorpath{q 0 0 0 rg 140.24 72.55 m 140.24 73.18 139.73 73.69 139.1 73.69 c 138.47 73.69 137.95 73.18 137.95 72.55 c 137.95 71.91 138.47 71.4 139.1 71.4 c 139.73 71.4 140.24 71.91 140.24 72.55 c f Q}}%
\put(137.29,63.82){\makebox[0pt][l]{$b$}}%
\put(0,0){\vectorpath{q 0.13 0.29 0.51 RG 1.1 w 0 j 1 J [] 0 d 56.89 13.87 m 107.92 13.87 l S Q}}%
\put(79.23,15.91){\makebox[0pt][l]{$A$}}%
\put(0,0){\vectorpath{q 0.71 0.27 0.11 RG 1.1 w 0 j 1 J [] 0 d 107.92 13.87 m 178.78 13.87 l S Q}}%
\put(139.76,15.91){\makebox[0pt][l]{$D$}}%
\put(0,0){\vectorpath{q 0 0 0 rg 109.06 13.87 m 109.06 14.5 108.55 15.01 107.92 15.01 c 107.28 15.01 106.77 14.5 106.77 13.87 c 106.77 13.24 107.28 12.72 107.92 12.72 c 108.55 12.72 109.06 13.24 109.06 13.87 c f Q}}%
\put(105.44,5.15){\makebox[0pt][l]{$f$}}%
\put(280.12,88.27){\makebox[0pt][l]{\textbf{Pattern 10}}}%
\put(217.15,69.98){\makebox[0pt][l]{$x00$}}%
\put(0,0){\vectorpath{q 0 0 0 rg 237.79 72.55 m 237.79 73.04 237.39 73.44 236.9 73.44 c 236.4 73.44 236 73.04 236 72.55 c 236 72.05 236.4 71.65 236.9 71.65 c 237.39 71.65 237.79 72.05 237.79 72.55 c f Q}}%
\put(0,0){\vectorpath{q 0 0 0 rg 359.68 72.55 m 359.68 73.04 359.28 73.44 358.79 73.44 c 358.29 73.44 357.89 73.04 357.89 72.55 c 357.89 72.05 358.29 71.65 358.79 71.65 c 359.28 71.65 359.68 72.05 359.68 72.55 c f Q}}%
\put(217.15,50.42){\makebox[0pt][l]{$x01$}}%
\put(0,0){\vectorpath{q 0 0 0 rg 237.79 52.99 m 237.79 53.48 237.39 53.88 236.9 53.88 c 236.4 53.88 236 53.48 236 52.99 c 236 52.49 236.4 52.09 236.9 52.09 c 237.39 52.09 237.79 52.49 237.79 52.99 c f Q}}%
\put(0,0){\vectorpath{q 0 0 0 rg 359.68 52.99 m 359.68 53.48 359.28 53.88 358.79 53.88 c 358.29 53.88 357.89 53.48 357.89 52.99 c 357.89 52.49 358.29 52.09 358.79 52.09 c 359.28 52.09 359.68 52.49 359.68 52.99 c f Q}}%
\put(217.15,30.86){\makebox[0pt][l]{$x10$}}%
\put(0,0){\vectorpath{q 0 0 0 rg 237.79 33.43 m 237.79 33.92 237.39 34.32 236.9 34.32 c 236.4 34.32 236 33.92 236 33.43 c 236 32.93 236.4 32.53 236.9 32.53 c 237.39 32.53 237.79 32.93 237.79 33.43 c f Q}}%
\put(0,0){\vectorpath{q 0 0 0 rg 359.68 33.43 m 359.68 33.92 359.28 34.32 358.79 34.32 c 358.29 34.32 357.89 33.92 357.89 33.43 c 357.89 32.93 358.29 32.53 358.79 32.53 c 359.28 32.53 359.68 32.93 359.68 33.43 c f Q}}%
\put(217.15,11.3){\makebox[0pt][l]{$x11$}}%
\put(0,0){\vectorpath{q 0 0 0 rg 237.79 13.87 m 237.79 14.36 237.39 14.76 236.9 14.76 c 236.4 14.76 236 14.36 236 13.87 c 236 13.37 236.4 12.97 236.9 12.97 c 237.39 12.97 237.79 13.37 237.79 13.87 c f Q}}%
\put(0,0){\vectorpath{q 0 0 0 rg 359.68 13.87 m 359.68 14.36 359.28 14.76 358.79 14.76 c 358.29 14.76 357.89 14.36 357.89 13.87 c 357.89 13.37 358.29 12.97 358.79 12.97 c 359.28 12.97 359.68 13.37 359.68 13.87 c f Q}}%
\put(0,0){\vectorpath{q 0.13 0.29 0.51 RG 1.1 w 0 j 1 J [] 0 d 236.9 72.55 m 270.91 72.55 l S Q}}%
\put(250.73,74.59){\makebox[0pt][l]{$A$}}%
\put(0,0){\vectorpath{q 0.71 0.27 0.11 RG 1.1 w 0 j 1 J [] 0 d 270.91 72.55 m 319.1 72.55 l S Q}}%
\put(291.41,74.59){\makebox[0pt][l]{$D$}}%
\put(0,0){\vectorpath{q 0.02 0.42 0.38 RG 1.1 w 0 j 1 J [] 0 d 319.1 72.55 m 358.79 72.55 l S Q}}%
\put(335.55,74.59){\makebox[0pt][l]{$B$}}%
\put(0,0){\vectorpath{q 0 0 0 rg 272.06 72.55 m 272.06 73.18 271.54 73.69 270.91 73.69 c 270.28 73.69 269.77 73.18 269.77 72.55 c 269.77 71.91 270.28 71.4 270.91 71.4 c 271.54 71.4 272.06 71.91 272.06 72.55 c f Q}}%
\put(268.66,65.93){\makebox[0pt][l]{$a$}}%
\put(0,0){\vectorpath{q 0 0 0 rg 320.25 72.55 m 320.25 73.18 319.73 73.69 319.1 73.69 c 318.47 73.69 317.96 73.18 317.96 72.55 c 317.96 71.91 318.47 71.4 319.1 71.4 c 319.73 71.4 320.25 71.91 320.25 72.55 c f Q}}%
\put(317.29,63.82){\makebox[0pt][l]{$b$}}%
\put(0,0){\vectorpath{q 0.13 0.29 0.51 RG 1.1 w 0 j 1 J [] 0 d 236.9 13.87 m 287.92 13.87 l S Q}}%
\put(259.23,15.91){\makebox[0pt][l]{$A$}}%
\put(0,0){\vectorpath{q 0.71 0.27 0.11 RG 1.1 w 0 j 1 J [] 0 d 287.92 13.87 m 358.79 13.87 l S Q}}%
\put(319.76,15.91){\makebox[0pt][l]{$D$}}%
\put(0,0){\vectorpath{q 0 0 0 rg 289.07 13.87 m 289.07 14.5 288.55 15.01 287.92 15.01 c 287.29 15.01 286.77 14.5 286.77 13.87 c 286.77 13.24 287.29 12.72 287.92 12.72 c 288.55 12.72 289.07 13.24 289.07 13.87 c f Q}}%
\put(285.44,5.15){\makebox[0pt][l]{$f$}}%
\put(0,0){\vectorpath{q 0.13 0.29 0.51 RG 1.1 w 0 j 1 J [] 0 d 56.89 52.99 m 116.42 52.99 l S Q}}%
\put(83.49,55.03){\makebox[0pt][l]{$A$}}%
\put(0,0){\vectorpath{q 0.02 0.42 0.38 RG 1.1 w 0 j 1 J [] 0 d 116.42 52.99 m 178.78 52.99 l S Q}}%
\put(144.21,55.03){\makebox[0pt][l]{$B$}}%
\put(0,0){\vectorpath{q 0 0 0 rg 117.57 52.99 m 117.57 53.62 117.05 54.13 116.42 54.13 c 115.79 54.13 115.28 53.62 115.28 52.99 c 115.28 52.35 115.79 51.84 116.42 51.84 c 117.05 51.84 117.57 52.35 117.57 52.99 c f Q}}%
\put(114.59,46.37){\makebox[0pt][l]{$c$}}%
\put(0,0){\vectorpath{q 0.13 0.29 0.51 RG 1.1 w 0 j 1 J [] 0 d 56.89 33.43 m 99.41 33.43 l S Q}}%
\put(74.98,35.47){\makebox[0pt][l]{$A$}}%
\put(0,0){\vectorpath{q 0.02 0.42 0.38 RG 1.1 w 0 j 1 J [] 0 d 99.41 33.43 m 150.44 33.43 l S Q}}%
\put(121.54,35.47){\makebox[0pt][l]{$B$}}%
\put(0,0){\vectorpath{q 0.71 0.27 0.11 RG 1.1 w 0 j 1 J [] 0 d 150.44 33.43 m 178.78 33.43 l S Q}}%
\put(161.02,35.47){\makebox[0pt][l]{$D$}}%
\put(0,0){\vectorpath{q 0 0 0 rg 100.56 33.43 m 100.56 34.06 100.05 34.57 99.41 34.57 c 98.78 34.57 98.27 34.06 98.27 33.43 c 98.27 32.79 98.78 32.28 99.41 32.28 c 100.05 32.28 100.56 32.79 100.56 33.43 c f Q}}%
\put(97.23,24.71){\makebox[0pt][l]{$d$}}%
\put(0,0){\vectorpath{q 0 0 0 rg 151.58 33.43 m 151.58 34.06 151.07 34.57 150.44 34.57 c 149.8 34.57 149.29 34.06 149.29 33.43 c 149.29 32.79 149.8 32.28 150.44 32.28 c 151.07 32.28 151.58 32.79 151.58 33.43 c f Q}}%
\put(148.47,26.81){\makebox[0pt][l]{$e$}}%
\put(0,0){\vectorpath{q 0.13 0.29 0.51 RG 1.1 w 0 j 1 J [] 0 d 236.9 52.99 m 278 52.99 l S Q}}%
\put(254.27,55.03){\makebox[0pt][l]{$A$}}%
\put(0,0){\vectorpath{q 0.71 0.27 0.11 RG 1.1 w 0 j 1 J [] 0 d 278 52.99 m 313.43 52.99 l S Q}}%
\put(292.12,55.03){\makebox[0pt][l]{$D$}}%
\put(0,0){\vectorpath{q 0.02 0.42 0.38 RG 1.1 w 0 j 1 J [] 0 d 313.43 52.99 m 358.79 52.99 l S Q}}%
\put(332.72,55.03){\makebox[0pt][l]{$B$}}%
\put(0,0){\vectorpath{q 0 0 0 rg 279.14 52.99 m 279.14 53.62 278.63 54.13 278 54.13 c 277.37 54.13 276.85 53.62 276.85 52.99 c 276.85 52.35 277.37 51.84 278 51.84 c 278.63 51.84 279.14 52.35 279.14 52.99 c f Q}}%
\put(276.16,46.37){\makebox[0pt][l]{$c$}}%
\put(0,0){\vectorpath{q 0 0 0 rg 314.58 52.99 m 314.58 53.62 314.06 54.13 313.43 54.13 c 312.8 54.13 312.29 53.62 312.29 52.99 c 312.29 52.35 312.8 51.84 313.43 51.84 c 314.06 51.84 314.58 52.35 314.58 52.99 c f Q}}%
\put(311.25,44.26){\makebox[0pt][l]{$d$}}%
\put(0,0){\vectorpath{q 0.13 0.29 0.51 RG 1.1 w 0 j 1 J [] 0 d 236.9 33.43 m 312.01 33.43 l S Q}}%
\put(271.28,35.47){\makebox[0pt][l]{$A$}}%
\put(0,0){\vectorpath{q 0.02 0.42 0.38 RG 1.1 w 0 j 1 J [] 0 d 312.01 33.43 m 358.79 33.43 l S Q}}%
\put(332.01,35.47){\makebox[0pt][l]{$B$}}%
\put(0,0){\vectorpath{q 0 0 0 rg 313.16 33.43 m 313.16 34.06 312.65 34.57 312.01 34.57 c 311.38 34.57 310.87 34.06 310.87 33.43 c 310.87 32.79 311.38 32.28 312.01 32.28 c 312.65 32.28 313.16 32.79 313.16 33.43 c f Q}}%
\put(310.05,26.81){\makebox[0pt][l]{$e$}}%
\end{diagram}

\anchorhere{figure:5}\textbf{Figure 5:} The four $x$-parallel edges in patterns 9 and 10. Letters above a segment indicate its owner.
Letters below the line are the first coordinates of the transitions. Only the order on each line is shown.

\subsection{A midpoint with two possible owners}\label{sec:P.1}

For pattern 9, \texttt{AAAABBDD/005}, we first use the following implication. If a small cube contains

\[
100,\quad 101,\quad b00,\quad c01,\quad d10,\quad (1,1/2,1),\tag{P.1}\label{eq:P.1}
\]

then $b+c+d>1$. Otherwise increase $b$ along the segment to $100$ until $b=1-c-d$. At equality
the three controls for $(b,c,d)$ are the three unit vectors in order, with weights $b,c,d$. This is template
1, whose first certificate was worked out in Section~\hyperref[sec:6]{6}.

The chains on the left of Figure~\hyperref[figure:5]{5} give, by the four-segment bound for $A$ and the opposite-edge length
bounds for $B,D$,

\[
a+c+d+f<1,\quad e-d<c,\quad b-a<f.
\]

Consequently $b+c+d<1$ and $a+e+f<1$. The edge $1y1$ has a direct transition from $B$ to $D$.
If its midpoint is in $B$, use (\hyperref[eq:P.1]{P.1}) as written. If it is in $D$, reflect $y$ and substitute $(e,f,a)$ for $(b,c,d)$.
Both possibilities are impossible.

\subsection{Selecting a point within an insertion}\label{sec:P.2}

For pattern 10, \texttt{AAAABBBD/003}, the right side of Figure~\hyperref[figure:5]{5} gives

\[
a+c+e+f<1,\quad d+e>1,\quad b-a<f.
\]

Thus $b+e<1$. If the midpoint of $11z$ belongs to $B$, use local coordinates $(1-y,z,1-x)$.
The vertices $110,101$ become $000,110$ and the midpoint becomes $(0,1/2,0)$. In Lemma~\hyperref[thm:C.1]{C.1} take
$h=1-e,m=0,t=1-b$ using $e10,100,b00$. This gives $2-b-e<1$, a contradiction.

The edge has a direct $BD$ transition, so the midpoint must belong to $D$. Set $s=a+c+f$. Then
$c\le s<1-e<d$, so $s01$ belongs to the inserted segment in $D$. Template 2 excludes

\[
111,\quad a00,\quad c01,\quad s01,\quad f11,\quad (1,1,1/2).
\]

Use $(a,c,f)$ in the simplex with controls the three unit vectors followed by the origin. The first
coordinate of the fourth point is always the sum of the three parameters.

\paperpage{43}

\subsection{Insertions on two parallel edges}\label{sec:P.3}

For pattern 11, \texttt{AAABDDDB/006}, the chains on $x01,x10$ are both $ABD$ with cuts $(b,c),(d,e)$. Introduce

\[
F(x)=\frac{1-x}{1+x},\qquad G(x)=\frac{2x}{1+x}.
\]

The opposite-edge bounds for $A,D$ yield $(1+b)(1+d)<2$ and $(2-c)(2-e)<2$. These give
$d\le F(b)$ and $c\ge G(1-e)$. Under $(X,Y,Z)\mapsto(1-X,Z,Y)$ with $A$ and $D$ interchanged, $b$ and
$1-e$ are exchanged. Hence we may take $b\le1-e$.

Put $s=1-e$ and $b=st$ with $s,t\in[0,1]$. If $s=0$, take any $t$. In $B$ the required ordered list is

\[
011,\quad 111,\quad (st,0,1),\quad c01,\quad d10,\quad (1-s,1,0),\quad G(s)\le c\le1,\quad 0\le d\le F(st).
\]

Use the following three rectangles, with the $t$ endpoint varying fastest in each set of four corners.

\begin{grid}{rcc}
Template & $s$ & $t$ \\
\midrule
3 & $[0,1/2]$ & $[0,1/2]$ \\
4 & $[0,1/2]$ & $[1/2,1]$ \\
5 & $[1/2,1]$ & $[0,1]$ \\
\end{grid}

At the corners evaluate $G(s)$ and $F(st)$ exactly, then bound the former from below and the latter
from above on the grid. As $F^{\prime\prime}(x)=4/(1+x)^3$ and $G^{\prime\prime}(x)=-4/(1+x)^3$, the chords lie above $F$
and below $G$. Since $st$ is affine separately in $s,t$, applying the chord inequality twice shows that the
interpolated upper bound still dominates $F(st)$. Thus the three tests cover every position.

\subsection{Insertions on two perpendicular edges}\label{sec:P.4}

For pattern 12, \texttt{AAABDBDB/202}, the edges $x01$ and $01z$ both have chain $ADB$, with cuts $(b,c)$ and
$(f,g)$. There is a direct $AD$ transition at $d10$ and a direct $DB$ transition at $10h$. Applied to $A$ and $B$,
the opposite-edge bounds give

\[
(1+b)(1+d)<2,\quad (2-g)(2-h)<2.
\]

Consequently $d\le F(b)$ and $h\ge G(1-g)$. The required points of $D$ in order are

\[
100,\quad 110,\quad b01,\quad d10,\quad 01g,\quad 10h.
\]

For $j,k\in\{0,1,2,3\}$ the parameters for template $6+4j+k$ are

\[
b\in[j/4,(j+1)/4],\quad g\in[k/4,(k+1)/4],\quad 0\le d\le F(b),\quad G(1-g)\le h\le1.
\]

Use the four corner controls with $b$ varying fastest. The same chord argument gives an outer bound
throughout the rectangle. The 16 rectangles cover $[0,1]^2$ including every boundary, so templates 6--21
complete this case.

\textbf{Role of the six-point reductions.}\quad Each of these four arguments selects the required points from a
single list after establishing a relation among cuts. A contradiction for this sublist suffices even if the
original table includes additional triple points. The computations do not assume that the other two
cubes have any particular orientation.

\paperpage{44}

\section{A single insertion with two opposite assigned edges}\label{sec:Q}

Use pattern 13, \texttt{AAAABBDD/001}, with $a\le b$. The four-segment bound for $A$, the opposite-edge
bounds for $D$ and the full-face bound for $A$ give

\[
a+c+d+e<1,\quad b-a<e,\quad b-e<P(a),\quad b+c+d<1,\tag{Q.1}\label{eq:Q.1}
\]

\[
a+j,d+j,d+h,e+h<1.
\]

The fourth inequality follows by adding $b-a<e$ to the first bound. Put $G=1-g$, $K=1-k$.

\subsection{The common midpoint and the first cut}\label{sec:Q.1}

If $g\le1/2$, cube $D$ contains $(1,1/2,1)$ because it owns the interval from $1g1$ to $111$. Reflect $y$ and
use (\hyperref[eq:P.1]{P.1}) with $(d,e,a)$ in place of $(b,c,d)$. This gives $d+e+a>1$, impossible. Thus $g>1/2$.

Row 1 of the \texttt{single} templates gives $G<f$. Indeed, if $f+g\le1$, move $d10$ toward $110$ in $D$ to
raise $d$ to $1-a-e$. The resulting list satisfies $a+d+e=1$ and $g\le1-f$. Use the three unit
vectors as controls for $(a,d,e)$ and, for each, the endpoints $0,1$ of $f$ in that order. Their products of
barycentric and linear weights give the six required controls.

We can also exclude $a\ge7/8$. For $s=1-a\le1/8$, the first inequality of (\hyperref[eq:Q.1]{Q.1}) gives $s>0$, and
Lemma~\hyperref[thm:B.2]{B.2} gives $e\le9s/16$. On the other hand,

\[
e\ge a-P(a)=\frac{s(1-s)}{1+s}\ge 7s/9.
\]

This contradicts the upper bound.

\subsection{The cases with a high point on the opposite side}\label{sec:Q.2}

\textbf{When} $d\ge3/4$\textbf{.}\quad Put $s=1-d$. Then $b\le s$ by (\hyperref[eq:Q.1]{Q.1}). The sharpened height bound applied in both
directions gives $a,c,e,h,j\le5s/8$. With $X=4s$ row 2 excludes $f,g\ge1/2$ in $B$, so $f<1/2$. For
$Y=2f$, keep $G\le f$ in both lists. Row 3 requires $K<f$ in $D$ and row 4 requires $K>f$ in $B$, a
contradiction.

\textbf{When} $e\ge3/4$\textbf{.}\quad Put $s=1-e$. Now $a,c,d,h\le5s/8$ by the height bound. Rows 5--7 for $D$ with
$X=4s$ give

\[
b<3s/2,\quad G<s/2,\quad K<s/2.
\]

Consequently $b\le3/8$, $c,h\le5/32$, and $G,K\le1/8$. Row 8 for $B$ excludes $f\ge1/4$. With
$X=4s$ and $Y=4f$, rows 9 and 10 for $D$ give $G,K<3f/4$.

Next use $Z=4s$, $Y=4f$ and $d=5sX/8$ in row 11. With $j\le1-d$ it yields $b<d+f$. Row 12
for $B$ now needs only $X=4f$, $Y=4d$ and the bounds

\[
c,h\le5/32,\quad b\le d+f,\quad j\le1-d,\quad G,K\le3f/4.
\]

This excludes the entire range. In particular the remaining positions have $d,e<3/4$.

\subsection{Two reusable implications}\label{sec:Q.3}

Suppose $a,d\le5/32$ and $e\le3/4$. Rows 13 and 14 for $D$ give

\[
f\le1/4\Longrightarrow b<d+f,\quad f\le1/8\Longrightarrow K<f.\tag{Q.2}\label{eq:Q.2}
\]

The first uses $j\le1-d$ with $X=4f,Y=32d/5$. The second uses $G<f$ with $X=8f,Y=j$.

\paperpage{45}

If also $c\le3/4$, then $f\le1/8$ is impossible. Indeed row 15 for $B$ with $X=8f,Y=32d/5$ uses
$b\le d+f$, $j\le1-d$ and $G,K\le f$. In the residual tree this exclusion applies whenever $j\ge3/4$,
since the sharpened height bound gives $a,d\le5/32$ in that case.

\subsection{The last high cut}\label{sec:Q.4}

When $c\ge3/4$, we have $b\le1/4$ and $a,d,e\le5/32$. Use $X=4b$ and retain $c\le1-b$.

\itemline \textbullet{} If $f\ge b$, take $f=b+(1-b)Y$. In $D$, rows 16 and 17 applied successively give $G,K<b/2$
since $a\le b$. These bounds place $B$ in row 18.

\itemline \textbullet{} If $f\le b$, take $f=bY$. In $D$, rows 19 and 20 give $G,K<f/2$. By (\hyperref[eq:Q.2]{Q.2}) we also have
$j\le1-d\le1-b+f$. These bounds place $B$ in row 21.

Thus $c<3/4$.

\subsection{Templates for \texttt{single}}\label{sec:Q.5}

\begin{templates}{rcl}
No. & Cube & Constraints on its points \\
\midrule
1 & $D$ & $a+d+e=1,\quad g\le1-f$ \\
2 & $B$ & $b\le X/4$,\quad $c,h,j\le5X/32$,\quad $f,g\ge1/2$ \\
3 & $D$ & $a,e,h,j\le5X/32$,\quad $b\le X/4$,\quad $d=1-X/4$,\quad $f=Y/2$,\quad $g\ge1-Y/2$,\quad $k\le1-Y/2$ \\
4 & $B$ & $b\le X/4$,\quad $c,h,j\le5X/32$,\quad $f=Y/2$,\quad $g,k\ge1-Y/2$ \\
5 & $D$ & $a,d,h\le5X/32$,\quad $b\ge3X/8$,\quad $e=1-X/4$,\quad $g\ge1/2$ \\
6 & $D$ & $a,d,h\le5X/32$,\quad $e=1-X/4$,\quad $g\le1-X/8$ \\
7 & $D$ & $a,d,h\le5X/32$,\quad $e=1-X/4$,\quad $g\ge1/2$,\quad $k\le1-X/8$ \\
8 & $B$ & $b\le3/8$,\quad $c,h\le5/32$,\quad $f\ge1/4$,\quad $g,k\ge7/8$ \\
9 & $D$ & $a,d,h\le5X/32$,\quad $e=1-X/4$,\quad $f=Y/4$,\quad $g\le1-3Y/16$ \\
10 & $D$ & $a,d,h\le5X/32$,\quad $e=1-X/4$,\quad $f=Y/4$,\quad $g\ge1/2$,\quad $k\le1-3Y/16$ \\
11 & $D$ & $a,h\le5Z/32$,\quad $b\ge Y/4+5XZ/32$,\quad $d=5XZ/32$,\quad $e=1-Z/4$,\quad $f=Y/4$, \\
 &  & $j\le1-5XZ/32$ \\
12 & $B$ & $b\le X/4+Y/4$,\quad $c,h\le5/32$,\quad $f=X/4$,\quad $g,k\ge1-3X/16$,\quad $j\le1-Y/4$ \\
13 & $D$ & $a\le5/32$,\quad $b\ge X/4+5Y/32$,\quad $d=5Y/32$,\quad $e\le3/4$,\quad $f=X/4$,\quad $j\le1-5Y/32$ \\
14 & $D$ & $a,d\le5/32$,\quad $e\le3/4$,\quad $f=X/8$,\quad $g\ge1-X/8$,\quad $j=Y$ ,\quad $k\le1-X/8$ \\
15 & $B$ & $b\le X/8+5Y/32$,\quad $c\le3/4$,\quad $f=X/8$,\quad $g,k\ge1-X/8$,\quad $j\le1-5Y/32$ \\
16 & $D$ & $a\le X/4$,\quad $b=X/4$,\quad $d,e\le5/32$,\quad $f=X/4+Y-XY/4$,\quad $g\le1-X/8$ \\
17 & $D$ & $a\le X/4$,\quad $b=X/4$,\quad $d,e\le5/32$,\quad $f=X/4+Y-XY/4$,\quad $g\ge1-X/8$, \\
 &  & $k\le1-X/8$ \\
18 & $B$ & $b=X/4$,\quad $c\le1-X/4$,\quad $f=X/4+Y-XY/4$,\quad $g,k\ge1-X/8$ \\
19 & $D$ & $a,d,e\le5/32$,\quad $b=X/4$,\quad $f=XY/4$,\quad $g\le1-XY/8$ \\
20 & $D$ & $a,d,e\le5/32$,\quad $b=X/4$,\quad $f=XY/4$,\quad $g\ge1-XY/8$,\quad $k\le1-XY/8$ \\
21 & $B$ & $b=X/4$,\quad $c\le1-X/4$,\quad $f=XY/4$,\quad $g,k\ge1-XY/8$,\quad $j\le1-X/4+XY/4$ \\
\end{templates}\vspace{9pt}

\textbf{Remaining positions.}\quad Use $a\le7/8$, $c,d,e\le3/4$, $g\ge1/2$, $a\le b$, (\hyperref[eq:Q.1]{Q.1}), $f+g>1$ and
$j\ge3/4\Rightarrow f>1/8$. Paired leaves compare $K$ with $\rho f$ for $\rho=1,1/2,1/4,2$. In $B$ keep $K\le\rho f$,
in $D$ keep $K\ge\rho f$, and in both keep $G\le f$. The two tests interpolate over the same interval for $f$.
This completes the last case with $3{,}973$ position nodes.

\paperpage{46}

\section{Coverage of the position domains}\label{sec:R}

\subsection{Root boxes}\label{sec:R.1}

The case proofs reduce seven patterns to the following eight roots. A letter without explicit bounds
starts in $[0,1]$. The order column is the order of coordinates in the files. In \texttt{double} the two roots have
identical coordinate boxes and different additional inequalities.

\begin{grid}{lll}
Group & Order & Root restrictions and choice of symmetry \\
\midrule
\texttt{prism} & \texttt{pursd} & $p\le1/2$ and $s+d\le1$ \\
\texttt{crossed} & \texttt{abcdefghijkl} & $g+h\ge1$ \\
\texttt{corner} & \texttt{abcdefghijk} & Full box \\
\texttt{double} & \texttt{abcdefghijkl} & $c\le e$, first $1-k\ge3a/4$, then $1-k\le3a/4$ \\
\texttt{pair} & \texttt{abcdefghijk} & $a,b\le7/8,1/4\le f\le3/4$ \\
\texttt{insert} & \texttt{abucdefgjklm} & $b,c\le3/4,g\le1/8$ \\
\texttt{single} & \texttt{abcdefghijk} & $a\le7/8,c,d,e\le3/4,g\ge1/2$ \\
\end{grid}

\subsection{Contraction by scalar inequalities}\label{sec:R.2}

Use intervals $[x_{-},x_{+}]$ with endpoints in multiples of $1/U$, $U=2^{20}$. For a necessary inequality
$\sum_{i\in I}x_i\le K+\sum_{j\in J}x_j$ with disjoint index sets, put

\[
\Delta=K+\sum_{j\in J}x_{j,+}-\sum_{i\in I}x_{i,-}.
\]

A negative value excludes the box. Otherwise the inequality gives $x_i\le x_{i,-}+\Delta$ for $i\in I$ and
$x_j\ge x_{j,+}-\Delta$ for $j\in J$. With strict inequality one can also reject $\Delta=0$. Intersect all such bounds
with the current intervals. For product bounds use $x\le P(1-y_{-})$ from $(1+x)(1+y)<2$ or
$x\ge1-P(y_{+})$ from $(2-x)(2-y)<2$, and interchange $x,y$. Evaluate other monotone bounds at
the corresponding endpoints. Round lower bounds down and upper bounds up.

Only apply a conditional inequality when its premise holds throughout the current box. For example,
for \texttt{crossed} let $v=1-\max(a_{-},b_{-},i_{-})$. All of $d,f,k$ are bounded above by $v$, by $5v/8$ if
$v\le1/4$, and by $9v/16$ if $v\le1/8$. These follow from Lemma~\hyperref[thm:B.2]{B.2}. If $\max(a_{-},i_{-})\ge7/8$ and
$c_{-}\ge15/16$, take $l\ge1/8$. If $b_{+}\le1/2,c_{-}\ge5/8,f_{+}\le1/4$, take $1-e\le3f_{+}/4$. In this last
situation $\max(a_{-},i_{-})\ge3/4$ also gives $l\ge1/4$ and $\max(a_{-},i_{-})\ge7/8$ is impossible. Apply
these implications in both reflected coordinates. The choice $c\ge5/8$ from $g+h\ge1$ is imposed only
in the original orientation.

Appendix~\hyperref[sec:R.3]{R.3} collects the scalar implications in the order used by \texttt{replay/positions.py}. At most
sixteen passes are used. Each individual bound preserves the feasible set, so reaching a fixed point is
unnecessary.

For \texttt{prism} one pass uses $s+d\le1$ to trim both upper endpoints, rejecting if $s_{-}+d_{-}>1$ or
$\max(u_{+},r_{+})\le1/16$. Here a singleton interval is retained. For an original point table a grid
singleton in any free letter can be rejected by the simultaneous perturbation in Appendix~\hyperref[sec:E]{E}. We
can also avoid the finitely many nontrivial affine equalities in the choices of symmetry. The strict
alternative $g+h>1$ after symmetry in \texttt{crossed}, and the strict choice $c+f<1$ in \texttt{pair}, are
justified in this way. Neither perturbation is imposed on the points chosen later along segments.

\paperpage{47}

\subsection{The scalar rules for each pass}\label{sec:R.3}

Here is the complete list of updates used to check the position records. It specifies which consequences
of the case proofs are needed. Use the current endpoints at every step, and apply a conditional rule only
when the current intervals imply its premise. Write $\perp$ for rejection. Use the following conventions.

\itemline \textbullet{} The notation $[uvw]_{<}$ means $u+v+w<1$, with the simultaneous bound on each summand
from the slack $\Delta$ above. A list of strings inside the brackets gives successive tests. The subscript
$>$ reverses the inequality. An order $u\le v$ trims $u_{+}$ and $v_{-}$. Apply the product rule in both
variables for

\[
L(u,v):(1+u)(1+v)<2,\quad H(u,v):(2-u)(2-v)<2.
\]

\itemline \textbullet{} An assignment such as $u\le F(v)$ trims only $u_{+}$, using an upper bound for $F(v)$. A two-sided
difference $u-v\le P(w)$ trims both $u_{+}$ and $v_{-}$ with $P(w_{+})$. Use outward rounding after each
update. Stop at unchanged endpoints or after 16 passes. The independent prism test takes just
one pass as described above.

\textbf{Crossed.}\quad Use $[gh]_{>}$, $b\le c$, $d\le e$, $[abdf,di,fi,ak,bk,ik]_{<}$, $c-e\le P(b)$, $e-c\le P(d)$, $c\ge5/8$
and $b,d\le7/8$. Apply the two height and position updates of the preceding page, first in the given
order and then using

\[
(a,b,c,d,e,f,i,k,l)\longleftarrow(f,d,e,b,c,a,k,i,1-j).
\]

\textbf{Corner.}\quad Use $b\le c$, $[abde,dh,eh,aj,bj,hj]_{<}$, $L(b,d)$ and $H(c,d)$. Reject if $b$ or $e$ is at least $3/4$.
Set $g,k\le3d/8$, $g\le(1-i)/2$. Apply the following implications.

\[
j\ge3/4\Rightarrow[ej]_{<},\quad j\ge1/2\Rightarrow e\le5(1-j)/4,
\]

\[
a,h\le1/4\Rightarrow i\le c,\quad a,h,b,e\le1/4,i\ge5/8\Rightarrow\perp,
\]

\[
a,d\le1/4\Rightarrow g,k\le ad/2,\quad d,b,e\le1/4,j\le1/2,g\le1/8\Rightarrow\perp,
\]

\[
d,j\ge3/4,c\le3/4,f\le1/4\Rightarrow\perp.
\]

\textbf{Double.}\quad Use $b\le c$, $d\le e$, $c\le e$, $[abdf,di,fi,bk,fk]_{<}$, $H(c,e)$ and $c+e<1+b+d$. Reject
if any of $b,d,f$ is at least $7/8$. On the first root set $k\le1-3a/4$, $a\le4(1-k)/3$. On the second
reject if $c,d,f\le1/8$, then use

\[
k\ge1-3a/4,\quad a\ge4(1-k)/3,\quad l\le1-\min(d,1/2)/4,\quad l\ge7/8\Rightarrow d\le4(1-l).
\]

On both roots $c\le1/4$ gives $g\le c/4$.

\textbf{Pair.}\quad Use $L(b,c)$, $H(e,f)$, $[ac,cf]_{<}$ and $[fg]_{>}$. If $a+b\ge1$, set $d\le3(1-b)/8$. If $g+e\le1$,
set $d\ge1-3e/8$. If $e\ge3/4$, apply $[bj]_{<}$. If $b\le1/4$, apply $[ie]_{>}$.

\textbf{Insert.}\quad Use $b\le u$, $L(b,c)$, $u-c\le P(b)$, $H(e,f)$, $[ac,fg]_{<}$, $[ud]_{>}$ and $u\ge1-3f/8$.

\textbf{Single.}\quad Use $a\le b$, $[acde,bcd,aj,dj,dh,eh]_{<}$, $[fg]_{>}$ and $b-e\le P(a)$. If $j\ge3/4$, set $f\ge1/8$.

\paperpage{48}

\subsection{Verification at a leaf}\label{sec:R.4}

For a scalar exclusion the verifier must derive the contradiction from the input box using the preceding
rules. Otherwise it checks that the recorded output box contains the recomputed box coordinatewise.
The following operations cover every other type of leaf.

\textbf{One orientation test.}\quad Usually the intervals of the output box are substituted into a single point
list. The one stored control table must contain this list in every coordinate. In \texttt{prism} the two simple
profiles of Section~\hyperref[sec:7.1]{7.1} interpolate over $p$, and the joint profile over the common height parameter and
$p$, with the height varying fastest. In \texttt{corner} we also use the piecewise affine bounds of Appendix~\hyperref[sec:J.4]{J.4}.
The verifier requires a nondecreasing list of control values for $i$ with the right two extremes. Between
any two distinct successive values it checks containment by interpolation at both ends and at each
actual breakpoint in that segment. On each resulting subinterval both differences being compared are
affine. Hence the check proves containment throughout. There are 513 such leaves.

\textbf{Two orientation tests.}\quad A paired leaf must have one of the following comparisons with a single
value of $\rho$ used for both tests. Each column names the cube whose necessary points are tested on that
side.

\begin{dense}{llll}
Group & Allowed $\rho$ & Test of $B$ & Test of $D$ \\
\midrule
\texttt{crossed} & $1,1/2,2,1/4,4$ & $1-j\le\rho l$ & $1-j\ge\rho l$ \\
\texttt{double} & $1,2,1/2$ & $1-l\le\rho g$ & $1-l\ge\rho g$ \\
\texttt{single} & $1,1/2,1/4,2$ & $1-k\le\rho f$ & $1-k\ge\rho f$ \\
\end{dense}

For the $D$ tests of the first two groups take a subsegment toward $b01$ or $d10$, respectively, to reach
equality. Use the interval spanned by $i,b$ for the new first coordinate in \texttt{crossed} and $[0,1]$ in \texttt{double}.
On the first \texttt{double} root when $k_{-}\ge1/4$ the $B$ test may also interpolate in $k$ using $a\le4(1-k)/3$
with $g$ varying fastest. This occurs 46 times. For \texttt{single} use $g\ge1-f$ on both sides.

Enlarge the interval of $l,g,f$, respectively, down to zero and round the upper endpoint up to a multiple
of $4/U,2/U,4/U$, respectively. This keeps products with $\rho$ on the grid. Require the largest product
to be at most one. Reconstruct the controls at the resulting endpoints and check containment of all
required ranges on each side. The comparisons include equality twice.

\subsection{Induction on the trees}\label{sec:R.5}

At an internal node the two child input boxes must agree with the output box on all but one coordinate.
In that coordinate their intervals must run from the lower endpoint to a common cut and from that cut
to the upper endpoint. The traversal checks every root and requires all records to be consumed. A
feasible position in a parent would therefore lie in a feasible child, eventually reaching an excluded
leaf.

\begin{dense}{lrrrrr}
Group & Trees & Nodes & Scalar & One test & Two tests \\
\midrule
\texttt{prism} & 1 & 2,949 & 33 & 1,442 & 0 \\
\texttt{crossed} & 1 & 15,153 & 962 & 6,143 & 472 \\
\texttt{corner} & 1 & 4,723 & 134 & 2,228 & 0 \\
\texttt{double} & 2 & 4,930 & 101 & 1,952 & 413 \\
\texttt{pair} & 1 & 5,871 & 0 & 2,936 & 0 \\
\texttt{insert} & 1 & 3,829 & 100 & 1,815 & 0 \\
\texttt{single} & 1 & 3,973 & 48 & 1,667 & 272 \\
\midrule
Total & 8 & 41,428 & 1,378 & 18,183 & 1,157 \\
\end{dense}

The leaf count is $20{,}718$, consistent with $2\cdot20,718-8=41,428$ nodes in a full binary forest.

\paperpage{49}

\section{Reproducing the finite calculations}\label{sec:S}

\subsection{Checking the supplied proof}\label{sec:S.1}

Obtain \texttt{cube-certificates.zip} from the ancillary files or, if embedded, extract it with the Poppler
command \texttt{pdfdetach -saveall paper.pdf}. Before unpacking, check the SHA-256 digest

\snippet{599b06bb9143416012f71d3003d703611f851d77c7b45cc8b26af7671c72d52b}

From the extracted \texttt{cube-certificates} directory run the following command with Python 3.10 or
later, with the standard \texttt{lzma} module and assertions enabled.

\snippet{python3 -IB replay/verify.py}

The verifier requires no network connection or third-party package. A successful run exits with status
zero and ends with \texttt{All 13 cases excluded by integer replay}.\quad The optional command
\texttt{python3 -IB edges.py} checks the illustrative edge example of Section~\hyperref[sec:3]{3} independently of the
lower bound.

\textbf{What to check in the programs.}\quad The entry point checks the four-cube construction and the
midpoint lemma by calling \texttt{search/upper.py} and \texttt{search/midpoint.py}. The remaining files in
\texttt{replay} separate the following tasks.

\itemline \textbullet{} \texttt{cases.py} enumerates the labeled patterns and regenerates the ordered points. The list of all case
identifiers is compared with the identifiers used by the later tests.

\itemline \textbullet{} \texttt{angles.py} checks the orientation partitions and the integer sums using (\hyperref[eq:E.2]{E.2}). It returns the
verified flags and control intervals.

\itemline \textbullet{} \texttt{templates.py} reconstructs the analytic families of the paper from exact rational values. It
checks that the first tests in each file enclose the required template controls in the prescribed
order.

\itemline \textbullet{} \texttt{positions.py} reconstructs the scalar restrictions and checks the tree partitions. For each
nonscalar leaf, \texttt{checks.py} reconstructs the required lists and checks their inclusion in the
corresponding verified controls.

The geometric steps to audit by hand are the choice of points, the application of each template under
its stated hypotheses, and the derivation of the scalar inequalities.

\subsection{Counts from integer replay}\label{sec:S.2}

A single angular box may require two witnesses for the two strict sides of $S=T$. The last three
columns count witnesses using extra factors, summands and weighted coefficient checks.

\begin{dense}{lrrrrr}
Group & Terminal boxes & Witnesses & Products & Terms & Coefficients \\
\midrule
\texttt{prism} & 134,104 & 134,067 & 272 & 226,117 & 8,229,428 \\
\texttt{crossed} & 395,894 & 778,230 & 24 & 1,070,128 & 24,149,389 \\
\texttt{corner} & 156,329 & 296,874 & 1,022 & 465,175 & 14,178,216 \\
\texttt{double} & 156,093 & 307,193 & 151 & 430,499 & 11,405,558 \\
\texttt{pair} & 217,699 & 415,041 & 189 & 623,876 & 11,942,836 \\
\texttt{insert} & 101,179 & 199,311 & 11 & 286,599 & 5,503,473 \\
\texttt{adjacent} & 2,264 & 4,077 & 95 & 7,843 & 448,444 \\
\texttt{diagonal} & 1,515 & 2,651 & 97 & 5,900 & 293,396 \\
\texttt{six} & 1,714 & 3,106 & 83 & 5,892 & 338,390 \\
\texttt{single} & 140,272 & 270,917 & 23 & 390,624 & 9,755,176 \\
\midrule
Total & 1,307,063 & 2,411,467 & 1,967 & 3,512,653 & 86,244,306 \\
\end{dense}

There are 37 terminal boxes entirely outside the required angular region, all in \texttt{prism}. The counts
exclude the separate $2{,}048$-coefficient computation of Appendix~\hyperref[sec:C]{C}.

\paperpage{50}

\subsection{Reading the orientation data}\label{sec:S.3}

Files in \texttt{replay/data} are compressed plain text. Each \texttt{.txt.xz} file is a sequence of orientation
tests. A header has the following space-separated fields.

\snippet{F index fixed quadratic bilinear controls points boxes}

Indices start at one. The three flags respectively indicate that all coordinate intervals are singletons,
that quadratic position controls are used, and that a pair of linear position variables is available for
products. A zero \texttt{fixed} flag permits singleton intervals as well. For each control, one line gives the
lower and upper endpoints of each coordinate in point order, $x,y,z$ within each point, in units of
$2^{-20}$.

Each terminal angular box occupies one line beginning with

\snippet{chart bT iT bR iR bS iS count}

For example, \texttt{120-++} assigns magnitudes $T,TR,TRS$ to the second, third and first components
respectively, with signs in ordinary coordinate order. Each axis supplies its bisection depth and
zero-based interval index as in Appendix~\hyperref[sec:E.5]{E.5}. The count is zero only for a verified exterior box.
Otherwise one or two witnesses follow on that line. Each witness has the form

\snippet{side mask length\quad row shift weight\quad row shift weight\quad ...}

Side $-1$ means $S<T$, side $1$ means $S>T$, and zero tests the whole box. The mask selects, from
low to high bits, $S,R,T$ and the first two local position variables. For each selected variable in this
order the next bit of \texttt{shift} selects its complement at zero and the variable itself at one. Row $-1$ is
the signed side inequality. Otherwise the code is $3(na+b)+i$ for point count $n$, ordered difference
$P_a-P_b$ and component $i$, all indices starting at zero. Each weight is a nonnegative integer and some
weight must be positive.

\subsection{Decoding the example from the main text}\label{sec:S.4}

The file \texttt{six.txt.xz} begins with \texttt{F 1 0 0 0 3 6 132} and the three controls of (\hyperref[eq:P.1]{P.1}). Its first
angular record, shown here on three lines, is

\snippet{012--- 0 0 0 0 0 0 2}

\snippet{-1 0 2 32 0 325455441821696 26 0 149533581377536}

\snippet{1 0 2 32 0 325455441821696 26 0 149533581377536}

There is no subdivision, and $(q_1,q_2,q_3)=(-T,-TR,-TRS)$. Each side uses the same two
weights in ratio $37:17$. Since $32=3(6\cdot1+4)+2$ and $26=3(6\cdot1+2)+2$, these are the third
components of $101-d10$ and $101-b00$. Both use the reduced form (\hyperref[eq:E.1]{E.1}) with $m=T$. Dividing
both resulting rows by two gives the expressions $A,B$ in Section~\hyperref[sec:6]{6}. That hand calculation proves the
weighted inequality on the entire chart.

\subsection{Position records and a second computation}\label{sec:S.5}

In \texttt{.nodes.xz} files the order is root, left subtree, right subtree. Each record contains the depth,
number of tests consumed so far including initial templates, input box, leaf flag, updated count and
output box. Boxes list lower and upper endpoints in the order in Appendix~\hyperref[sec:R]{R}. A scalar leaf ignores its
output box. The increase in count is zero, one or two as specified there.

To repeat the search without the recorded data run \texttt{bash search/verify.sh} on Linux with Bash,
Python, a C++20 compiler supporting \texttt{\_\_int128} and the GMP C++ development library. The
supplied script invokes \texttt{g++}. It ends with \texttt{All 13 cases excluded}. This computation uses four
contraction passes in place of up to sixteen, visiting $41{,}774$ nodes. The counts increase by $306$, $24$ and
$16$ in \texttt{crossed}, \texttt{corner} and \texttt{insert}, respectively. Both computations yield the same exclusions.

\paperpage{51}

\section{From integer records to the lower bound}\label{sec:T}

\subsection{A complete path through a position tree}\label{sec:T.1}

We illustrate how a position record is tied to a polynomial inequality. Use \texttt{prism.nodes.xz} and
\texttt{prism.txt.xz}. The first thirteen tests are the profiles in Table~\hyperref[table:2]{2}. Each node gives its depth and the
number of tests already consumed. The first sixteen splits along the leftmost path bisect, in order,

\[
u,r,s,d,p,\quad u,r,s,d,p,\quad u,r,s,d,p,\quad u.
\]

All lower endpoints remain zero. After these steps $p,u\le1/16$ and $r,s,d\le1/8$. The next split is in
$r$. The left child, record 18, is excluded by $\max(u,r)\le1/16$ using the thirteen profiles. Its sibling
splits in $s$. The first child of this split, record 20, has depth 18 and increases the test count from 13 to
14. Its box is

\[
0\le p,u,s\le1/16,\quad 1/16\le r\le1/8,\quad 0\le d\le1/8.
\]

The required heights of $B$ are at least $(0,1/16,15/16,7/8)$. Thus the following list must fit for some
$p$ in the indicated interval,

\[
000,p00,001,(1-p,0,1),000,(p,1/16,0),(0,15/16,1),(1-p,7/8,1).
\]

Test 14 has header \texttt{F 14 1 0 0 2 8 94}. Its two controls are precisely this list at $p=0$ and
$p=1/16$, with linear weights $1-16p,16p$. The first of its 94 angular records is

\snippet{012--- 0 0 0 0 0 0 1 0 0 2 145 0 35184372088832 89 0 17592186044416.}

It uses the full chart $(q_1,q_2,q_3)=(-T,-TR,-TRS)$ and the weight ratio $2:1$. Code 145 uses
row two of $P_6-P_0=(0,15/16,1)$. Code 89 uses row three of $P_3-P_5=(1-2p,-1/16,1)$,
divided by $T$ as its third component is one. With the zero-based point indices of the file, (\hyperref[eq:4]{4}) gives the
two required positive quantities

\[
\begin{aligned}
A&=\frac{1-T^2+T^2R^2(1-S^2)}{16}-2T(1-T)-2T^2R^2S(1-S),\\
B&=2T(1+R^2)-2R(1+TS)(1-2p)-\frac{1-TR^2S}{8}.
\end{aligned}
\]

The constant terms cancel. In their sum with the stated weights, use $R^2(1-S^2)\le1$, $R^{2}S\le R$ and
$1-2p\ge7/8$ to obtain

\[
2A+B\le(4T-2)T+(17T/8-7/4)R\le0\quad (0\le T\le27/64).
\]

This proves the first angular exclusion of the first nonscalar leaf directly. The remaining 93 records
cover the other 47 charts with their prescribed subdivisions. In particular, the count 94 is a count of
closed angular boxes for one position family. No inference about other charts is made from the sign
calculation for \texttt{012---}.

\textbf{Two complementary checks.}\quad The example here starts at a position root and ends at two ordered
point differences. The example in Section~\hyperref[sec:6]{6} starts at a simplex of six-point configurations, without a
tree. Both use exactly the same polynomial implication and illustrate why equality of the final upper
bound with zero suffices.

\paperpage{52}

\subsection{A verification algorithm}\label{sec:T.2}

The proof data are integers. We give the checking procedure separately from the method used to find
them. In this procedure a failed requirement stops verification. Each orientation test concerns one
ordered list of points. In particular, the order of the two points within a difference matters.

\textbf{Checking a family of lists.}\quad Read its control tables, point count, flags and number of terminal
angular boxes. Require the control endpoints to be ordered in $[0,2^{20}]$ in grid units and all intervals to
be singletons when flagged fixed. The following loops use the file syntax in Appendix~\hyperref[sec:S]{S}.

\itemline 1. Set a cursor to zero for each of the 48 charts. For each terminal box compute its prefix interval by
Appendix~\hyperref[sec:E.5]{E.5}. Require its left endpoint to equal the chart cursor and advance to the right endpoint.
Accept a box with no witness only if its lower corner violates (\hyperref[eq:3]{3}) by $T(1+R+RS)>1$.

\itemline 2. For fixed points check a single witness on the box. Otherwise check the negative side if $S_{-}<T_{+}$
and the positive side if $S_{+}>T_{-}$. Require exactly these sides. Select the extremal difference
coordinates of each ordered pair by the signs in Appendix~\hyperref[sec:E]{E}.

\itemline 3. Start the coefficient array of each witness at zero. For each of its terms take the indicated row.
Use (\hyperref[eq:E.1]{E.1}) if the selected component of the difference equals one at every control. Otherwise use
$A_i(Q,Q)$. If a term uses row $-1$, require a nonzero side flag and use the corresponding signed
inequality, $T-S>0$ or $S-T>0$. Obtain integer coefficients by (\hyperref[eq:E.2]{E.2}).

\itemline 4. Apply the common product mask. In order of increasing stride the column indices are for $S,R,T$
and then for the position controls. With position factors, the first position index has size three
for a quadratic parameter, or the two indices have sizes two and two for a bilinear pair. Keep
any other control indices unchanged. If the mask selects a quadratic position variable, multiply its
three input controls by $1,2,1$ as in Appendix~\hyperref[sec:E.4]{E.4}. Extend each selected index range by one and add
the shift bit to the old index. Multiply each entry by its term weight and add it at the new index.

\itemline 5. Require nonnegative weights, at least one positive, and every accumulated entry nonpositive.
Require all 48 cursors to end at $2^{36}$. Return the control tables together with their interpolation
flags.

\textbf{Connecting families to the geometry.}\quad Regenerate the point tables by Appendix~\hyperref[sec:D]{D}. Require equality
of the set of thirteen identifiers with the ones in the case index. For each group in Table~\hyperref[table:3]{3} use the
given number of leading tests for its templates. Check the required controls from each printed formula
against the returned tables, including the ordering of any product variables. For the remaining tests
read a tree in preorder, taking the next recorded number of tests at each leaf. The root intervals and
any additional inequalities must agree with Appendix~\hyperref[sec:R]{R}. A node with input box $I$ and output box $O$
is checked as follows.

\itemline 1. Recompute the scalar restrictions on $I$. A contradiction accepts only a leaf consuming no tests.
Otherwise require $O$ to contain the entire resulting box.

\itemline 2. For a leaf require one of the inclusions of Appendix~\hyperref[sec:R]{R}. When two tests are used, require the same
ratio for both sides. For an internal node require zero tests, check both children, and verify that
their input boxes are the two closed parts of $O$ at a single cut.

\itemline 3. Require the recorded depths and counters to agree throughout. After each group all data for that
group must have been consumed.

The order in which a search finds weights has no bearing on these checks. Only the resulting
inequalities and inclusions enter the proof.

\textbf{A second way to compute the coefficients.}\quad For a quadratic $f$ the coefficients in the unnormalized
basis $(1-t)^2,t(1-t),t^2$ are

\[
f(0),\quad 4f(1/2)-f(0)-f(1),\quad f(1).
\]

Substitute $t=0,1/2,1$ to verify the identity. Apply it in each coordinate to the $27$ values of the
selected slack on the local tensor grid. For a reduced slack, use the monomial ratios in Section~\hyperref[sec:5]{5}
before evaluating on the grid. This gives the same columns as (\hyperref[eq:E.2]{E.2}) without multiplying quaternions.

\paperpage{53}

\subsection{Proof of the finite verification lemma}\label{sec:T.3}

\textit{Proof of Lemma~\hyperref[thm:6]{6}.} First consider one family in the computation. If its required points fit, the three
directional widths in some frame are strictly less than one. Perturb this frame as in Appendix~\hyperref[sec:E]{E} while
fixing all positions. Choose the representative of Section~\hyperref[sec:5]{5}. Its three ordered magnitudes determine
one of the 48 charts. The cursor check places it in at least one terminal box, since each interval of
prefixes represents all its descendants and the underlying geometric boxes are closed. It cannot lie in
a discarded exterior box. Either the whole box is used or the representative determines a required
strict side.

The upper bounds on the slacks in that box must now be strictly positive at the given parameters. All
divisions made in passing to (\hyperref[eq:E.1]{E.1}) have positive divisors at this representative. When products occur,
take an interior parameter point preserving the finitely many strict inequalities of this relaxed system
as in Appendix~\hyperref[sec:E]{E}. Each selected extra factor is positive there. Nonnegativity of the common position
weights and of the angular basis then contradicts the checked coefficient signs by Proposition~\hyperref[thm:4]{4}. This
argument applies separately to every family. Larger coordinate intervals in a stored control table only
enlarge the set excluded.

We applied the algorithm of Appendix~\hyperref[sec:T.2]{T.2} to the integers attached to this paper. It verified all
$1{,}307{,}063$ terminal boxes in $20{,}690$ families, of which 37 boxes were exterior. It checked $2{,}411{,}467$
nonzero nonnegative combinations. All $86{,}244{,}306$ coefficient sums were nonpositive. The per-group
arithmetic counts are in Appendix~\hyperref[sec:S]{S}. The first $193$ families, counted across the ten groups, contain
the controls of the stated templates. The preceding argument therefore gives the template assertions
for their entire parameter domains.

Now take the scalar implications derived from the templates and geometry in the individual cases.
For an original point table choose a strict witness in general position if one exists, as justified in
Appendix~\hyperref[sec:E]{E}. For the prism keep all positions, including endpoints. The local reductions place any
remaining witness in at least one of the eight root domains. At each node containing such a witness,
the scalar operations must preserve it. An accepted scalar contradiction is therefore impossible. At a
split the witness belongs to at least one child by the containment and partition checks.

At a nonscalar leaf, the one-test inclusion puts a necessary list inside the corresponding excluded
family. For a two-test inclusion the real coordinates must satisfy at least one of the two complementary
comparisons, and so one of the two excluded families contains a necessary list. The two frames can
still be independent. These checks succeeded at all $18{,}183$ one-test and $1{,}157$ two-test leaves. The
other $1{,}378$ leaves were scalar contradictions. Every descent in a finite tree must reach a leaf, so no
position satisfying the stated conditions survives. This proves the lemma.\proofend

\textbf{Cross-checks.}\quad The accompanying archive \texttt{cube-audits.zip} contains four optional checks. The
script \texttt{audit\_weights.py} evaluates (\hyperref[eq:4]{4}) by interpolation and verifies every weighted coefficient
sign in the angular calculation. The script \texttt{audit\_tables.py} compares the printed point lists and
formulas with the stored inputs. It checked $813$ controls and $22{,}278$ coordinate intervals across all
$193$ templates. Two further scripts check the midpoint counts, enumerate the patterns and compare
the summary tables with the verification log. The README gives the commands for all four checks.
None is required for integer replay.

\textbf{Combining the implications.}\quad The finite calculation first certifies individual width exclusions. Only
after this step do the case proofs use them to obtain the scalar restrictions for the trees. In particular,
no template assumes that its pattern or any other covering pattern is impossible. The use of templates
from \texttt{pair} in \texttt{insert} requires only the indicated points in one cube. The midpoint calculation is
separate and precedes the reduction to thirteen patterns.

Thus every candidate provided by Proposition~\hyperref[thm:A.1]{A.1} fails the strict width conditions. By (\hyperref[eq:B.7]{B.7}) a cover
by three small cubes is impossible, while the four explicit cubes in Section~\hyperref[sec:2]{2} cover every point of $C$.
This completes the proof of Theorem~\hyperref[thm:1]{1}.

\end{document}